\documentclass[pdflatex,sn-mathphys-num]{sn-jnl}

\usepackage{graphicx}
\usepackage{multirow}
\usepackage{amsmath,amssymb,amsfonts}
\usepackage{amsthm}
\usepackage{mathrsfs,dsfont}
\usepackage[title]{appendix}
\usepackage{xcolor}
\usepackage{textcomp}
\usepackage{manyfoot}
\usepackage{booktabs}
\usepackage{threeparttable}

\usepackage{algorithm}
\usepackage{algpseudocode}

\usepackage{listings}
\usepackage{enumerate}

\usepackage{todonotes}

\numberwithin{equation}{section}
\theoremstyle{thmstyleone}%
\newtheorem{theorem}{Theorem}[section]
\newtheorem{corollary}{Corollary}[section]
\newtheorem{lemma}{Lemma}[section]
\newtheorem{assumption}{Assumption}[section]
\newtheorem{proposition}{Proposition}[section]

\theoremstyle{thmstyletwo}%
\newtheorem{example}{Example}[section]%
\newtheorem{remark}{Remark}[section]%

\theoremstyle{thmstylethree}%
\newtheorem{definition}{Definition}[section]%

\def\Proj{\mathop{\mathrm{Proj}}}
\def\ri{\mathop{\mathrm{ri}}}

\def\bdry{\mathop{\mathrm{bdry}}}
\def\interior{\mathop{\mathrm{int}}}

\newcommand{\FBERF}{{\rm FB\text{-}}\varepsilon{\rm RF}}
\newcommand{\BBERF}{{\rm BB\text{-}}\varepsilon{\rm RF}}

\begin{document}

\title[Error bound for convex inequality systems]{Error bound for convex inequality systems via error-bound residual functions}


\author[1]{\fnm{Mingyang} \sur{Yi}}\email{mingyang.yi@connect.polyu.hk}

\author[2]{\fnm{Guoyin} \sur{Li}}\email{g.li@unsw.edu.au}

\author*[1]{\fnm{Ting Kei} \sur{Pong}}\email{tk.pong@polyu.edu.hk}

\affil[1]{\orgdiv{Department of Applied Mathematics}, \orgname{the Hong Kong Polytechnic University}, \orgaddress{\city{Hong Kong}, \country{China}}}

\affil[2]{\orgdiv{Department of Applied Mathematics}, \orgname{University of New South Wales}, \orgaddress{\city{Sydney}, \country{Australia}}}


\abstract{Error bounds quantify how constraint violations control the distance to a feasible set, and are central to the convergence analysis of algorithms and sensitivity analysis in optimization. We study feasible systems of finitely many convex inequalities in finite-dimensional Hilbert spaces, without requiring Slater’s condition or polyhedrality. We develop a systematic framework for deriving local error bounds from the structure of the individual constraint functions. Its key ingredients are: (i) a refined ordered decomposition of the constraints into singular and nonsingular subsystems, extending earlier work on quadratic inequality systems \cite{wang1994global}; and (ii) associated new objects called error-bound residual functions. We establish explicit H\"{o}lderian error bounds for several important classes, including convex polynomials and functions that are compositions of strongly convex functions with affine maps.
For convex polynomial systems with $m$ inequalities in dimension $n$, when each polynomial has degree at most $d\,(\ge 1)$, our result implies a H\"olderian error bound with exponent $d^{-\min\{m,n\}}$; in particular,  our exponent  is at least  asymptotically \(\tfrac12(2-1/d)^n\) times the previously known general exponent as $n\to\infty$, i.e., the improvement factor grows exponentially with the dimension for $d \ge 2$. For the second  class of systems, we obtain a H\"olderian error bound with exponent \(2^{-\min\{m,n\}}\), where $m$ is the number of inequalities and $n$ is the underlying dimension.
 We also show how lifting extends the framework to handle sums of structured convex functions. In particular, for the example in  \cite{zhou2015ell_1}, we show that the exponent derived by our framework is indeed tight. Our results provide a unified way to obtain explicit error bounds beyond the existing literature.}




\maketitle

\section{Introduction}

Error bounds are important mathematical tools that bound the distance to a target set by a residual function that is usually more easily computable. Such inequalities are widely used for analyzing convergence and convergence rate of numerical algorithms \cite{luo1994error,lewis1998error,pang1997error}.
In this paper, we study (local) error bounds for a convex-inequality system (CI system):
\begin{equation}\label{CI system}
    \{f_i\le 0,i\in [m]\},
\end{equation}
where each $f_i:\mathcal{E} \to \mathbb{R}$ is a convex function, with $\mathcal{E}$ being a finite-dimensional Hilbert space, and we assume throughout that the system is feasible, i.e., $\cap_{i\in[m]}\{z\mid f_i(z)\leq0\}\neq\emptyset$. Specifically, we look at the following notion of error bound.\footnote{In the literature, this is typically referred to as a local error bound.}
\begin{definition}[Error bound]
Consider \eqref{CI system}. We say that an error bound holds for \eqref{CI system} at an $x_0\in \cap_{i\in[m]}\{z\mid f_i(z)\leq0\}$ if there exist $r > 0$ and a nondecreasing function $\Psi:\mathbb{R}_+\to\mathbb{R}_+$ with $\Psi(0) = 0$ such that
\begin{equation}\label{Error_bound}
\mathrm{d}(x,\cap_{i\in[m]}\{z\mid f_i(z)\leq0\})\leq\Psi(\max_{i\in[m]}[f_i(x)]_+)\quad\forall x\in {\rm B}(x_0,r),
\end{equation}
where ${\rm B}(x_0,r) := \{u:\; \|u-x_0\|\le r\}$. If there exists $\alpha\in (0,1]$ such that \eqref{Error_bound} holds with $\Psi(t) = \Theta(t^\alpha)$, then we say that a H\"olderian error bound of exponent $\alpha$ holds at $x_0$; if $\alpha = 1$, we say that a Lipschitz error bound holds at $x_0$. We say that error bound (resp., H\"olderian error bound of a certain exponent, or Lipschitz error bound) holds  for \eqref{CI system} if it holds at every $x\in \cap_{i\in[m]}\{z\mid f_i(z)\leq0\}$. 
\end{definition}
CI system arises naturally from optimality conditions of convex optimization problems with convex inequality constraints, in which case $\cap_{i\in[m]}\{z\mid f_i(z)\leq0\}$ typically corresponds to the set of minimizers, and an associated error bound \eqref{Error_bound} can be used to study local convergence rates of algorithms for these optimization problems. Indeed, it is known that the $\Psi$ in \eqref{Error_bound} governs the qualitative convergence behaviors of a large class of optimization algorithms; see, e.g., \cite{liu2024convergence,liu2026concrete} and references therein. In particular, it is known that 
a H\"olderian error bound of exponent $\alpha\in (0,1]$ (i.e., $\Psi(t) = \Theta(t^\alpha)$) typically leads to sublinear or linear convergence (depending on the specific algorithm used), with a rate depending {\em explicitly} on $\alpha$.

\medskip

A key question in error bound studies for CI systems is thus to {\em explicitly} determine a $\Psi$ (up to a multiplicative constant) that is valid in \eqref{Error_bound}.
In this regard, it is well known that a Lipschitz error bound holds (i.e., $\Psi(t) = \Theta(t)$) when Slater's condition holds, i.e., there exists $\hat x$ such that $f_i(\hat x) < 0$ for $i\in [m]$; see \cite{robinson1975application}. Lipschitz error bound also holds if each $f_i$ is polyhedral, as a consequence of Hoffman's error bound \cite{Hoffman1952}. Nevertheless, for many commonly encountered CI systems such as those that arise from optimality conditions of convex optimization problems, Slater's condition typically fails and the $f_i$ need not be polyhedral in general. Efforts have thus been directed at establishing error bounds for CI systems without assuming Slater's condition or polyhedrality. In this regard, one can show from the definition that a H\"olderian error bound of exponent $1/2$ holds when each $f_i$ is strongly convex. In the absence of strong convexity, it was shown in \cite{wang1994global} that when each $f_i$ is a convex quadratic, a H\"olderian error bound of exponent $1/2^v$ holds, where $v$ is the degree of singularity defined on \cite[page 7]{wang1994global}. Subsequent works \cite{yang2009error, borwein2014analysis,li2010asymptotically,Li2013errorbound} studied error bounds for convex polynomial systems. For example, a H\"olderian error bound of exponent $1/((d-1)^n+1)$ was established in \cite[Corollary~3.1]{Li2013errorbound} when $f_1$ is a convex polynomial in $n$ variables of degree at most $d\,(\ge 1)$ and the other $f_i$'s are affine functions in $n$ variables, and a H\"olderian error bound of exponent $\max\{2/((2d-1)^n+1),d^{-n}/\binom{n-1}{[(n-1)/2]}\}$ was obtained in \cite[Theorem~3.3]{borwein2014analysis} when each $f_i$ is a convex polynomial in $n$ variables of degree at most $d\,(\ge 1)$. 
The aforementioned error bound results for convex quadratic and polynomial CI systems were established in a {\em case-by-case} manner, exploiting the structure of quadratics and polynomials. 
For CI systems with general convex $f_i$, it is unclear how these case-specific approaches can be extended to study their error bounds, i.e., to find a $\Psi$ (up to a multiplicative constant) that is valid in \eqref{Error_bound}.

\medskip

Error bounds of the CI system \eqref{CI system} have also been derived by leveraging their connections with the Kurdyka-{\L}ojasiewicz (KL) property of some auxiliary functions; see \cite[Theorem~5]{bolte2017error} for the connection. For instance, \cite[Theorem~3.5]{Li_Mordukhovich_Pham2015} first derived the KL property with an explicit exponent for an associated function and then used it to establish a H\"olderian error bound for polynomial inequality systems. Nevertheless, these exponents in the KL property, even when they exist, are usually difficult to determine explicitly for general functions, despite some works studying calculus rules for computing them; see, e.g., \cite{li2018calculus,yu2022kurdyka}. We also need to mention the line of work that characterizes the existence of error bounds of the CI system \eqref{CI system} in terms of generalized derivatives/subdifferentials of the function $\Psi(\max_i [f_i(\cdot)]_+)$; see, e.g., \cite{zheng2004metric, ng2000global}. Given the complexity in analyzing the corresponding generalized derivatives, it is also unclear whether these characterizations can be utilized to study error bounds for CI systems with general convex functions.

\medskip

In this paper, instead of extending the aforementioned existing approaches to study CI systems with general $f_i$, we develop a new {\em systematic framework to deduce error bounds for CI systems} with general convex functions $f_i$ to derive new error bound results and refine existing error bound results: this research question is largely motivated by the recent systematic framework for establishing error bounds for conic feasibility problems in the series of works \cite{lourencco2021amenable,lindstrom2023error,lindstrom2025optimal}, which was built on an object known as {\em one-step facial residual function} together with an inductive procedure derived after performing {\em facial reduction} on the cone. 
Our contributions are summarized as follows.
\begin{enumerate}
  \item We build a systematic framework for deducing error bounds for CI systems with general convex functions. Specifically, we construct an error bound via an inductive procedure relative to an {\em ordered} decomposition of the index set $[m]$ into a {\em disjoint union} of so-called {\em singular} and {\em nonsingular} subsystems, and the introduction of a new object called {\em error-bound residual function} relative to each component of the disjoint union. This ordered decomposition can be seen as an extension and refinement of the one introduced in the study of error bounds for CI systems of quadratic functions in \cite{wang1994global}, and the $\Psi$ in \eqref{Error_bound} is constructed by suitably composing the error-bound residual functions along the components in the ordered decomposition. Our approach is parallel to the recent framework for constructing error bounds for conic feasibility problems in \cite{lourencco2021amenable,lindstrom2023error,lindstrom2025optimal}, where their one-step facial residual function plays a role analogous to our error-bound residual function, and the face chain constructed there via facial reduction plays a role analogous to our ordered decomposition of $[m]$. \medskip
  \item We derive techniques for explicitly computing error-bound residual functions. Our techniques are based {\em solely} on the properties of $f_i$ and can be applied without knowing the ordered decomposition of $[m]$. Leveraging these techniques and our aforementioned systematic framework for deducing error bounds, we manage to establish error bounds for CI systems with $f_i$ of the following types: 
   \begin{enumerate}[{\bf Type} 1:]
   \item $f_i(x) = h_i(A_ix + b_i) + \langle c_i, x\rangle$ for some $h_i$ that is strongly convex on every compact
convex set, nonzero linear map $A_i$ and vectors $b_i$ and $c_i$ of suitable dimensions;
\item $f_i$ is a convex polynomial of degree at most $d\ (\ge 1)$;
\item $f_i$ is polyhedral;
\item $f_i$ is positively homogeneous, convex, and satisfies the Slater's condition, $\{z\,\mid\, f_i(z)\le 0\}$ is a closed convex cone whose proper exposed faces are all polyhedral, and the corresponding one-step facial residual functions are known.
   \end{enumerate}  
   In particular, when each \(f_i\) is of {\bf Type} 2, our framework yields a H\"{o}lderian error bound of exponent $d^{-\min\{m,n\}}$, where $n=\dim\mathcal{E}$. This improves the previously known general exponent
$\max\left\{\frac{2}{(2d-1)^n+1},\,
\frac{d^{-n}}{\binom{n-1}{\lfloor(n-1)/2\rfloor}}\right\}$ 
from \cite[Theorem~3.3]{borwein2014analysis}. Note that $d^{-\min\{m,n\}} \ge d^{-n}$.  For each fixed $d\ge2$, the ratio of our exponent to the previously known exponent is at least asymptotically 
$(2-d^{-1})^n/2$ as $n\to \infty$.
Thus, the improvement in the exponent grows exponentially with the dimension.
When each $f_i$ is of {\bf Type} 1, our framework yields a H\"{o}lderian error bound of exponent $2^{-\min\{m,n\}}$. To the best of our knowledge, this result is new when $m>1$. \medskip 

  \item We illustrate how the aforementioned systematic framework can be enhanced by incorporating a standard lifting technique to study error bounds for \eqref{CI system} with more complicated $f_i$, e.g., when $f_i$ is the sum of convex functions $g_i^j$ for $j\in [4]$, with each $g_i^j$ of {\bf Type} $j$. As a specific example, we show that if $m = 1$ and $f_1$ is the sum of $g^1$, $g^2$, $g^3$ and a $\ell_{1,p}$-norm regularizer ($p>1$), where each $g^j$ is of {\bf Type} $j$, then a H\"olderian error bound of exponent $\min\{1/2,1/p,1/d\}$ holds.
\end{enumerate}

The remainder of the paper is organized as follows. We present notation and preliminaries in Section~\ref{sec2}. Then we build our new framework for deducing error bounds in Section~\ref{sec3}. Techniques for explicitly computing error-bound residual functions are presented in Section~\ref{sec4}. Finally, we discuss how the lifting technique can be used to enhance our framework in Section~\ref{sec5}.

\section{Notation and preliminaries}\label{sec2}

In this paper, we let $\mathcal{E}$ denote a finite-dimensional Hilbert space equipped with an inner product $\langle\cdot,\cdot\rangle$ and the induced norm $\|\cdot\|$. We let $\mathrm{B}(x_0,r)$ denote the closed ball of radius $r > 0$ centered at an $x_0\in {\cal E}$. The $n$-dimensional real Euclidean space is denoted by $\mathbb{R}^n$, and we also use $\langle\cdot,\cdot\rangle$ and $\|\cdot\|$ to denote the standard inner product and norm on $\mathbb{R}^n$ by an abuse of notation. For an $x\in \mathbb{R}^n$, we let $\|x\|_p := (\sum_{i=1}^n|x_i|^p)^{1/p}$ denote the $p$-norm for $p\in [1,\infty)$; notice that $\|x\| = \|x\|_2$. Finally, for an index set $J$, we denote its cardinality by $|J|$.

For a convex function $f:{\cal E}\to \mathbb{R}$, its recession function $f^\infty$ is defined as $f^\infty(y) := \sup_{\lambda > 0}\frac{f(x+\lambda y) - f(x)}{\lambda}$ for any $x\in {\cal E}$; it is known that this definition is independent of the choice of $x\in {\cal E}$.
For a closed convex set $C\subseteq {\cal E}$, we let $\ri C$ denote its relative interior, and we let ${\rm d}(x,C) := \inf_{y\in C}\|x - y\|$ denote the distance from an $x\in {\cal E}$ to $C$. For a closed convex cone $K\subseteq\mathcal{E}$, we say that a closed convex cone $F$ is a face of $K$ if $F\subseteq K$ and satisfies the following property:
\begin{displaymath}
    x,y\in K,\ \ x+y\in F\implies x,y\in F.
\end{displaymath}
A face $F$ is said to be proper if $F\neq K$, and is nontrivial if $F\neq K\cap (-K)$ and $F\neq K$. We say that $F$ is an exposed face if there exists $z\in K^*$ such that $F=K\cap\{z\}^\perp$, where $K^*:=\{z\in\mathcal{E}\mid\langle x,z\rangle\geq0\ \ \ \forall x\in K\}$ is the dual cone of $K$.

Next, we present some preliminary results that will be used throughout the paper.
We first prove a simple lemma that allows one to ``replace" sets in an intersection. 
\begin{lemma}[Replacement in intersection]\label{replacing lemma}
Let $J$ be an index set and $C_i^1,C_i^2\subseteq\mathcal{E}$ for each $i\in J$. If $\cap_{i\in J}C_i^1=C_j^2\cap(\cap_{i\in J\setminus\{j\}}C_i^1)$ and $C_j^2\subseteq C_j^1$ for every $j\in J$, then $\cap_{i\in J}C_i^1=\cap_{i\in J}C_i^2.$
\end{lemma}
\begin{proof}
    It suffices to show that $\cap_{i\in J}C_i^1\subseteq\cap_{i\in J}C_i^2$. To this end, take any $x\notin\cap_{i\in J}C_i^2$. Then there exists a $j\in J$ such that $x\notin C_j^2$, and hence $x\notin C_j^2\cap(\cap_{i\in J\setminus\{j\}}C_i^1)=\cap_{i\in J}C_i^1$. 
\end{proof} 

We now recall some results concerning error bounds. The first result states that a Lipschitz error bound holds for systems of convex sets satisfying a constraint qualification. 
\begin{proposition}[{\cite[Corollary 3]{bauschke1999strong}}]\label{interior_eb}
    Let $C_1,\dots,C_m\subseteq\mathcal{E}$ be convex sets such that $C_1,\dots,C_r$ are polyhedral for some $r\le m$. If
    \begin{displaymath}
        \left(\cap_{i=1}^rC_i\right)\cap\left(\cap_{i=r+1}^m\ri C_i\right)\neq\emptyset,
    \end{displaymath}
    then for every bounded set $B$ there exists $\kappa_B>0$ such that
    \begin{displaymath}
        \mathrm{d}(x,\cap_{i=1}^mC_i)\leq\kappa_B\max_{i\in[m]}\mathrm{d}(x,C_i)\quad\forall x\in B.
    \end{displaymath}
\end{proposition}
The next result concerns error bounds under  Slater’s condition.
\begin{proposition}[{\cite[Theorem 2]{robinson1976regularity}}]\label{interior_eb2}
    Let $f:\mathcal{E}\to \mathbb{R}$ be a convex function. Suppose that there exists an $x_0\in\mathcal{E}$ such that $f(x_0)<0$. Then for every bounded set $B$ there exists $\kappa_B>0$ such that
    \begin{displaymath}
        \mathrm{d}(x,\{z\mid f(z)\leq0\})\leq\kappa_B[f(x)]_+\quad\forall x\in B.
    \end{displaymath}
\end{proposition}


Finally, we recall the following error bound result concerning convex polynomials, which is a direct adaptation of \cite[Theorem 4.3]{yang2009error}.
\begin{proposition}\label{Yang poly lemma}
    Let $f=\sum_{i=2}^df^i$ be a convex polynomial on $\mathbb{R}^n$, where $f^i$ is an $i$-th order homogeneous polynomial for each $2\leq i\leq d$. If $f(x)>0$ for all $x\neq0$, then there exists a $\kappa>0$ such that
    \begin{displaymath}
    \|x\|\leq\kappa\left(f(x)\right)^{\frac{1}{d}}\quad\forall\|x\|<1.
    \end{displaymath}
\end{proposition}
\begin{proof}
Noting that $f(x)>0$ for all $x\neq0$ and $f(0) = 0$, we have $f^\infty(y) = \sup_{t > 0}\frac{f(ty)}{t} > 0$ for all $y\neq 0$, showing that $\{z\mid f^\infty(z)\le 0\} = \{0\}$. The conclusion now follows directly from \cite[Theorem 4.3]{yang2009error}, since the conditions in \cite[Eq.~(4.1)]{yang2009error} are satisfied.
\end{proof}

\section{Error bound and residual functions}\label{sec3}

In this section, we develop a systematic scheme for deriving error bounds for a feasible CI system \eqref{CI system} based on a new object called error-bound residual function. These functions are defined according to a certain decomposition of the index set $[m]$, based on whether the inequalities are {\em singular}. To proceed, we first recall the following notions of singular inequalities and systems, which are taken from \cite[page 3]{wang1994global}. 

\begin{definition}[Singular and nonsingular inequalities]
    Consider a CI system $\{f_i\leq0,i\in[m]\}$ with nonempty solution set. An inequality $f_j(x)\le0$ is said to be singular if $f_j(\hat x)=0$ for each solution $\hat x$ to the CI system $\{f_i\leq0,i\in[m]\}$, i.e.,
    \[
    \cap_{i\in[m]}\{z\mid f_i(z)\leq0\}\subseteq \{z\mid f_j(z)=0\}.
    \]
    An inequality $f_j(x)\leq0$ is said to be nonsingular if there is a solution $\hat x$ to the CI system $\{f_i\leq0,i\in[m]\}$ such that $f_j(\hat x)<0$, i.e.,
    \[
    (\cap_{i\in[m]}\{z\mid f_i(z)\leq0\})\cap \{z\mid f_j(z)<0\}\neq\emptyset.
    \]
    The CI system $\{f_i\leq0,i\in[m]\}$ is said to be singular (resp., nonsingular) if every inequality $f_i(x)\leq0$ in $\{f_i\leq0,i\in[m]\}$ is singular (resp., nonsingular).
    We say that an index set $J\subseteq[m]$ is singular (resp., nonsingular) in a CI system $\{f_i\leq0,i\in [m]\}$ if each inequality 
    $f_i(x)\leq0$, $i\in J$, is singular (resp., nonsingular) in this system. 
\end{definition}

Throughout this paper, for notational simplicity, for a finite index set $J$, we write $\{f_{J}\leq0\}$ to mean $\{f_i\leq0,i\in J\}$.

The following lemma describes a useful way to (re)group the inequalities in a CI system. It is a variant of the decomposition of $[m]$ given in \cite[Lemma 2.5]{wang1994global}. The main differences lie in items (ii) and (iv): the former permits the assignment of a possibly proper subset $J^j_k$ of $J_k$ to each index $j\in J_k$ while one has to set $J^j_k \equiv J_k$ in \cite[Lemma 2.5]{wang1994global}, and the latter states that one can force exactly one of $J_1$ and $I_1$ to be empty in the presence of nonsingular inequalities. The additional property of the $J_k$ guaranteed in item (ii) will be exploited to control the regularity of the inequality system under the lifting operation (see Theorem~\ref{lift degree} below), and we will exploit item (iv) to identify the base cases for our inductive derivation of error bound later (see Theorem~\ref{error bound framework} below). The proof of this lemma is presented in appendix \ref{AppendixA}.

\begin{lemma}\label{relation decom}
    Consider a CI system $\{f_i\leq0,i\in[m]\}$ with nonempty solution set. 
    Then we have the decomposition 
    \[
    [m]=\mathcal{I} \cup \left(\bigcup_{l=1}^{\ell} (J_l\cup I_l)\right),
    \]
    for some $\ell \geq1$ with mutually disjoint and possibly empty ${\cal I}$, $J_l$ and $I_l$ for $l=1,\dots,\ell$, such that for each $k=1,\dots,\ell$,\footnote{When $I_k$ (resp., $J_k$) is empty, we interpret that item (i) (resp., item (ii)) holds vacuously.}
    \begin{enumerate}[{\rm (i)}]
    \item $\{f_{\cup_{l=1}^{k-1}(J_l\cup I_l)\cup J_k\cup \{i\}}\leq 0\}$ is singular for each $i\in I_k$;
    \item $\forall j\in J_k$, there exists an index set $J_k^j\subseteq J_k$ strictly containing $j$ such that $\{f_{\cup_{l=1}^{k-1}(J_l\cup I_l)\cup J_k^j}\leq 0
    \}$ is singular, and each index in $J_k^j\setminus\{j\}$ is nonsingular in the system $\{f_{\cup_{l=1}^{k-1}(J_l\cup I_l)\cup J_k^j\setminus\{j\}}\leq0\}$;
    \item each index in $\mathcal{I}$ is nonsingular in the original system $\{f_i\leq0,i\in[m]\}$;
    \item if $\mathcal{I}\neq[m]$, then one and only one of $J_1$ and $I_1$ is empty;
    \item either $J_k$ or $I_k$ could be empty. But $J_k\cup I_k$ is nonempty for each $k=1,\dots,\ell$ if $\mathcal{I}\neq[m]$.
    \end{enumerate}
\end{lemma}
\begin{remark}\label{relation decom remark}
    Let $k\geq1$ be such that $J_1,I_1,\dots,J_k,I_k$ satisfying items (i) and (ii) in Lemma~\ref{relation decom} exist. We have the following observations.
    \begin{enumerate}
        \item[(a)] When $I_k\neq\emptyset$, item (i) implies that for each $j\in I_k$, we have $f_{\hat j}(x)=0$ for each $\hat j\in \cup_{l=1}^{k-1}(J_l\cup I_l)\cup J_k\cup \{j\}$ and all $x\in\cap_{i\in \cup_{l=1}^{k-1}(J_l\cup I_l)\cup J_k\cup\{j\}}\{z\mid f_i(z)\leq0\}$. Then, $f_{\hat j}(x)=0$ for all $x\in\cap_{i\in\cup_{l=1}^{k}(J_l\cup I_l)}\{z\mid f_i(z)\leq0\}$, which implies that $\{f_{\cup_{l=1}^{k}(J_l\cup I_l)}\leq0\}$ is singular.
        
        When $J_k\neq \emptyset$, item (ii) implies that for each $j\in J_k$, we have $f_{\hat j}(x)=0$ for each $\hat j\in \cup_{l=1}^{k-1}(J_l\cup I_l)\cup J_k^j$ and all $x\in\cap_{i\in \cup_{l=1}^{k-1}(J_l\cup I_l)\cup J_k^j}\{z\mid f_i(z)\leq0\}$. Then, $f_{\hat j}(x)=0$ for all $x\in\cap_{i\in\cup_{l=1}^{k-1}(J_l\cup I_l)\cup J_k}\{z\mid f_i(z)\leq0\}$, which implies that $\{f_{\cup_{l=1}^{k-1}(J_l\cup I_l)\cup J_k}\leq0\}$ is singular.
        \item[(b)] We discuss the main differences between $J_k$ and $I_k$. Specifically, whenever we add any index from $I_k$, the system remains singular (see item (i)). On the other hand, removing an index from $J_k^j\subseteq J_k$ results in $J_k^j\setminus\{j\}$ being nonsingular in the system $\{f_{\cup_{l=1}^{k-1}(J_l\cup I_l)\cup J_k^j\setminus\{j\}}\leq0\}$ (see item (ii)).
    \end{enumerate}
\end{remark}



We give an example to illustrate how the decomposition in Lemma~\ref{relation decom} works. 
\begin{example}
Consider
\begin{equation}\label{example decom}
    \begin{aligned}
        &f_1(x):=\|x\|-1\leq0,\\
        &f_2(x):=x_1-x_2\leq0,\\
        &f_3(x):=-x_1+x_2\leq0,\\
        &f_4(x)=|x_1+x_2|\leq0,
    \end{aligned}
\end{equation}
where $x=(x_1,x_2)\in \mathbb{R}^2$. We can see that the only solution is $(0,0)$. The nonsingular inequality is $f_1(x)\leq0$ so $\mathcal{I}=\{1\}$. Then since $\{f_{\{2,3\}}\leq0\}$ is singular while $\{f_2\leq0\}$ and $\{f_3\leq0\}$ are nonsingular, one can choose $J_1=\{2,3\}$ with $J_1^2=J_1^3=\{2,3\}$, and let $I_1=\emptyset$. The unique remaining inequality is $f_4(x)\leq0$ so we let $J_2=\emptyset$ and $I_2=\{4\}$.
\end{example}


Equipped with the decomposition of $[m]$ for the CI system described in Lemma~\ref{relation decom}, we next develop our main machinery for deriving error bounds. First, we introduce in the next definition two notions of residual functions that relate the distance to the set defined by the whole CI system to those to the sets defined by its subsystems. The difference between the two notions lies in whether we measure the distance to the constituent set directly (forward error) or use the function value as a surrogate measure (backward error).
\begin{definition}[Error-bound residual functions]\label{partial residual function}
    Consider two CI systems $\{g\le0\}$ and $\{h\leq0\}$, where $g$ and $h$ are vector-valued functions with each component function being convex. Let $x_0\in\{z\mid g(z)\leq0\}\cap\{z\mid h(z)\leq0\}$ and $r>0$. 
    \begin{enumerate}
    \item[(a)] We say that $\Phi_{g,h}^{x_0,r}: \mathbb{R}_+\to \mathbb{R}_+$ is a forward-backward error-bound residual function ($\FBERF$) for $\{g\le 0\}$ and $\{h\le 0\}$ on ${\rm B}(x_0,r)$ if it satisfies the following two properties:
    \begin{enumerate}
        \item[(i)] $\Phi_{g,h}^{x_0,r}$ is nonnegative, nondecreasing and $\Phi_{g,h}^{x_0,r}(0)=0$.
        \item[(ii)] The following implication holds for all $\epsilon\geq0$ and $x\in \mathrm{B}(x_0,r)$:
    \begin{align*}
        \mathrm{d}(x&,\{z\mid g(z)\leq0\})\leq\epsilon,\quad\|[h(x)]_+\|\leq\epsilon\\&\implies  \mathrm{d}(x,\{z\mid g(z)\leq0\}\cap\{z\mid h(z)\leq0\})\leq \Phi^{x_0,r}_{g,h}(\epsilon).
    \end{align*}
    \end{enumerate}
    
    \item[(b)] We say that $\phi^{x_0,r}_{g,h}:\mathbb{R}_+\to\mathbb{R}_+$ is a backward-backward error-bound residual function ($\BBERF$) for $\{g\le 0\}$ and $\{h\le 0\}$ on ${\rm B}(x_0,r)$ if it satisfies the following two properties:
    \begin{enumerate}
        \item[(i)]$\phi^{x_0,r}_{g,h}$ is nonnegative, nondecreasing and $\phi^{x_0,r}_{g,h}(0)=0$.
        \item[(ii)] The following implication holds for all $\epsilon\geq0$ and $x\in \mathrm{B}(x_0,r)$:
    \begin{align*}
        \|[g(x)]_+\|&\leq\epsilon,\quad\|[h(x)]_+\|\leq\epsilon\\&\implies  \mathrm{d}(x,\{z\mid g(z)\leq0\}\cap\{z\mid h(z)\leq0\})\leq \phi^{x_0,r}_{g,h}(\epsilon).
    \end{align*}
    \end{enumerate}
    \end{enumerate}
\end{definition}
Similar to the discussion in \cite[Section~3.2]{lourencco2021amenable},
the existence of $\Phi_{g,h}^{x_0,r}$ (i.e., $\FBERF$ for $\{g\leq0\}$ and $\{h\leq0\}$ on ${\rm B}(x_0,r)$) can be shown by considering the optimization problem:
    \begin{align*}
    \sup_v\ &\mathrm{d}(v,\{z\mid g(z)\leq0\}\cap\{z\mid h(z)\leq0\}) \\
    \quad 
    \text{s.t.}\ &\mathrm{d}(v,\{z\mid g(z)\leq0\})\leq\epsilon, \\
    &\|[h(v)]_+\|\leq\epsilon,\ \ v\in \mathrm{B}(x_0,r).
    \end{align*}
The optimal value is finite because the objective function is continuous and real-valued, and the feasible region of this optimization problem is a nonempty bounded set due to the last constraint. We let $\Phi_{g,h}^{x_0,r}(\epsilon)$ be the optimal value of this optimization problem, and one can check that it satisfies items (i) and (ii) in Definition~\ref{partial residual function}(a). The existence of $\BBERF$ for $\{g\leq0\}$ and $\{h\leq0\}$ on ${\rm B}(x_0,r)$ can be established in a similar way. 

The next remark specializes the notions of error-bound residual functions to the decomposition of $[m]$ for the CI system in Lemma~\ref{relation decom}.
\begin{remark}[Error-bound residual functions associated with the decomposition in Lemma~\ref{relation decom}]\label{partial residual function remark}
    Consider a CI system $\{f_i\leq0,i\in[m]\}$. Let $x_0\in\{z\mid f_i(z)\leq0,i\in[m]\}$, $r>0$ and $[m]=\mathcal{I} \cup \left(\bigcup_{l=1}^{\ell} (J_l\cup I_l)\right)$ with $\ell \ge 1$ be a decomposition given by Lemma~\ref{relation decom}. Recall that if ${\cal I}\neq[m]$, then one and only one of $J_1$ and $I_1$ is nonempty, and we let
    \[
        \phi_{\mathcal{I}}:= 
        \begin{cases}
        \phi_{f_\mathcal{I},f_{J_1}}^{x_0,r} & \text{if } J_1\neq\emptyset, \\
        \phi_{f_\mathcal{I},f_{I_1}}^{x_0,r} & \text{if } I_1\neq\emptyset,
        \end{cases}
    \]  
    where we set $f_{\cal I} := -1$ when ${\cal I} = \emptyset$ in the above definition.
    If $\mathcal{I}=[m]$ (and hence $I_1=J_1=\emptyset$), to be consistent with the definitions of $\BBERF$, in view of the definition of ${\cal I}$ and Proposition~\ref{interior_eb2}, one can take $\phi_{\mathcal{I}}(\epsilon)=\kappa_{\mathcal I} \, \epsilon$ for some $\kappa_{\mathcal I}>0$, and we define it this way throughout for simplicity. 

    We also write for each $k\ge 2$, when $J_k\neq \emptyset$ and, resp., $I_k\neq \emptyset$, that 
    \[
\Phi_{J_k} := \Phi^{x_0,r}_{f_{\mathcal{I}\cup \left(\cup_{l=1}^{k-1} (J_l\cup I_l)\right)},f_{J_k}}
\ \ {\rm and,\ resp.,}\ \ 
\Phi_{I_k} := \Phi^{x_0,r}_{f_{\mathcal{I}\cup \left(\cup_{l=1}^{k-1} (J_l\cup I_l)\right)\cup J_k},f_{I_k}}.
    \]
    If $J_k$ (resp., $I_k$) is empty for some $k\geq2$, to be consistent with the definition of $\FBERF$, one can take $\Phi_{J_k}(\epsilon)=\epsilon$ (resp., $\Phi_{I_k}(\epsilon)=\epsilon$), 
    and we define it this way throughout for simplicity.
\end{remark}

We next recall the notions of positively rescaled shift and diamond composition, which were used in \cite{lindstrom2023error,lourencco2021amenable} to compose and rescale facial residual functions to establish error bounds for conic feasibility problems. Specifically, we say that a function $\tilde\psi$ is a positively rescaled shift of a function $\psi:\mathbb{R}_+\to \mathbb{R}_+$ if there are constants $M_1$, $M_2>0$ and $M_3\geq0$ such that
\begin{displaymath}
    \tilde \psi(a)=M_2\psi(M_1a)+M_3a\quad \forall a \in\mathbb{R}_+.
\end{displaymath} 
In addition, for functions $\psi:\mathbb{R}_+\to\mathbb{R}_+$ and $\phi:\mathbb{R}_+\to\mathbb{R}_+$, their diamond composition $\psi\diamond \phi$ is defined as the function satisfying:
\begin{displaymath}
    (\psi\diamond \phi)(a)=\psi(a+\phi(a))\quad\forall a\in\mathbb{R}_+.
\end{displaymath}
Note that the above composition is not associative in general. When there are functions $\psi_i:\mathbb{R}_+\to\mathbb{R}_+,i=1,\dots,m$ with $m\geq3$, we define $\psi_m\diamond\cdots\diamond \psi_1$ inductively as the function $\varphi_m$ such that
\begin{align*}
    \varphi_1:=\psi_1 \ \ {\rm and}\ \ \varphi_i:=\psi_i\diamond\varphi_{i-1},\quad i\in\{2,\dots,m\}.
\end{align*}
In other words, we define $\psi_m\diamond \psi_{m-1}\diamond\cdots\diamond \psi_2\diamond \psi_1:=\psi_m\diamond(\psi_{m-1}\diamond(\cdots(\psi_2\diamond \psi_1)))$.

We demonstrate in the following theorem, with the decomposition of $[m]$ for a CI system in Lemma~\ref{relation decom}, how
positively rescaled shifts of error-bound residual functions can be combined via the diamond composition to yield an error bound of the CI system.
\begin{theorem}[Building error bound from error-bound residual functions]\label{deduce error bound}
    Consider a CI system $\{f_i\leq0,i\in[m]\}$ with nonempty solution set $S$. Let $x_0\in S$ and $r>0$. Let $[m]=\mathcal{I}\cup \left(\cup_{l=1}^{\ell} (J_l\cup I_l)\right)$ with $\ell\geq1$ be a decomposition given in Lemma~\ref{relation decom}. Let $\phi_{\mathcal{I}},\Phi_{J_k},\Phi_{I_k}$ with $2\leq k\leq \ell$ be defined in Remark~\ref{partial residual function remark}. Then there is a positively rescaled shift of $\phi_{\mathcal{I}}$ (resp., $\Phi_{J_k}$, $\Phi_{I_k}$), which we still denote by $\phi_{\mathcal{I}}$ (resp., $\Phi_{J_k}$, $\Phi_{I_k}$) with an abuse of notation, such that for all $\epsilon\geq0$ and $x\in\mathrm{B}(x_0,r)$:
    \begin{displaymath}
        [f_i(x)]_+\leq\epsilon\quad\forall i\in[m]\implies\mathrm{d}(x,S)\leq\varphi(\epsilon),
    \end{displaymath}
    where $\varphi=\Phi_{I_\ell}\diamond\Phi_{J_\ell}\diamond\cdots\diamond\Phi_{I_2}\diamond\Phi_{J_2}\diamond\phi_{\mathcal{I}}$ if $\ell\geq2$ and ${\cal I} \neq [m]$. If $\ell=1$ or ${\cal I} = [m]$, we let $\varphi=\phi_{\mathcal{I}}$.
\end{theorem}
\begin{proof}
Let $\epsilon \ge 0$
 and consider any $x\in\mathrm{B}(x_0,r)$ such that $[f_i(x)]_+\leq\epsilon$ for every $i\in[m]$. We will derive an upper bound for $\mathrm{d}(x,S)$ in terms of $\epsilon$, leveraging the decomposition of $[m]$ given in Lemma~\ref{relation decom} and an induction procedure.
 
For the decomposition of $[m]$, if $J_1\neq\emptyset$, i.e., $\mathcal{I}\neq[m]$ and $I_1=\emptyset$, we have from the definition of $\phi_{\cal I}$ in Remark~\ref{partial residual function remark} that
\begin{align}
    \mathrm{d}(x,\{z\mid f_{\mathcal{I}\cup J_1}(z)\leq0\})&=\mathrm{d}(x,\{z\mid f_\mathcal{I}(z)\leq0\}\cap\{z\mid f_{J_1}(z)\leq0\})\notag\\
    & \le \phi_{\cal I}(\max\{\|[f_{\cal I}(x)]_+\|,\|[f_{J_1}(x)]_+\|\})\notag\\
    &\le \phi_{\mathcal{I}}(\sqrt{|{\cal I}|}\epsilon + \sqrt{|J_1|}\epsilon), \notag
\end{align}
where the second inequality holds because $[f_i(x)]_+\leq\epsilon$ for every $i\in[m]$ and $\phi_{\cal I}$ is monotone. Define $\widehat{\phi}_{\mathcal{I}}(\epsilon):= \phi_{\mathcal{I}}(\sqrt{|{\cal I}|}\epsilon + \sqrt{|J_1|}\epsilon)$, which is a positively rescaled shift of $\phi_{\mathcal{I}}$. Using $\phi_{\mathcal{I}}$ again to denote this positively rescaled shift by an abuse of notation, we obtain the following
\begin{align}\label{relationhehe1}
    \mathrm{d}(x,\{z\mid f_{\mathcal{I}\cup J_1}(z)\leq0\})
    &\le \phi_{\mathcal{I}}(\epsilon).
\end{align}
Next, when $I_1\neq\emptyset$, i.e., $\mathcal{I}\neq[m]$ and $J_1=\emptyset$, we see from the definition of $\phi_{\cal I}$ in Remark~\ref{partial residual function remark} that
    \begin{align}
    \mathrm{d}(x,\{z\mid f_{\mathcal{I}\cup I_1}(z)\leq0\})&=\mathrm{d}(x,\{z\mid f_\mathcal{I}(z)\leq0\}\cap\{z\mid f_{I_1}(z)\leq0\})\notag\\
    &\le \phi_{\cal I}(\max\{\|[f_{\cal I}(x)]_+\|,\|[f_{{I}_1}(x)]_+\|\})\notag\\
    &\le \phi_{\mathcal{I}}(\sqrt{|{\cal I}|}\epsilon + \sqrt{|{I}_1|}\epsilon), \notag
    \end{align}
where the second inequality holds because $[f_i(x)]_+\leq\epsilon$ for every $i\in[m]$ and $\phi_{\cal I}$ is monotone. As before, by applying a positively rescaled shift and with an abuse of notation, we deduce 
\begin{equation}\label{relationhehe2}
\mathrm{d}(x,\{z\mid f_{\mathcal{I}\cup I_1}(z)\leq0\}) \le \phi_{\mathcal{I}}(\epsilon).
\end{equation}

Finally, observe that the same inequalities hold when $\mathcal{I}=[m]$ thanks to Proposition~\ref{interior_eb2} as we have defined the corresponding $\BBERF$ 
to be the identity mapping up to a positive scaling (see Remark~\ref{partial residual function remark}). 

Thus, if $\ell = 1$ or ${\cal I} = [m]$, the desired conclusion follows immediately from \eqref{relationhehe1} and \eqref{relationhehe2}. We next consider the case ${\cal I}\neq [m]$ and $\ell\geq2$. When $J_2\neq \emptyset$ in the decomposition of $[m]$, we have from the definition of $\Phi_{J_2}$ in Remark~\ref{partial residual function remark} that
\begin{align}\label{relationhaha1}
    \mathrm{d}(x&,\{z\mid f_{\mathcal{I}\cup J_1\cup I_1\cup J_2}(z)\leq0\})\notag\\&=\mathrm{d}(x,\{z\mid f_{\mathcal{I}\cup J_1\cup I_1}(z)\leq0\}\cap\{z\mid f_{J_2}(z)\leq0\})\notag\\
    &\le \Phi_{J_2}(\max\{\mathrm{d}(x,\{z\mid f_{\mathcal{I}\cup J_1\cup I_1}(z)\leq0\}),\|[f_{J_2}(x)]_+\|\})\notag\\
    &\overset{\mathrm{(a)}}{\leq}\Phi_{J_2}(\phi_{\mathcal{I}}(\epsilon)+\sqrt{|J_2|}\epsilon)
    \overset{\mathrm{(b)}}{=}\Phi_{J_2}\diamond\phi_{\mathcal{I}}(\epsilon),
\end{align}
where (a) holds due to the fact that $\mathrm{d}(x,\{z\mid f_{\mathcal{I}\cup J_1\cup I_1}(z)\leq0\})\leq\phi_{\mathcal{I}}(\epsilon)$ (see \eqref{relationhehe1} and \eqref{relationhehe2}, and recall Lemma~\ref{relation decom}(iv)), $[f_i(x)]_+\le \epsilon$ for $i\in J_2$, and the monotonicity of $\Phi_{J_2}$, and (b) holds upon applying a positively rescaled shift and an abuse of notation. Note that the same inequality trivially holds when $J_2=\emptyset$ as we have defined the corresponding $\FBERF$ to be the identity mapping (see Remark~\ref{partial residual function remark}).

Next, when $I_2\neq\emptyset$, we have from the definition of $\Phi_{I_2}$ in Remark~\ref{partial residual function remark} that
\begin{align*}
    \mathrm{d}(x&,\{z\mid f_{\mathcal{I}\cup\left(\cup_{l=1}^{2} (J_l\cup I_l)\right)}(z)\leq0\})\\&=\mathrm{d}(x,\{z\mid f_{\mathcal{I}\cup J_1\cup I_1\cup J_2}(z)\leq0\}\cap\{z\mid f_{I_2}(z)\leq0\})\\
    &\le \Phi_{I_2}(\max\{\mathrm{d}(x,\{z\mid f_{\mathcal{I}\cup J_1\cup I_1\cup J_2}(z)\leq0\}),\|[f_{I_2}(x)]_+\|\})\\
    &\overset{\mathrm{(a)}}{\leq}\Phi_{I_2}(\Phi_{J_2}\diamond\phi_{\mathcal{I}}(\epsilon)+\sqrt{|I_2|}\epsilon)
    \overset{(b)}{=}\Phi_{I_2}\diamond\Phi_{J_2}\diamond\phi_{\mathcal{I}}(\epsilon),
\end{align*}
where (a) holds due to \eqref{relationhaha1}, the fact that $[f_i(x)]_+\le \epsilon$ for $i\in I_2$, and the monotonicity of $\Phi_{I_2}$, and (b) holds upon applying a positively rescaled shift and an abuse of notation. Note that the same inequality trivially holds when $I_2=\emptyset$ as we have defined the corresponding $\FBERF$ to be the identity mapping (see Remark~\ref{partial residual function remark}).

Now we consider $J_k$ and $I_k$ for $3\le k\le \ell$. Suppose that we have already established 
\begin{equation}\label{relationhaha2}
\mathrm{d}(x,\{z\mid f_{\mathcal{I}\cup\left(\cup_{l=1}^{k-1} (J_l\cup I_l)\right)}(z)\leq0\})\leq\Phi_{I_{k-1}}\diamond\cdots\diamond\Phi_{J_2}\diamond\phi_{\mathcal{I}}(\epsilon)
\end{equation}
where each $\phi_{\mathcal{I}}$, $\Phi_{J_l}$, $\Phi_{I_l}$, $l= 1,\ldots,k-1$, is a suitable positively rescaled shift. Then when $J_k\neq\emptyset$, in the decomposition of $[m]$, we have from the definition of $\Phi_{J_k}$ in Remark~\ref{partial residual function remark} that
\begin{align}\label{relationhaha3}
    \mathrm{d}(x&,\{z\mid f_{\mathcal{I}\cup\left(\cup_{l=1}^{k-1} (J_l\cup I_l)\right)\cup J_k}(z)\leq0\})\notag\\&=\mathrm{d}(x,\{z\mid f_{\mathcal{I}\cup\left(\cup_{l=1}^{k-1} (J_l\cup I_l)\right)}(z)\leq0\} \cap\{z\mid f_{J_k}(z)\leq0\})\notag\\
    &\le \Phi_{J_k}(\max\{\mathrm{d}(x,\{z\mid f_{\mathcal{I}\cup\left(\cup_{l=1}^{k-1} (J_l\cup I_l)\right)}(z)\leq0\}),\|[f_{J_k}(x)]_+\|\})\notag\\
    &\overset{\mathrm{(a)}}{\leq}\Phi_{J_{k}}(\Phi_{I_{k-1}}\diamond\cdots\diamond\Phi_{J_2}\diamond\phi_{\mathcal{I}}(\epsilon)+\sqrt{|J_k|}\epsilon)
    \overset{\mathrm{(b)}}{=}\Phi_{J_k}\diamond\Phi_{I_{k-1}}\diamond\cdots\diamond\Phi_{J_2}\diamond\phi_{\mathcal{I}}(\epsilon),
\end{align}
where (a) holds due to \eqref{relationhaha2}, the fact that $[f_i(x)]_+\le \epsilon$ for $i\in J_k$, and the monotonicity of $\Phi_{J_k}$, and (b) holds upon applying a positively rescaled shift and an abuse of notation. Note that the same inequality trivially holds when $J_k=\emptyset$ as we have defined the corresponding $\FBERF$ to be the identity mapping (see Remark~\ref{partial residual function remark}). 

Finally, when $I_k\neq\emptyset$, we have from the definition of $\Phi_{I_k}$ in Remark~\ref{partial residual function remark} that
\begin{align*}
    \mathrm{d}(x&,\{z\mid f_{\mathcal{I}\cup\left(\cup_{l=1}^{k} (J_l\cup I_l)\right)}(z)\leq0\})\\&= \mathrm{d}(x,\{z\mid f_{\mathcal{I}\cup\left(\cup_{l=1}^{k-1} (J_l\cup I_l)\right)\cup J_k}(z)\leq0\}\cap\{z\mid f_{I_k}(z)\leq0\})\\
    &\le \Phi_{I_k}(\max\{\mathrm{d}(x,\{z\mid f_{\mathcal{I}\cup\left(\cup_{l=1}^{k-1} (J_l\cup I_l)\cup J_k\right)}(z)\leq0\}),\|[f_{I_k}(x)]_+\|\})\\
    &\overset{\mathrm{(a)}}{\leq}\Phi_{I_k}(\Phi_{J_k}\diamond\cdots\diamond\Phi_{J_2}\diamond\phi_{\mathcal{I}}(\epsilon)+\sqrt{|I_k|}\epsilon)
    \overset{\mathrm{(b)}}{=}\Phi_{I_k}\diamond\Phi_{J_k}\diamond\cdots\diamond\Phi_{J_2}\diamond\phi_{\mathcal{I}}(\epsilon),
\end{align*}
where (a) holds due to \eqref{relationhaha3}, the fact that $[f_i(x)]_+\le \epsilon$ for $i\in I_k$, and the monotonicity of $\Phi_{I_k}$, and (b) holds upon applying a positively rescaled shift and an abuse of notation. Note that the same inequality trivially holds when $I_k=\emptyset$ as we have defined the corresponding $\FBERF$ to be the identity mapping (see Remark~\ref{partial residual function remark}). 

The desired conclusion now follows immediately from the above discussion.
\end{proof}
From Theorem~\ref{deduce error bound}, we observe that the objects that actually affect the order of $\epsilon$ are those {\em nontrivial} error-bound residual functions among $\phi_{\mathcal{I}},\Phi_{J_2},\dots,\Phi_{I_\ell}$ (i.e., those that are not positive multiples of the identity map). Accordingly, we introduce a key quantity that provides an upper bound on the number of possibly nontrivial error-bound residual functions.
\begin{definition}[Singularity degree]\label{singularity degree}
    For a CI system $\{f_i\leq0,i\in[m]\}$ with nonempty solution set, we define the singularity degree $v$ as the infimum of the number of nonempty index sets among $J_1,I_1,\dots,J_\ell,I_\ell$ in all possible decompositions of the form described in Lemma~\ref{relation decom}. 
\end{definition}
For example, the singularity degree $v$ of \eqref{example decom} is 2. Indeed, since $J_1$ and $I_2$ are nonempty in the decomposition we gave, the singularity degree $v\leq2$. In addition, if we let $J_1=\{2,3,4\}$, then the facts that $\{f_{\{2,3\}}\leq0\}$
is singular, $\{f_{\{3,4\}}\leq0\}$
is not singular and $\{f_{\{2,4\}}\leq0\}$
is not singular indicate that there is no appropriate candidate for $J_1^4$, which implies that item (ii) in Lemma~\ref{relation decom} fails. Moreover, if we let $I_1=\{2,3,4\}$, then the fact that $\{f_2\leq0\}$ has a Slater point causes item (i) in Lemma~\ref{relation decom} to fail. Thus, $\{2,3,4\}$ cannot be put in one index set $J_1$ or $I_1$, which implies that $v\geq2$.

Definition~\ref{singularity degree} is different from the degree of singularity defined in \cite[page 7]{wang1994global}. The principal distinction lies in the fact that the latter definition pertains to the number of nonlinear inequalities within a subsystem of $\{f_i\leq0,i\in[m]\}$. 
On the other hand, our error-bound residual functions do not consider linear constraints separately as special objects.


Finally, in view of Theorem~\ref{deduce error bound}, we see that if we can calculate all the error-bound residual functions, then we can derive the error bound of the CI system. We discuss computation of error-bound residual functions in the next section.

\section{Computing error-bound residual functions}\label{sec4}

In this section, we study how error-bound residual functions can be computed explicitly under additional structural assumptions. Specifically, we consider the following assumption, which asserts the existence of a specific family of polyhedral sets when $f(x_0) = 0$. We will illustrate how error-bound residual functions required in Theorem~\ref{deduce error bound} can be computed for deriving error bound for the CI system $\{f_i\le 0,i\in [m]\}$ under this assumption. Concrete examples of CI systems that satisfy this assumption will be presented in Sections~\ref{sec4.2} and \ref{sec4.1}.

\begin{assumption}\label{assumption 0}
For a given $x_0\in {\cal E}$, $r>0$ and a convex function $f:{\cal E}\to \mathbb{R}$ with $f(x_0)= 0$, 
we assume that there exist an index set $\Lambda$ and an indexed family of polyhedral subsets $(F_\lambda)_{\lambda\in\Lambda}$ contained in $\{z\mid f(z)=0\}$, together with nondecreasing functions $\mathfrak{g}_{\lambda}:\mathbb{R}_+\to\mathbb{R}_+$ satisfying $\mathfrak{g}_{\lambda}(0)=0$, \footnote{Here, distinct index $\lambda$ may correspond to the
same underlying set $F_{\lambda}$ but have a different associated function $\mathfrak{g}_{\lambda}$.} such that the following condition holds:
\begin{enumerate}[{\rm ({C}1)}]
        \item For each convex set $D\subseteq\cal E$ such that $x_0\in D$ and $D\cap \{z\mid f(z)\leq0\}=D\cap \{z\mid f(z)=0\}$, there  exists  $\lambda\in\Lambda$ such that
        \begin{align*}
          D\cap\{z\mid f(z)\leq0\}=D\cap F_\lambda,
        \end{align*}
        and
        \begin{align}\label{A_relation_for_proof}
           \mathrm{d}(x,F_\lambda)\leq \mathfrak{g}_{\lambda}([f(x)]_+)\ \ \ \forall x \in {\rm B}(x_0,r)\cap D.
        \end{align}        
    \end{enumerate}
\end{assumption}

In the next lemma, we present a simple property of a CI system that satisfies Assumption~\ref{assumption 0}.
\begin{lemma}[Singular systems and polyhedral sets]\label{framework lemma 1}
Consider a CI system $\{f_i\leq0,i\in[m]\}$ with a feasible $x_0$ and let $r>0$. Suppose that Assumption~\ref{assumption 0} holds with the given $x_0$ and $r > 0$ for each $f_i$ satisfying $f_i(x_0)=0$, and we denote the indexed family of polyhedral subsets therein by ${\cal F}_i$.
Let $I\subseteq[m]$ be a nonempty index set such that $\{f_I\leq0\}$ is singular. Then 
    $\{z\mid f_I(z)\leq0\}$ is a polyhedral set, and for each $j\in I$, there exist a polyhedral set $F_j\in {\cal F}_j$ and an associated ${\frak g}_{F_j}$ from Assumption~\ref{assumption 0} such that
    \begin{align*}
    \{z\mid f_I(z)\leq0\}=(\cap_{i\in I\setminus\{j\}}\{z\mid f_i(z)\leq0\})\cap F_j = \cap_{i\in I}F_i,
    \end{align*}
    and
    \begin{align*}
    \mathrm{d}(x,F_j)\leq \mathfrak{g}_{F_j}([f_j(x)]_+)
    \ \ \ \quad\forall x\in \mathrm{B}(x_0,r)\cap \{z\mid f_{I\setminus\{j\}}(z)\leq0\}.
    \end{align*}
\end{lemma}
\begin{proof}
    In view of the singularity of $\{f_I\leq0\}$, we deduce that $f_j(x)=0$ for each $j\in I$ and all $x\in\{z\mid f_I(z)\leq0\}$. This implies that $f_j(x_0) = 0$ for each $j\in I$ and
    \[
    \{z\mid f_{I\setminus\{j\}}(z)\leq0\}\cap\{z\mid f_j(z)\leq0\}=\{z\mid f_{I\setminus\{j\}}(z)\leq0\}\cap\{z\mid f_j(z)=0\} \ \ \forall j\in I.
    \]
    Then for each $j\in I$, invoking (C1) in Assumption~\ref{assumption 0} with $D=\{z\mid f_{I\setminus\{j\}}(z)\leq0\}$, we see that there exist a polyhedral set $F_j\in\mathcal{F}_j$ and an associated $\mathfrak{g}_{F_j}$ such that
    \begin{equation}\label{framework lemma 1 eq1}
    \{z\mid f_I(z)\leq0\}=(\cap_{i\in I\setminus\{j\}}\{z\mid f_i(z)\leq0\})\cap F_j,
    \end{equation}
    and
        \begin{displaymath}
            \mathrm{d}(x,F_j)\leq \mathfrak{g}_{F_j}([f_j(x)]_+)\quad\forall x\in \mathrm{B}(x_0,r)\cap \{z\mid f_{I\setminus\{j\}}(z)\leq0\}.
        \end{displaymath}
    Now, using \eqref{framework lemma 1 eq1} and Lemma~\ref{replacing lemma} with $C_i^1=\{z\mid f_i(z)\leq0\}$ and $C_i^2=F_i$, we have
    \begin{displaymath}
        \{z\mid f_I(z)\leq0\}=\cap_{i\in I}F_i.
    \end{displaymath}
    Finally, since each $F_i$ is polyhedral, we conclude that $\{z\mid f_I(z)\leq0\}$ is a polyhedral set.
\end{proof}
We specialize Lemma~\ref{framework lemma 1} with some specific choices of $I$ in the next remark.
\begin{remark}[Some intersection formulae with polyhedra]\label{framework remark 1}
    Consider a CI system $\{f_i\leq0,i\in[m]\}$ with a feasible $x_0$ and let $r>0$. Suppose that Assumption~\ref{assumption 0} holds with the given $x_0$ and $r > 0$ for each $f_i$ satisfying $f_i(x_0) = 0$, and we denote the indexed 
    family of polyhedral subsets of $\{z\mid f_i(z)=0\}$ therein by ${\cal F}_i$. Let $[m]=\mathcal{I}\cup \left(\bigcup_{l=1}^{\ell} (J_l\cup I_l)\right)$ with $\ell\geq1$ be a decomposition given in Lemma~\ref{relation decom}. For any $J\in\{J_1,I_1,\dots,J_\ell,I_\ell\}$, we use $\tilde{J}$ to denote the union of index sets {\em up to} $J$, i.e., $\tilde{J}:=J_1\cup\cdots\cup J$. 
    \begin{enumerate}[{\rm (a)}]
    \item Let $J = I_{l-1}$ for some $1\le l\le \ell$ and suppose that $J_l\neq\emptyset$.\footnote{If $l=1$, then we set $J = \tilde{J}=\emptyset$.} By Lemma~\ref{relation decom}(ii), we see that $\{f_{\tilde{J}\cup J_l^j}\leq0\}$ is singular for each $j\in J_l$. Then thanks to Lemma~\ref{framework lemma 1}, for each $j\in J_l$, there exist a polyhedral set $F_j\in {\cal F}_j$ and an associated $\mathfrak{g}_{F_j}$ such that 
    \begin{equation}\label{hahadisplay1}
        \{z\mid f_{\tilde{J}\cup J_l^j}(z)\leq0\}=(\cap_{i\in \tilde{J}\cup J_l^j\setminus\{j\}}\{z\mid f_i(z)\leq0\})\cap F_j,
    \end{equation}
    and
        \begin{equation}\label{laladisplay1}
            \mathrm{d}(x,F_j)\leq \mathfrak{g}_{F_j}([f_j(x)]_+)\quad\forall x\in\mathrm{B}(x_0,r)\cap \{z\mid f_{\tilde{J}\cup J_l^j\setminus\{j\}}(z)\leq0\},
        \end{equation}
    and $\{z\mid f_{\tilde{J}\cup J_l^j}(z)\leq0\}$ is a polyhedral set.
    
    Next, since $J_l^j\subseteq J_l$, we see from \eqref{hahadisplay1} that for each $j\in J_l$,
    \begin{displaymath}
        \{z\mid f_{\tilde{J}\cup J_l}(z)\leq0\}=(\cap_{i\in \tilde{J}\cup J_l\setminus\{j\}}\{z\mid f_i(z)\leq0\})\cap F_j.
    \end{displaymath}
    
    In view of the above display, we can apply Lemma~\ref{replacing lemma} (with $C_i^1=\{z\mid f_i(z)\leq0\}$, $C_i^2=F_i$ if $i\in J_l$ and $C_i^2=\{z\mid f_i(z)\leq0\}$ if $i\in\tilde{J}$) to deduce that
    \begin{equation}\label{hahadisplay2}
    \{z\mid f_{\tilde{J}\cup J_l}(z)\leq0\}=\{z\mid f_{\tilde{J}}(z)\leq0\}\cap(\cap_{i\in J_l}F_i).
    \end{equation}
    \item Let $J = J_l$ for some $1\le l\le \ell$ and suppose that $I_l\neq\emptyset$. By Lemma~\ref{relation decom}(i), we see that $\{f_{\tilde{J}\cup\{j\}}\leq0\}$ is singular for each $j\in I_l$. Then applying Lemma~\ref{framework lemma 1} repeatedly with $I = \tilde{J}\cup\{j\}$ for each $j\in I_l$, we conclude that for each $j\in I_l$, there exist a polyhedral set $F_j\in {\cal F}_j$ and an associated $\mathfrak{g}_{F_j}$ such that 
    \begin{equation}\label{hahadisplay3}
        \{z\mid f_{\tilde{J}\cup\{j\}}(z)\leq0\}=(\cap_{i\in \tilde{J}}\{z\mid f_i(z)\leq0\})\cap F_j,
    \end{equation}
    and
        \begin{equation}\label{laladisplay2}
            \mathrm{d}(x,F_j)\leq \mathfrak{g}_{F_j}([f_j(x)]_+)\quad\forall x\in\mathrm{B}(x_0,r)\cap \{z\mid f_{\tilde{J}}(z)\leq0\},
        \end{equation}
    and $\{z\mid f_{\tilde{J}\cup\{j\}}(z)\leq0\}$ is a polyhedral set.
    
    Taking the intersection on both sides of \eqref{hahadisplay3} over all $j\in I_l$, we obtain
    \begin{equation}\label{hahadisplay4}
    \{z\mid f_{\tilde{J}\cup I_l}(z)\leq0\}=\{z\mid f_{\tilde{J}}(z)\leq0\}\cap(\cap_{i\in I_l}F_i),
    \end{equation}
    and $\{z\mid f_{\tilde{J}\cup I_l}(z)\leq0\}$ is a polyhedral set.
    \end{enumerate}
\end{remark}

We next illustrate how one can compute the error-bound residual functions necessary for deriving error bound for CI systems under Assumption~\ref{assumption 0}.

\begin{theorem}[Error-bound residual functions]\label{error bound framework}
    Consider a CI system $\{f_i\leq0,i\in[m]\}$ with a feasible $x_0$. Let $r>0$ and $[m]=\mathcal{I}\cup \left(\bigcup_{l=1}^{\ell} (J_l\cup I_l)\right)$ with $\ell\geq1$ be a decomposition given in Lemma~\ref{relation decom}. Assume that Assumption~\ref{assumption 0} holds with the given $x_0$ and $r>0$ for each $f_i$ satisfying $f_i(x_0)=0$, and we denote the indexed family of polyhedral subsets of $\{z\mid f_i(z)=0\}$ therein by $\mathcal{F}_i$.\footnote{Recall from Remark~\ref{relation decom remark}(a) that $f_j(x_0) = 0$ whenever ${\cal I}\neq [m]$ (so that $I_1\cup J_1\neq\emptyset$ thanks to Lemma~\ref{relation decom}(iv)) and $j\in \bigcup_{l=1}^{\ell} (J_l\cup I_l)$. Hence, we have $\bigcup_{l=1}^{\ell} (J_l\cup I_l)\subseteq \{i\mid f_i(x_0)=0\}$. \label{footnoteadded}}
    Then the following statements hold.
    \begin{enumerate}[{\rm (i)}]
      \item The $\phi_{\cal I}$ defined in Remark~\ref{partial residual function remark} can be taken as
      \begin{equation*}
      \phi_{\cal I}(\epsilon) = \begin{cases}
\kappa\epsilon+\kappa\max_{i\in J_1\cup I_1}\mathfrak{g}_{F_i}(\kappa\epsilon)& {\rm if}\ \{z\mid f_{J_1\cup I_1}(z)\leq0\}\neq {\cal E},\\
\kappa\epsilon & {\rm if}\ \{z\mid f_{J_1\cup I_1}(z)\leq0\}={\cal E}
      \end{cases}
      \end{equation*}
    for some $\kappa > 0$ and $F_i\in {\cal F}_i$ for each $i\in J_1\cup I_1$, with ${\frak g}_{F_i}:\mathbb{R}_+\to \mathbb{R}_+$ being the nondecreasing function satisfying ${\frak g}_{F_i}(0)=0$ associated with $F_i$ from Assumption~\ref{assumption 0}.
    \item If $k\ge 2$ and $J_k\neq \emptyset$, then the $\Phi_{J_k}$ defined in Remark~\ref{partial residual function remark} can be taken as
    \begin{equation*}
      \Phi_{J_k}(\epsilon) \!=\! 
      \begin{cases}
      \kappa\epsilon+\kappa\max_{i\in J_k}\mathfrak{g}_{F_i}(\kappa\epsilon)& {\rm if}\ \{z\mid f_{\left(\cup_{l=1}^{k-1} (J_l\cup I_l)\right)\cup J_k}(z)\leq0\}\!\neq\!\{z\mid f_{\cup_{l=1}^{k-1} (J_l\cup I_l)}(z)\leq0\},\\
      \epsilon & {\rm if}\ \{z\mid f_{\left(\cup_{l=1}^{k-1} (J_l\cup I_l)\right)\cup J_k}(z)\leq0\}\!=\!\{z\mid f_{\cup_{l=1}^{k-1} (J_l\cup I_l)}(z)\leq0\}
      \end{cases}
    \end{equation*}
    for some $\kappa > 0$ and $F_i\in {\cal F}_i$ for each $i\in J_k$, with ${\frak g}_{F_i}:\mathbb{R}_+\to \mathbb{R}_+$ being the nondecreasing function satisfying ${\frak g}_{F_i}(0)=0$ associated with $F_i$ from Assumption~\ref{assumption 0}.
    \item If $k\ge 2$ and $I_k\neq \emptyset$, then the $\Phi_{I_k}$ defined in Remark~\ref{partial residual function remark} can be taken as
    \begin{equation*}
        \Phi_{I_k}(\epsilon)=
        \begin{cases}
        \kappa\epsilon+\kappa\max_{i\in I_k}\mathfrak{g}_{F_i}(\kappa\epsilon)& {\rm if}\ \{z\mid f_{\cup_{l=1}^{k} (J_l\cup I_l)}(z)\leq0\}\neq\{z\mid f_{\cup_{l=1}^{k-1} (J_l\cup I_l)\cup J_k}(z)\leq0\},\\
        \epsilon & {\rm if}\ \{z\mid f_{\cup_{l=1}^{k} (J_l\cup I_l)}(z)\leq0\}=\{z\mid f_{\cup_{l=1}^{k-1} (J_l\cup I_l)\cup J_k}(z)\leq0\}
        \end{cases}    
    \end{equation*} 
    for some $\kappa > 0$ and $F_i\in {\cal F}_i$ for each $i\in\, I_k$, with ${\frak g}_{F_i}:\mathbb{R}_+\to \mathbb{R}_+$ being the nondecreasing function satisfying ${\frak g}_{F_i}(0)=0$ associated with $F_i$ from Assumption~\ref{assumption 0}.
 \end{enumerate}
\end{theorem}

\begin{remark}\label{uniform_ERB}
  In view of Theorem~\ref{error bound framework}, because ${\cal A}:=\{i\in [m]\mid f_i(x_0) = 0\} \supseteq \cup_{l=1}^\ell(J_l\cup I_l)$ (see footnote~\ref{footnoteadded}), when explicit knowledge of the decomposition of $[m]$ is not available, one can take each of the error-bound residual functions as $\kappa\epsilon+\kappa\max_{i\in {\cal A}}\mathfrak{g}_{F_i}(\kappa\epsilon)$ for some $\kappa > 0$ and $F_i\in {\cal F}_i$ for each $i\in {\cal A}$, with ${\frak g}_{F_i}:\mathbb{R}_+\to \mathbb{R}_+$ being the nondecreasing function satisfying ${\frak g}_{F_i}(0)=0$ associated with $F_i$ from Assumption~\ref{assumption 0}.
\end{remark}

\begin{proof} 
(i): If $\mathcal{I}=[m]$, that is, all inequalities in $\{f_i\leq0,i\in[m]\}$ are nonsingular, then we can take $\phi_{\mathcal{I}}$ as $\phi_{\mathcal{I}}(\epsilon)=\kappa\epsilon$ for some constant $\kappa > 0$ as in Remark~\ref{partial residual function remark}. On the other hand, if $\mathcal{I}\neq[m]$, we consider two subcases:
\begin{enumerate}[(a)]
    \item\label{J1 neq emptyset} $J_1\neq\emptyset$;
    \item\label{I1 neq emptyset} $I_1\neq\emptyset$.
\end{enumerate}

(\ref{J1 neq emptyset}): When $J_1\neq\emptyset$, we have $I_1=\emptyset$. If $\{z\mid f_{J_1}(z)\leq0\}={\cal E}$, then one can see from Proposition~\ref{interior_eb2} that the $\phi_{\mathcal{I}}$ defined in Remark~\ref{partial residual function remark} can be taken as
\begin{displaymath}
    \phi_{\mathcal{I}}(\epsilon)=\kappa\epsilon
\end{displaymath}
for some constant $\kappa > 0$.

On the other hand, suppose that $\{z\mid f_{J_1}(z)\leq0\}\neq{\cal E}$. Setting $\tilde J = J =\emptyset$ in Remark~\ref{framework remark 1}(a), we conclude from \eqref{hahadisplay1}, \eqref{laladisplay1} and \eqref{hahadisplay2} that for each $j\in J_1$ there exist a polyhedral set $F_j\in\mathcal{F}_j$, an associated $\mathfrak{g}_{F_j}$ from Assumption~\ref{assumption 0} and an index set $J_1^j\subseteq J_1$ strictly containing $j$ such that
\begin{displaymath}
    \{z\mid f_{J_1^j}(z)\leq0\}= \{z\mid f_{J_1^j\setminus\{j\}}(z)\leq0\}\cap F_j \ \ \ \forall j\in J_1,
\end{displaymath}
and
\begin{equation}\label{Def_Fj_1}
    \{z\mid f_{J_1}(z)\leq0\}=\cap_{i\in J_1} F_i\ \ \ \forall j\in J_1,
\end{equation}
and
\begin{equation}\label{Def_g_1}
            \mathrm{d}(x,F_j)\leq \mathfrak{g}_{F_j}([f_j(x)]_+)\quad\forall x\in\mathrm{B}(x_0,r)\cap \{z\mid f_{J_1^j\setminus\{j\}}(z)\leq0\},\ \ \forall j\in J_1.
\end{equation}
Then, when ${\cal I}\neq \emptyset$, we have for all $x\in \mathrm{B}(x_0,r)$ that
\begin{align}
    \mathrm{d}(x&,\{z\mid f_{\mathcal{I}\cup J_1}(z)\leq0\})\notag\\
    &\overset{\mathrm{(a)}}{\leq}\kappa_{\mathrm{a},1}\left(\mathrm{d}(x,\{z\mid f_{\mathcal{I}}(z)\leq0\})+\mathrm{d}(x,\{z\mid f_{J_1}(z)\leq0\})\right)\notag\\
    &\overset{\mathrm{(b)}}{\leq}\kappa_{\mathrm{a},2}\|[f_{\mathcal{I}}(x)]_+\|+\kappa_{\mathrm{a},1}\mathrm{d}(x,\cap_{i\in J_1}F_i)\overset{\mathrm{(c)}}{\leq}\kappa_{\mathrm{a},2}\|[f_{\mathcal{I}}(x)]_+\|+\kappa_{\mathrm{a},3}\sum_{i\in J_1}\mathrm{d}(x,{F}_i)\label{framework J1:1},
\end{align}
where (a) holds for some constant $\kappa_{\mathrm{a},1}>0$ thanks to Lemma~\ref{relation decom}(iii) and Proposition~\ref{interior_eb}, (b) holds for some constant $\kappa_{\mathrm{a},2}>0$ because of Lemma~\ref{relation decom}(iii) and Proposition~\ref{interior_eb2}, and we also used \eqref{Def_Fj_1} in the second term, (c) holds for some constant $\kappa_{\mathrm{a},3}>0$ thanks to Hoffman's error bound; when ${\cal I}=\emptyset$, the above inequality also holds, with the term $\|[f_{\mathcal{I}}(x)]_+\|$ being vacuous.\footnote{This is consistent with the convention that $f_{\cal I}=-1$ when ${\cal I}=\emptyset$ in Remark~\ref{partial residual function remark}.\label{Emptyset_I}}

Fix any $j\in J_1$. Then for all $x\in {\rm B}(x_0,r)$, we have
\begin{align}\label{equationhaha}
    &\|\Proj\nolimits_{\{z\mid f_{ J_1^j\setminus\{j\}}(z)\leq0\}}x-x_0\|\notag\\
    &=\|\Proj\nolimits_{\{z\mid f_{ J_1^j\setminus\{j\}}(z)\leq0\}}x-\Proj\nolimits_{\{z\mid f_{ J_1^j\setminus\{j\}}(z)\leq0\}}x_0\|\leq\|x-x_0\|\leq r,
\end{align}
and
\begin{equation}\label{framework J1:0}
    \|\Proj\nolimits_{\{z\mid f_{ J_1^j\setminus\{j\}}(z)\leq0\}}x-x\|
    =\mathrm{d}(x,\{z\mid f_{J_1^j\setminus\{j\}}(z)\leq0\})
    \overset{\mathrm{(a)}}{\leq}\kappa_{\mathrm{a},4}\|[f_{J_1^j\setminus\{j\}}(x)]_+\|,
\end{equation}
where (a) holds for some constant $\kappa_{\mathrm{a},4}>0$ because each inequality in $\{f_{J_1^j\setminus\{j\}}\leq0\}$ is nonsingular (see Lemma~\ref{relation decom}(ii)) so that we can invoke Proposition~\ref{interior_eb2}.\footnote{Indeed, Lemma~\ref{relation decom}(ii) shows that for each $i\in J_1^j\setminus\{j\}$, there exists $x^i\in \{z\mid f_{J_1^j\setminus\{j\}}(z)\leq0\}$ satisfying $f_i(x^i) < 0$. Then, by convexity, one can see that the average of these $x^i$ is a Slater point for the CI system $\{f_{J_1^j\setminus\{j\}}\leq0\}$.\label{footnote4}} Consequently, we have
\begin{align}\label{framework J1:2}
    \mathrm{d}(x,{F}_j)
   &\leq\|\tilde{x}_j-x\|+\mathrm{d}(\tilde{x}_j,{F}_j)
    \overset{\rm (a)}\leq\kappa_{\mathrm{a},4}\|[f_{J_1^j\setminus\{j\}}(x)]_+\|+\mathrm{d}(\tilde{x}_j,{F}_j)\notag\\
    & \overset{\rm (b)}\leq \kappa_{\mathrm{a},4}\|[f_{J_1^j\setminus\{j\}}(x)]_+\|+\mathfrak{g}_{F_j}([f_j(\tilde{x}_j)]_+)
\end{align}
where $\tilde{x}_j:=\Proj_{\{z\mid f_{ J_1^j\setminus\{j\}}(z)\leq0\}}x$, (a) follows from \eqref{framework J1:0} and (b) follows from \eqref{Def_g_1} and \eqref{equationhaha}.
In addition, we also see from the Lipschitz continuity of $f_j$ in $\mathrm{B}(x_0,r)$ that,
\begin{equation}\label{framework J1:4}
    f_j(\tilde{x}_j)\leq f_j(x)+L\|\tilde{x}_j-x\|\leq f_j(x)+L\kappa_{\mathrm{a},4}\|[f_{J_1^j\setminus\{j\}}(x)]_+\|,
\end{equation}
where $L$ is the Lipschitz constant of $f_j$ in $\mathrm{B}(x_0,r)$ and the last inequality is due to \eqref{framework J1:0}.

Combining \eqref{framework J1:1}, \eqref{framework J1:2} and \eqref{framework J1:4}, we see that $\phi_{\mathcal{I}}$ defined in Remark~\ref{partial residual function remark} can be taken as
\begin{displaymath}
    \phi_{\mathcal{I}}(\epsilon)=\kappa\epsilon+\kappa\max_{i\in J_1}\mathfrak{g}_{F_i}(\kappa\epsilon)
\end{displaymath}
for some constant $\kappa>0$.

(\ref{I1 neq emptyset}): When $I_1\neq\emptyset$, we have $J_1=\emptyset$. If $\{z\mid f_{I_1}(z)\leq0\}={\cal E}$, then one can see from Proposition~\ref{interior_eb2} that the $\phi_{\mathcal{I}}$ defined in Remark~\ref{partial residual function remark} can be taken as
\begin{displaymath}
    \phi_{\mathcal{I}}(\epsilon)=\kappa\epsilon
\end{displaymath}
for some constant $\kappa > 0$.

On the other hand, suppose that $\{z\mid f_{I_1}(z)\leq0\}\neq{\cal E}$. Setting $\tilde J = J = J_1$ in Remark~\ref{framework remark 1}(b), we conclude from \eqref{hahadisplay3}, \eqref{laladisplay2} and \eqref{hahadisplay4} that for each $j\in I_1$ there exist a polyhedral set $F_j\in\mathcal{F}_j$ and an associated $\mathfrak{g}_{F_j}$ from Assumption~\ref{assumption 0} such that
\begin{equation}\label{Def_Fj_2}
    \{z\mid f_{I_1}(z)\le 0\} = \cap_{i\in I_1}F_i\ \ {\rm and}\ \ \{z\mid f_{j}(z)\le 0\} = F_j\ \ \ \forall j \in I_1,
\end{equation}
and
\begin{equation}\label{Def_g_2}
            \mathrm{d}(x,F_j)\leq \mathfrak{g}_{F_j}([f_j(x)]_+)\quad\forall x\in\mathrm{B}(x_0,r),\ \forall j\in I_1.
\end{equation}
Then for all $x\in\mathrm{B}(x_0,r)$ we have 
\begin{align}
     \mathrm{d}(x,\{z\mid f_{I_1}(z)\leq0\})\overset{\mathrm{(a)}}{=}\mathrm{d}(x,\cap_{i\in I_1}{F}_i)\overset{\mathrm{(b)}}{\leq}\kappa_{\mathrm{b},1}\sum_{i\in I_1}\mathrm{d}(x,{F}_i)\label{framework I1:1},
\end{align}
where (a) holds due to \eqref{Def_Fj_2} and (b) holds for some constant $\kappa_{\mathrm{b},1}>0$ due to Hoffman's error bound. When ${\cal I}\neq \emptyset$, we have $\interior\{z\mid f_{\mathcal{I}}(z)\leq0\}\cap\{z\mid f_{I_1}(z)\leq0\}\neq\emptyset$ (see Lemma~\ref{relation decom}(iii)). Hence, we see from Propositions~\ref{interior_eb} and~\ref{interior_eb2} that
\begin{equation}\label{framework I1:2}
    \mathrm{d}(x,\{z\mid f_{\mathcal{I}\cup I_1}(z)\leq0\})
    \leq\kappa_{\mathrm{b},2}(\|[f_{\mathcal{I}}(x)]_+\|+\mathrm{d}(x,\{z\mid f_{I_1}(z)\leq0\}))
\end{equation}
for some constant $\kappa_{\mathrm{b},2}>0$. The above inequality also holds with the term $\|[f_{\mathcal{I}}(x)]_+\|$ being vacuous when ${\cal I}=\emptyset$; see also footnote~\ref{Emptyset_I}.

Combining \eqref{Def_g_2}, \eqref{framework I1:1} and \eqref{framework I1:2}, we see that $\phi_{\mathcal{I}}$ defined in Remark~\ref{partial residual function remark} can be taken as
\begin{displaymath}
    \phi_{\mathcal{I}}(\epsilon)=\kappa\epsilon+\kappa\max_{i\in I_1}\mathfrak{g}_{F_i}(\epsilon)
\end{displaymath}
for some constant $\kappa>0$.

(ii): Assume that we have constructed the corresponding error-bound residual functions of $\mathcal{I},J_1,\dots, I_{k-1}$ for some $k\ge 2$. We now turn to constructing $\Phi_{J_k}$ when $J_k\neq \emptyset$.

If $\{z\mid f_{\left(\cup_{l=1}^{k-1} (J_l\cup I_l)\right)\cup J_k}(z)\leq0\}=\{z\mid f_{\cup_{l=1}^{k-1} (J_l\cup I_l)}(z)\leq0\}$, then one can see from the definition that the $\Phi_{J_k}$ defined in Remark~\ref{partial residual function remark} can be taken as
\begin{displaymath}
    \Phi_{J_k}(\epsilon)=\epsilon.
\end{displaymath}

On the other hand, suppose that $\{z\mid f_{\left(\cup_{l=1}^{k-1} (J_l\cup I_l)\right)\cup J_k}(z)\leq0\}\neq\{z\mid f_{\cup_{l=1}^{k-1} (J_l\cup I_l)}(z)\leq0\}$. Setting $\tilde J = \left(\cup_{l=1}^{k-1} (J_l\cup I_l)\right)$ and $J = I_{k-1}$ in Remark~\ref{framework remark 1}(a), we conclude from \eqref{hahadisplay1}, \eqref{laladisplay1} and \eqref{hahadisplay2} that for each $j\in J_k$ there exist a polyhedral set $F_j\in\mathcal{F}_j$, an associated $\mathfrak{g}_{F_j}$ from Assumption~\ref{assumption 0} and an index set $J_k^j\subseteq J_k$ strictly containing $j$ such that
\begin{align}\label{Def_Fj_3}
    &\{z\mid f_{\left(\cup_{l=1}^{k-1} (J_l\cup I_l)\right)\cup J_k^j}(z)\leq0\}= \{f_{\left(\cup_{l=1}^{k-1} (J_l\cup I_l)\right)\cup J_k^j\setminus\{j\}}(z)\leq0\}\cap F_j\ \ \ \forall j\in J_k,\nonumber\\
    &\{z\mid f_{\left(\cup_{l=1}^{k-1} (J_l\cup I_l)\right)\cup J_k}(z)\leq0\}
    =\{z\mid f_{\cup_{l=1}^{k-1} (J_l\cup I_l)}(z)\leq0\}\cap\left(\cap_{i\in J_k}{F}_i\right),
\end{align}
and
\begin{equation}\label{Def_g_3}
            \mathrm{d}(x,F_j)\leq \mathfrak{g}_{F_j}([f_j(x)]_+),
\end{equation}
for all $x\in\mathrm{B}(x_0,r)\cap \{z\mid f_{\left(\cup_{l=1}^{k-1} (J_l\cup I_l)\right)\cup J_k^j\setminus\{j\}}(z)\leq0\}$ and all $j\in J_k$.

Then for all $x\in\mathrm{B}(x_0,r)$ we have
\begin{align}
    \mathrm{d}(x&,\{z\mid f_{\left(\cup_{l=1}^{k-1} (J_l\cup I_l)\right)\cup J_k}(z)\leq0\})\overset{\mathrm{(a)}}=\mathrm{d}(x,\{z\mid f_{\cup_{l=1}^{k-1} (J_l\cup I_l)}(z)\leq0\}\cap\left(\cap_{i\in J_k}{F}_i\right))\notag\\
    &\overset{\mathrm{(b)}}\leq\kappa_{\mathrm{c},1}\left(\mathrm{d}(x,\{z\mid f_{\cup_{l=1}^{k-1} (J_l\cup I_l)}(z)\leq0\})+\sum_{i\in J_k}\mathrm{d}(x,{F}_i)\right)\label{framework Jk:2},
\end{align}
where (a) holds thanks to \eqref{Def_Fj_3} and (b) holds for some constant $\kappa_{\mathrm{c},1}>0$ thanks to Hoffman's error bound because $\{z\mid f_{\cup_{l=1}^{k-1} (J_l\cup I_l)}(z)\leq0\}$ is polyhedral thanks to Remark~\ref{relation decom remark} and Lemma~\ref{framework lemma 1}: the latter is applicable because $\cup_{l=1}^{k-1} (J_l\cup I_l)\neq \emptyset$ thanks to $k\ge 2$ and Lemma~\ref{relation decom}(v). Moreover, we also have
\begin{align}
    &\mathrm{d}(x,\{z\mid f_{\mathcal{I}\cup \left(\cup_{l=1}^{k-1} (J_l\cup I_l)\right)\cup J_k}(z)\leq0\})\notag\\
    &\leq\kappa_{\mathrm{c},2}(\mathrm{d}(x,\{z\mid f_{\mathcal{I}}(z)\leq0\})+\mathrm{d}(x,\{z\mid f_{\left(\cup_{l=1}^{k-1} (J_l\cup I_l)\right)\cup J_k}(z)\leq0\}))\notag\\
    &\leq\kappa_{\mathrm{c},2}(\mathrm{d}(x,\{z\mid f_{\mathcal{I}\cup \left(\cup_{l=1}^{k-1} (J_l\cup I_l)\right)}(z)\leq0\})+\mathrm{d}(x,\{z\mid f_{\left(\cup_{l=1}^{k-1} (J_l\cup I_l)\right)\cup J_k}(z)\leq0\}))\label{framework Jk:3}
\end{align}
for some constant $\kappa_{\mathrm{c},2}>0$, where the first inequality is based on Lemma~\ref{relation decom}(iii) and Proposition~\ref{interior_eb} when ${\cal I}\neq \emptyset$, and holds trivially with $\kappa_{\mathrm{c},2}=1$ otherwise.

Next, fix any $j\in J_k$. Then for all $x\in\mathrm{B}(x_0,r)$ we have
\begin{align}\label{equationhahaha}
    &\|\Proj\nolimits_{\{z\mid f_{\left(\cup_{l=1}^{k-1} (J_l\cup I_l)\right)\cup J_k^j\setminus\{j\}}(z)\leq0\}}x-x_0\|\notag\\
    &=\|\Proj\nolimits_{\{z\mid f_{\left(\cup_{l=1}^{k-1} (J_l\cup I_l)\right)\cup J_k^j\setminus\{j\}}(z)\leq0\}}x-\Proj\nolimits_{\{z\mid f_{\left(\cup_{l=1}^{k-1} (J_l\cup I_l)\right)\cup J_k^j\setminus\{j\}}(z)\leq0\}}x_0\|\notag\\
    &\leq\|x-x_0\|\leq r,
\end{align}
and
    \begin{align}
    &\|\Proj\nolimits_{\{z\mid f_{\left(\cup_{l=1}^{k-1} (J_l\cup I_l)\right)\cup J_k^j\setminus\{j\}}(z)\leq0\}}x-x\|=\mathrm{d}(x,\{z\mid f_{\left(\cup_{l=1}^{k-1} (J_l\cup I_l)\right)\cup J_k^j\setminus\{j\}}(z)\leq0\})\notag\\
    &\overset{\mathrm{(a)}}{\leq}\kappa_{\mathrm{c},3}\left(\mathrm{d}(x,\{z\mid f_{\cup_{l=1}^{k-1} (J_l\cup I_l)}(z)\leq0\})+\mathrm{d}(x,\{z\mid f_{J_k^j\setminus\{j\}}(z)\leq0\})\right)\notag\\
    &\overset{\mathrm{(b)}}{\leq}\kappa_{\mathrm{c},3} \, \mathrm{d}(x,\{z\mid f_{\cup_{l=1}^{k-1} (J_l\cup I_l)}(z)\leq0\})+\kappa_{\mathrm{c},4}\|[f_{J_k^j\setminus\{j\}}(x)]_+\|,\label{framework Jk:0}
    \end{align}
    where (a) holds for some constant $\kappa_{\mathrm{c},3}>0$ because $J_k^j\setminus\{j\}$ is nonsingular in $\{f_{\left(\cup_{l=1}^{k-1} (J_l\cup I_l)\right)\cup J_k^j\setminus\{j\}}\leq0\}$ (see Lemma~\ref{relation decom}(ii)) so that one can invoke Proposition~\ref{interior_eb}, (b) holds for some constant $\kappa_{\mathrm{c},4}>0$ because each inequality in $\{f_{J_k^j\setminus\{j\}}\leq0\}$ is nonsingular (see Lemma~\ref{relation decom}(ii)) so that one can invoke Proposition~\ref{interior_eb2}. Consequently, we have
    \begin{align}
    &\mathrm{d}(x,{F}_j)\leq\|\tilde{x}_j-x\|+\mathrm{d}(\tilde{x}_j,{F}_j)\notag\\
    &\overset{\mathrm{(a)}}\leq\kappa_{\mathrm{c},3}\mathrm{d}(x,\{z\mid f_{\cup_{l=1}^{k-1} (J_l\cup I_l)}(z)\leq0\})+\kappa_{\mathrm{c},4}\|[f_{J_k^j\setminus\{j\}}(x)]_+\|+\mathrm{d}(\tilde{x}_j,{F}_j)\notag\\
    &\overset{\mathrm{(b)}}\leq\kappa_{\mathrm{c},3}\mathrm{d}(x,\{z\mid f_{\cup_{l=1}^{k-1} (J_l\cup I_l)}(z)\leq0\})+\kappa_{\mathrm{c},4}\|[f_{J_k^j\setminus\{j\}}(x)]_+\|+\mathfrak{g}_{F_j}([f_j(\tilde{x}_j)]_+),\label{framework Jk:4}
    \end{align}
where $\tilde{x}_j:= \Proj\nolimits_{\{z\mid f_{\left(\cup_{l=1}^{k-1} (J_l\cup I_l)\right)\cup J_k^j\setminus\{j\}}(z)\leq0\}}x$, (a) follows from \eqref{framework Jk:0}, and (b) follows from \eqref{Def_g_3} and \eqref{equationhahaha}.
In addition, we also see from the Lipschitz continuity of $f_j$ in $\mathrm{B}(x_0,r)$ that
\begin{align}
    f_j(\tilde{x}_j)&\leq f_j(x)+L\|x-\tilde{x}_j\|\notag\\&\leq f_j(x)+L\kappa_{\mathrm{c},3}\mathrm{d}(x,\{z\mid f_{\cup_{l=1}^{k-1} (J_l\cup I_l)}(z)\leq0\})+L\kappa_{\mathrm{c},4}\|[f_{J_k^j\setminus\{j\}}(x)]_+\|\label{framework Jk:6},
\end{align}
where $L$ is the Lipschitz constant of $f_j$ in $\mathrm{B}(x_0,r)$ and the last inequality follows from \eqref{framework Jk:0}. 

Combining \eqref{framework Jk:2}, \eqref{framework Jk:3}, \eqref{framework Jk:4} and \eqref{framework Jk:6}, we see that $\Phi_{J_k}$ defined in Remark~\ref{partial residual function remark} can be taken as
\begin{displaymath}
    \Phi_{J_k}(\epsilon)=\kappa\epsilon+\kappa\max_{i\in J_k}\mathfrak{g}_{F_i}(\kappa\epsilon)
\end{displaymath}
for some constant $\kappa>0$. 

(iii): Assume that we have constructed the corresponding error-bound residual functions of $\mathcal{I},J_1,\dots, J_k$ for some $k\ge 2$. We now turn to constructing $\Phi_{I_k}$ when $I_k\neq\emptyset$.

If $\{z\mid f_{\cup_{l=1}^{k} (J_l\cup I_l)}(z)\leq0\}=\{z\mid f_{\left(\cup_{l=1}^{k-1} (J_l\cup I_l)\right)\cup J_k}(z)\leq0\}$, then one can see from the definition that the $\Phi_{I_k}$ defined in Remark~\ref{partial residual function remark} can be taken as
\begin{displaymath}
    \Phi_{I_k}(\epsilon)=\epsilon.
\end{displaymath}

On the other hand, suppose that $\{z\mid f_{\cup_{l=1}^{k} (J_l\cup I_l)}(z)\leq0\}\neq\{z\mid f_{\left(\cup_{l=1}^{k-1} (J_l\cup I_l)\right)\cup J_k}(z)\leq0\}$. Setting $\tilde J = \cup_{l=1}^{k-1} (J_l\cup I_l)\cup J_k$ and $J = J_k$ in Remark~\ref{framework remark 1}(b), we conclude from \eqref{hahadisplay3}, \eqref{laladisplay2} and \eqref{hahadisplay4} that for each $j\in I_k$ there exist a polyhedral set $F_j\in\mathcal{F}_j$ and an associated $\mathfrak{g}_{F_j}$ from Assumption~\ref{assumption 0} such that
    \begin{align}
        &\{z\mid f_{\cup_{l=1}^{k-1} (J_l\cup I_l)\cup J_k\cup\{j\}}(z)\leq0\}=\{z\mid f_{\cup_{l=1}^{k-1} (J_l\cup I_l)\cup J_k}(z)\leq0\}\cap F_j\ \ \ \forall j\in I_k,\notag\\
        &\{z\mid f_{\cup_{l=1}^{k} (J_l\cup I_l)}(z)\leq0\}=\{z\mid f_{\cup_{l=1}^{k-1} (J_l\cup I_l)\cup J_k}(z)\leq0\}\cap (\cap_{i\in I_k}F_i),\label{framework Ik:1.5}
    \end{align}
    and
    \begin{equation}\label{Def_g_4}
            \mathrm{d}(x,F_j)\leq \mathfrak{g}_{F_j}([f_j(x)]_+)\quad\forall x\in\mathrm{B}(x_0,r)\cap \{z\mid f_{\cup_{l=1}^{k-1} (J_l\cup I_l)\cup J_k}(z)\leq0\},\ \forall j\in I_k.
\end{equation}
Then for all $x\in\mathrm{B}(x_0,r)$ we have 
\begin{align}
    &\mathrm{d}(x,\{z\mid f_{\mathcal{I}\cup\left(\cup_{l=1}^{k} (J_l\cup I_l)\right)}(z)\leq0\})\notag\\
    &\overset{\mathrm{(a)}}\leq\kappa_{\mathrm{d},1}(\mathrm{d}(x,\{z\mid f_{\mathcal{I}}(z)\leq0\})+\mathrm{d}(x,\{z\mid f_{\cup_{l=1}^{k} (J_l\cup I_l)}(z)\leq0\}))\notag\\
    &\overset{\mathrm{(b)}}\leq\kappa_{\mathrm{d},1}(\mathrm{d}(x,\{z\mid f_{\mathcal{I}\cup\left(\cup_{l=1}^{k-1} (J_l\cup I_l)\right)\cup J_k}(z)\leq0\})+\mathrm{d}(x,\{z\mid f_{\cup_{l=1}^{k} (J_l\cup I_l)}(z)\leq0\}))\notag\\
    &\overset{\mathrm{(c)}}=\kappa_{\mathrm{d},1}\mathrm{d}(x,\{z\mid f_{\mathcal{I}\cup\left(\cup_{l=1}^{k-1} (J_l\cup I_l)\right)\cup J_k}(z)\leq0\})\notag\\
    & ~~~~ +\kappa_{\mathrm{d},1}\mathrm{d}(x,\{z\mid f_{\left(\cup_{l=1}^{k-1} (J_l\cup I_l)\right)\cup J_k}(z)\leq0\}\cap(\cap_{i\in I_k}{F}_i))\notag\\
    &\overset{\mathrm{(d)}}\leq\kappa_{\mathrm{d},2}\left(\mathrm{d}(x,\{z\mid f_{\mathcal{I}\cup\left(\cup_{l=1}^{k-1} (J_l\cup I_l)\right)\cup J_k}(z)\leq0\})+\sum_{i\in I_k}\mathrm{d}(x,{F}_i)\right)\label{framework Ik:2},
\end{align}
where (a) holds for some constant $\kappa_{\mathrm{d},1}>0$ because, when ${\cal I}\neq\emptyset$, $\interior\{z\mid f_{\mathcal{I}}(z)\leq0\}\cap\{z\mid f_{\cup_{l=1}^{k} (J_l\cup I_l)}(z)\leq0\}\neq\emptyset$ (see Lemma~\ref{relation decom}(iii)) so that we can invoke Proposition~\ref{interior_eb}, and (a) holds trivially with $\kappa_{d,1} = 1$ when ${\cal I}=\emptyset$, (b) holds because $\{z\mid f_{\mathcal{I}\cup\left(\cup_{l=1}^{k-1} (J_l\cup I_l)\right)\cup J_k}(z)\leq0\}\subseteq\{z\mid f_{\mathcal{I}}(z)\leq0\}$, (c) follows from \eqref{framework Ik:1.5}, (d) holds for some constant $\kappa_{\mathrm{d},2}>0$ thanks to the fact that $\{z\mid f_{\mathcal{I}\cup\left(\cup_{l=1}^{k-1} (J_l\cup I_l)\right)\cup J_k}(z)\leq0\}\subseteq\{z\mid f_{\left(\cup_{l=1}^{k-1} (J_l\cup I_l)\right)\cup J_k}(z)\leq0\}$ and Hoffman's error bound (because $\{z\mid f_{\left(\cup_{l=1}^{k-1} (J_l\cup I_l)\right)\cup J_k}(z)\leq0\}$ is a polyhedral set thanks to Remark~\ref{relation decom remark}(a) and Lemma~\ref{framework lemma 1}; the latter is applicable because $\cup_{l=1}^{k-1} (J_l\cup I_l)\cup J_k\neq \emptyset$ thanks to $k\ge 2$ and Lemma~\ref{relation decom}(v)). 

Next, fix any $j\in I_k$. Then for all $x\in\mathrm{B}(x_0,r)$ we have
\begin{align}\label{equationhahahahaha}
    &\|\Proj\nolimits_{\{z\mid f_{\left(\cup_{l=1}^{k-1} (J_l\cup I_l)\right)\cup J_k}(z)\le 0\}}x-x_0\|\notag\\
    &=\|\Proj\nolimits_{\{z\mid f_{\left(\cup_{l=1}^{k-1} (J_l\cup I_l)\right)\cup J_k}(z)\leq0\}}x-\Proj\nolimits_{\{z\mid f_{\left(\cup_{l=1}^{k-1} (J_l\cup I_l)\right)\cup J_k}(z)\leq0\}}x_0\|\notag\\
    &\leq\|x-x_0\|\leq r,
\end{align}
and
\begin{align}
    \mathrm{d}(x,{F}_j)\leq\mathrm{d}(x,\{z\mid f_{\left(\cup_{l=1}^{k-1} (J_l\cup I_l)\right)\cup J_k}(z)\leq0\})+\mathrm{d}(\tilde{x},{F}_j)\notag\\
    \leq\mathrm{d}(x,\{z\mid f_{\left(\cup_{l=1}^{k-1} (J_l\cup I_l)\right)\cup J_k}(z)\leq0\})+\mathfrak{g}_{F_j}([f_j(\tilde{x})]_+)\label{framework Ik:3},
\end{align}
where $\tilde{x}:= \Proj\nolimits_{\{z\mid f_{\left(\cup_{l=1}^{k-1} (J_l\cup I_l)\right)\cup J_k}(z)\le 0\}}x$ and the second inequality follows from \eqref{Def_g_4} and \eqref{equationhahahahaha}.
In addition, we also see from the Lipschitz continuity of $f_j$ in $\mathrm{B}(x_0,r)$ that
\begin{align}
    f_j(\tilde{x})&\leq f_j(x)+L\|x-\tilde{x}\|= f_j(x)+L\mathrm{d}(x,\{z\mid f_{\left(\cup_{l=1}^{k-1} (J_l\cup I_l)\right)\cup J_k}(z)\leq0\})\label{framework Ik:5},
\end{align}
where $L$ is the Lipschitz constant of $f_j$ in $\mathrm{B}(x_0,r)$. 

Combining \eqref{framework Ik:2}, \eqref{framework Ik:3} and \eqref{framework Ik:5}, we see that $\Phi_{I_k}$ defined in Remark~\ref{partial residual function remark} can be taken as
\begin{displaymath}
    \Phi_{I_k}(\epsilon)=\kappa\epsilon+\kappa\max_{i\in I_k}\mathfrak{g}_{F_i}(\kappa\epsilon)
\end{displaymath}
for some constant $\kappa>0$.
\end{proof}

In view of Theorem~\ref{error bound framework}, once Assumption~\ref{assumption 0} holds for each $f_i$ satisfying $f_i(x_0) = 0$ in the CI system $\{f_i\le 0, i\in [m]\}$, the ${\frak g}_{F_i}$ given in Assumption~\ref{assumption 0} can be used to construct error-bound residual functions, and the $\varphi$ in Theorem~\ref{deduce error bound} will be diamond compositions of positively rescaled shifts of these error-bound residual functions. 

Recall that the singularity degree gives an upper bound on the number of nontrivial (i.e., those that are not positive multiples of the identity map) error-bound residual functions used for constructing $\varphi$. We next introduce a sufficient condition for Assumption~\ref{assumption 0} that will allow us to possibly tighten the bound on the number of nontrivial error-bound residual functions necessary for the construction of $\varphi$. Specifically, we consider the following assumption.

\begin{assumption}\label{assumption 1}
For a given $x_0\in \mathcal{E}$, $r>0$ and a convex function $f:\mathcal{E}\to\mathbb{R}$ with $f(x_0)=0$, 
we assume that there exists a family ${\cal F}$ of affine subsets of $\{z\mid f(z)=0\}$ such that the following conditions hold:
    \begin{enumerate}[{\rm ({C}1)}]
    \setcounter{enumi}{1}
        \item \textbf{Singularity condition:}
        For any convex set $C\subseteq\{z\mid f(z)=0\}$, there exists an affine set $F\in\mathcal{F}$ such that $C\subseteq F$.
        \item \textbf{Regularity condition:} For each $F\in\mathcal{F}$, all $x\in{\cal E}$ and all $x^1,x^2\in F$, we have
        \begin{displaymath}
            f(x+x^1-x^2)=f(x).
        \end{displaymath}
        \item \textbf{Growth condition:} For each $F\in\mathcal{F}$ such that $x_0\in F$, there exists a nondecreasing function $\mathfrak{g}_{F}:\mathbb{R}_+\to\mathbb{R}_+$ with $\mathfrak{g}_{F}(0)=0$ such that for all $x\in\mathrm{B}(x_0,r)$, 
        if $f(\lambda x+(1-\lambda)\Proj_{F}{x})>0$ for all $\lambda\in(0,1]$, then
        \begin{displaymath}
            \mathrm{d}(x,F)\leq \mathfrak{g}_{F}([f(x)]_+).
        \end{displaymath}
    \end{enumerate}
\end{assumption}

We first show that Assumption \ref{assumption 1} is a sufficient condition for Assumption \ref{assumption 0} as we claimed.

\begin{lemma}[Assumption \ref{assumption 1} implies Assumption \ref{assumption 0}]\label{assumption lemma}
    For a given $x_0\in\mathcal{E}$, $r>0$ and a convex function $f:\mathcal{E}\to\mathbb{R}$ with $f(x_0)=0$, assume that Assumption~\ref{assumption 1} holds with the given $x_0$ and $r$, and denote the family of affine subsets of $\{z\mid f(z)=0\}$ therein by $\mathcal{F}$. Then Assumption~\ref{assumption 0} holds with the same $x_0$ and $r$. 
    In addition, the index set $\Lambda$ in Assumption~\ref{assumption 0} can be taken as ${\cal F}$, and for $\lambda \in\Lambda$, $F_\lambda=F$ and $\mathfrak{g}_\lambda=\mathfrak{g}_F$, where $F\in\mathcal{F}$ and $\mathfrak{g}_{F}$ is the associated nondecreasing function given in Assumption~\ref{assumption 1} when $x_0\in F$, and we set $\mathfrak{g}_{F}\equiv 0$ if $x_0\notin F$.
\end{lemma}
\begin{proof}
    Take a convex set $D$ such that $x_0\in D\cap\{z\mid f(z)\leq0\}$ and $D\cap\{z\mid f(z)\leq0\}=D\cap \{z\mid f(z)=0\}$. Since $D\cap\{z\mid f(z)\leq0\}$ is convex, we have $\lambda x^1+(1-\lambda)x^2\in D\cap\{z\mid f(z)\leq0\}\subseteq\{z\mid f(z)=0\}$ for all $\lambda\in(0,1]$ and any $x^1,x^2\in D\cap\{z\mid f(z)\leq0\}$, which implies that there exists a convex set $C\subseteq\{z\mid f(z)=0\}$ such that $D\cap\{z\mid f(z)\leq0\}\subseteq C$. This together with (C2) in Assumption~\ref{assumption 1} gives an affine set $F\in\mathcal{F}$ such that $C\subseteq F$ and
    \begin{equation}\label{Add_a_number}
        x_0\in D\cap\{z\mid f(z)\leq0\}\overset{\mathrm{(a)}}{=}D\cap\{z\mid f(z)\leq0\}\cap F\overset{\rm (b)}{=}D\cap F,
    \end{equation}
    where (a) holds since $D\cap\{z\mid f(z)\leq0\}\subseteq C\subseteq F$ and (b) holds since $F\subseteq\{z\mid f(z)\leq0\}$.

    For the $F$ above, consider any $x\in(\mathrm{B}(x_0,r)\cap D)\setminus F$. Since $D\cap\{z\mid f(z)\leq0\}=D\cap F$ (see \eqref{Add_a_number}), we have $x\notin \{z\mid f(z)\leq0\}$, i.e., $f(x)>0$. 
    
    Since $x\in D$ and $x_0\in D$, we see from the convexity of $D$ that $\lambda x+(1-\lambda)x_0\in D$ for all $\lambda\in(0,1]$. Then we have $f(\lambda x+(1-\lambda)x_0)\geq0$ for all $\lambda\in(0,1]$.\footnote{Otherwise, there exists a point $\lambda x+(1-\lambda)x_0$ with $\lambda\in (0,1]$ such that $f(\lambda x+(1-\lambda)x_0)<0$. This together with the fact $\lambda x+(1-\lambda)x_0\in D$ implies $\lambda x+(1-\lambda)x_0\in D\cap\{z\mid f(z)<0\}$, which contradicts the fact that $D\cap\{z\mid f(z)\leq0\}=D\cap{F}\subseteq D\cap\{z\mid f(z)=0\}$.} Now, let $\hat{x}:=\tilde\lambda x+(1-\tilde\lambda)x_0$, where
\[
\tilde{\lambda}=\max\{\lambda\in[0,1]\mid f(\lambda x+(1-\lambda)x_0)=0\};
\]
note that this maximum is finite and attained because $f$ is continuous, $f(x_0)\le 0$ and $f(x) > 0$.
Then we see that $\hat{x}\in D\cap \{z\mid f(z) = 0\}\subseteq D\cap{F}$ (see \eqref{Add_a_number} for the set inclusion), and it holds that $f(\lambda x+(1-\lambda)\hat{x})>0$ for all $\lambda\in(0,1]$.
Using this $\hat{x}$, we see that for all $\lambda\in(0,1]$, 
\begin{align*}
f&(\lambda x+(1-\lambda)\Proj\nolimits_{{F}}x)
=f(\lambda x+(1-\lambda)\hat{x}+(1-\lambda)(\Proj\nolimits_{{F}} x-\hat{x}))\\
&=f(\lambda x+(1-\lambda)\hat{x})>0,
\end{align*}
where the last equality holds thanks to (C3) in Assumption~\ref{assumption 1} and the facts that $F\in\mathcal{F}$, $\Proj_{{F}} x\in{F}$ and $\hat{x}\in{F}$. In view of this and the fact that $x_0\in F$ (see \eqref{Add_a_number}), we can now invoke (C4) of Assumption~\ref{assumption 1} to deduce that
\begin{displaymath}
    \mathrm{d}(x,{F})\leq\mathfrak{g}_{F}(f(x)) = \mathfrak{g}_{F}([f(x)]_+),
\end{displaymath}
where $\mathfrak{g}_{F}:\mathbb{R}_+\to \mathbb{R}_+$ is the nondecreasing function satisfying $\mathfrak{g}_{F}(0)=0$ that is associated with $F$ in (C4), and the equality holds because $f(x) > 0$. Finally, since $D\cap\{z\mid f(z)\leq0\}=D\cap \{z\mid f(z)=0\}$ by supposition, if $x\in \mathrm{B}(x_0,r)\cap D\cap F$, then we can see from \eqref{Add_a_number} that $f(x) = 0$. Thus, the above display also holds when $x\in \mathrm{B}(x_0,r)\cap D\cap F$.
\end{proof}

The most notable feature in Assumption~\ref{assumption 1} is that we require the family ${\cal F}$ to be {\em affine} subsets (instead of just polyhedral subsets as in Assumption~\ref{assumption 0}) of $\{z\mid f(z)=0\}$. This allows us to deduce a possibly smaller number of nontrivial (i.e., not equal to positive multiples of the identity map) error-bound residual functions that appear in the definition of $\varphi$ in Theorem~\ref{deduce error bound}. Specifically, this feature allows us to formulate the next definition of {\em excess dimensions}. Here, for two affine sets $A$ and $B$ such that $A\subseteq B$, we denote the unique subspace $V$ satisfying $B = A\oplus V$ and $V\subseteq (A-A)^\perp:=\{w\mid \langle a,w\rangle = 0\ \ \ \forall a\in A-A\}$ by $B\ominus A$.\footnote{To see the existence and uniqueness of such a $V$, just note that $A\subseteq B$ implies that $A = a + U_A$ and $B = a + U_B$ for some $a\in A$ and some subspaces $U_A$ and $U_B$ satisfying $U_A\subseteq U_B$. The (unique) $V$ is just the orthogonal complement of $U_A$ in $U_B$.}

\begin{definition}[Excess dimensions]\label{def nI}
    Consider a CI system $\{f_i\leq0,i\in[m]\}$ with a feasible $x_0$ and let $r>0$. Suppose that Assumption~\ref{assumption 1} holds with the given $x_0$ and $r > 0$ for each $f_i$ satisfying $f_i(x_0) = 0$, and let $[m]=\mathcal{I}\cup \left(\bigcup_{l=1}^{\ell} (J_l\cup I_l)\right)$ with $\ell\geq1$ be a decomposition given in Lemma~\ref{relation decom}. Define
    \begin{displaymath}
        n_{\mathcal{I}}:=\begin{cases}
        \dim({\cal E}\ominus\{z\mid f_{J_1\cup I_1}(z)\leq0\}) & {\rm if\ } {\cal I}\neq [m],\\
        0 & {\rm otherwise}.
        \end{cases}
    \end{displaymath}
    If $\ell\geq2$, we further define
    \begin{align*}
        &n_{J_k}:=\dim(\{z\mid f_{\cup_{l=1}^{k-1} (J_l\cup I_l)}(z)\leq0\}\ominus\{z\mid f_{\left(\cup_{l=1}^{k-1} (J_l\cup I_l)\right)\cup J_k}(z)\leq0\}),\\
        &n_{I_k}:=\dim(\{z\mid f_{\left(\cup_{l=1}^{k-1} (J_l\cup I_l)\right)\cup J_k}(z)\leq0\}\ominus\{z\mid f_{\cup_{l=1}^{k} (J_l\cup I_l)}(z)\leq0\}),
    \end{align*}
    for each $2\leq k\leq \ell$. Note that the above dimensions are well-defined because $\{z\mid f_{J_1\cup\cdots\cup J}(z)\leq0\}$ is an affine set for each $J\in\{J_1,I_1,\dots,J_\ell,I_\ell\}$; see Remark~\ref{relation decom remark}(a), Lemma~\ref{framework lemma 1} and Lemma~\ref{assumption lemma}.
\end{definition}

We now state an error bound result for the case when the $\mathfrak{g}_{F}(\cdot)$ in (C4) of Assumption~\ref{assumption 1} can be taken as $\kappa_{F}(\cdot)^{\alpha}$ for some $\kappa_{F} > 0$ and $\alpha\in (0,1]$; we will present concrete examples of $f$ that satisfy this condition in the next two subsections. Our result involves a refinement of the notion of singularity degree, which is developed based on the quantities $n_{\cal I}$, $n_{I_k}$ and $n_{J_k}$ for $2\le k\le \ell$ given in Definition~\ref{def nI}.

\begin{theorem}[Error bound under Assumption~\ref{assumption 1} with ${\frak g}_{F_i} (\epsilon) = \Theta(\epsilon^\alpha)$]\label{error bound framework 2}
    Consider a CI system $\{f_i\leq0,i\in[m]\}$ with a feasible $x_0$ and let $r>0$. Suppose that Assumption~\ref{assumption 1} holds with the given $x_0$ and $r>0$ for each $f_i$ satisfying $f_i(x_0) = 0$, and suppose there exists $\alpha\in (0,1]$ such that the associated $\mathfrak{g}_{F_i}(\cdot)$ can be taken as $\kappa_{F_i}(\cdot)^{\alpha}$ for some $\kappa_{F_i} > 0$. Let $S$ be the nonempty solution set and $s$ be the infimum of number of positive numbers among $n_{\mathcal{I}},n_{J_2},\dots,n_{I_\ell}$ defined in Definition~\ref{def nI} in all possible decompositions given in Lemma~\ref{relation decom}. Then there exists $\kappa>0$ such that for all $x\in \mathrm{B}(x_0,r)$, we have
    \begin{displaymath}
        \mathrm{d}(x,S)\leq\kappa\left(\max_{i\in[m]}[f_i(x)]_+\right)^{\alpha^s}.
    \end{displaymath}
    Moreover, $s\leq \min\{n,v\}$, where $n := \dim {\cal E}$ and $v$ is the singularity degree of the system.
\end{theorem}
\begin{proof}
    Consider a decomposition of $[m]$ (given as in Lemma~\ref{relation decom}) that has the smallest number of positive $n_{\mathcal{I}},n_{J_2},\dots,n_{I_\ell}$, i.e., the quantity $|n_{\mathcal{I}}|_0 + |n_{J_2}|_0 + \cdots +|n_{I_\ell}|_0$ is minimized:\footnote{Here, $|t|_0 := 1$ when $t\neq 0$ and is zero otherwise.} such a decomposition exists because the set of nonnegative integers is well-ordered. As specified in the theorem statement, we will denote the minimum value of $|n_{\mathcal{I}}|_0 + |n_{J_2}|_0 + \cdots +|n_{I_\ell}|_0$ by $s$, and we also denote the corresponding excess dimensions by $n^*_{\mathcal{I}},n^*_{J_2},\dots,n^*_{I_\ell}$. Then we see from the definition of singularity degree that $s\le v$.

    If $\mathcal{I}=[m]$, then $s = 0$ and the conclusion follows from Proposition~\ref{interior_eb2}. Now assume that $\mathcal{I}\neq[m]$.  By Theorem~\ref{deduce error bound}, we see that $\varphi = \Phi_{I_\ell}\diamond\Phi_{J_\ell}\diamond\dots\diamond\Phi_{J_2}\diamond\phi_{\mathcal{I}}$ (and $\varphi = \phi_{\mathcal{I}}$ if $\ell=1$) and each error-bound residual function is a positively rescaled shift of the error-bound residual functions given in Theorem~\ref{error bound framework}. Following the arguments in \cite[Lemma 2.1]{lindstrom2025optimal}, one can then deduce that $\varphi(\epsilon) = O(\epsilon^{\alpha^s})$. Finally, by the property of dimensions of affine sets, we have 
    \begin{displaymath}
    0\le n^*_{\mathcal{I}}+n^*_{J_2}+\dots+n^*_{I_\ell}\leq n,
    \end{displaymath}
    (If $\ell=1$, this becomes $0\leq n^*_{\mathcal{I}}\leq n$) which implies that $s\leq n$. 
\end{proof}

In the next two subsections, we consider some special functions and {\em explicitly verify} Assumption~\ref{assumption 0} (resp.,  Assumption~\ref{assumption 1}) for them, with (C1) (resp., (C4)) holding for ${\frak g}_\lambda(\cdot) = \kappa_{\lambda}(\cdot)^{\alpha}$ (resp., ${\frak g}_F(\cdot) = \kappa_{F}(\cdot)^{\alpha}$) for some $\kappa_{\lambda} > 0$ (resp. $\kappa_{F} > 0$) and $\alpha\in (0,1]$. We then derive error bounds for some special CI systems by invoking Theorem~\ref{error bound framework} (resp., Theorem~\ref{error bound framework 2}).

\subsection{Concrete examples that satisfy Assumption~\ref{assumption 0}}\label{sec4.2}

We present some concrete examples of functions $f$ that satisfy Assumption~\ref{assumption 0}. Our first class of examples is related to the notion of one-step facial residual functions ($\mathds{1}$-FRF) for closed convex cones, whose definition we recall below.
\begin{definition}[{One-step facial residual function ($\mathds{1}$-FRF); \cite[Definition 3.4]{lindstrom2023error}}]
Let $K$ be a closed convex cone and $z\in K^*$. A function $\psi_{K,z}:\mathbb{R}_+\times\mathbb{R}_+\to\mathbb{R}_+$ is called a one-step facial residual function ($\mathds{1}$-FRF) for $K$ and $z$ if it satisfies the following properties:
\begin{enumerate}
    \item $\psi_{K,z}$ is nonnegative, nondecreasing in each argument and $\psi_{K,z}(0,t)=0$ for every $t\in\mathbb{R}_+$.
    \item The following implication holds for every $x\in\mathrm{span}\,K$ and every $\epsilon\geq0$:
    \[
    \mathrm{d}(x,K)\leq\epsilon,\quad\langle x,z\rangle\leq\epsilon\implies\mathrm{d}(x,K\cap\{z\}^\perp)\leq\psi_{K,z}(\epsilon,\|x\|).
    \]
\end{enumerate}
\end{definition}

The $\mathds{1}$-FRF expresses the error bound between a cone $K$ and one of its supporting hyperplanes. For a convex conic feasibility problem (see \cite{lindstrom2023error}), once all the $\mathds{1}$-FRFs for the cone and its subfaces are determined, by making use of a facial reduction algorithm, one can obtain the error bound for this problem. Since $\mathds{1}$-FRFs of many cones are known (see, e.g., \cite[Table~1]{wang2025error}), by building a connection between $\mathds{1}$-FRF and Assumption~\ref{assumption 0} as in the next theorem, we can make use of $\mathds{1}$-FRFs to construct error bounds for some special CI systems.

\begin{proposition}[$\mathds{1}$-FRF implies Assumption~\ref{assumption 0}]\label{1-FRF to Assumption}
    Let $x_0\in\mathcal{E}$, $r>0$ and $f:\mathcal{E}\to\mathbb{R}$ be a positively homogeneous convex function with $f(x_0)=0$ such that $K_f:=\{z\mid f(z)\leq0\}$ is a closed convex cone whose proper exposed faces are all polyhedral, and there exists an $\hat x\in\cal E$ such that $f(\hat x)<0$. 
    
   Then Assumption~\ref{assumption 0} holds with the given $x_0$ and $r>0$. Specifically, the index set $\Lambda$ therein can be taken as $K_f^*\setminus\{0\}$, and for each $\hat z\in \Lambda$, $F_{\hat z}=K_f\cap\{\hat{z}\}^\perp$ and the associated $\mathfrak{g}_{\hat z}(\cdot)$ can be taken as ${\psi}_{K_f,\hat{z}}(\kappa(\cdot),\|x_0\|+r)$ for some $\kappa>0$ and a one-step facial residual function $\psi_{K_f,\hat{z}}$ for $K_f$ and $\hat{z}$.
\end{proposition}

\begin{proof}
Take any convex set $D\subseteq\mathcal{E}$ such that $x_0\in D\cap\{z\mid f(z)\leq0\}$ and $D\cap\{z\mid f(z)\leq0\}=D\cap\{z\mid f(z)=0\}$. Then we have
    \begin{displaymath}
        D\cap\{z\mid f(z)\leq0\}=D\cap\{z\mid f(z)=0\}\overset{\mathrm{(a)}}{=}D\cap\bdry\{z\mid f(z)\leq0\}\subseteq\bdry\{z\mid f(z)\leq0\}
    \end{displaymath}
    where (a) holds thanks to \cite[Theorem~7.6]{rockafellar1970convex}, the fact that $f^{-1}\{0\}\neq \emptyset$ (this set contains $x_0$) and the existence of the Slater point $\hat x$. The above display implies that $D\cap\interior\{z\mid f(z)\leq0\}=\emptyset$. In view of this and the separation theorem, we can properly separate $D$ from $\{z\mid f(z)\leq0\}$ by some nonzero $\hat{z}\in\{z\mid f(z)\leq0\}^*$ (see \cite[Theorem~11.3]{rockafellar1970convex}); in particular, we have 
    \begin{equation}\label{Another_haha}
    \langle \hat{z},x\rangle\leq0 \le \langle\hat z,z\rangle\ \ \forall x\in D\ {\rm and }\ \forall z\in \{z\mid f(z)\le 0\}.
    \end{equation}
    Consequently, thanks to the fact that $F_{\hat z}=\{z\mid f(z)\leq0\}\cap \{\hat{z}\}^\perp$, we have $F_{\hat z}$ is a proper exposed face of $\{z\mid f(z)\leq0\}$ and we can deduce from the above display that $D\cap\{z\mid f(z)\leq0\}\subseteq F_{\hat z}$, which further implies that $D\cap\{z\mid f(z)\leq0\} = D\cap F_{\hat z}$. In addition, we see that for all $x\in \mathrm{B}(x_0,r)\cap D$,
    \begin{align}
        \mathrm{d}(x,F_{\hat z})&\overset{\mathrm{(a)}}=\mathrm{d}(x,\{z\mid f(z)\leq0\}\cap \{\hat{z}\}^\perp)\overset{\mathrm{(b)}}\leq\psi_{{\{z\mid f(z)\leq0\},\hat{z}}}(\mathrm{d}(x,\{z\mid f(z)\leq0\}),\|x\|)\notag\\&\overset{\mathrm{(c)}}\leq\psi_{\{z\mid f(z)\leq0\},\hat{z}}(\mathrm{d}(x,\{z\mid f(z)\leq0\}),\|x_0\|+r)\label{FRF eq1},
    \end{align}
    where (a) holds since $F_{\hat z}=\{z\mid f(z)\leq0\}\cap \{\hat{z}\}^\perp$, (b) holds due to the definition of $\mathds{1}$-FRF, \eqref{Another_haha} (which implies $\langle \hat z,x\rangle\le 0$) and the fact that $\mathrm{span}\{z\mid f(z)\leq0\}=\mathcal{E}$, and (c) holds because $\mathds{1}$-FRF is nondecreasing in each argument. Finally, from the existence of the Slater point and Proposition~\ref{interior_eb2}, there exists a constant $\kappa > 0$ such that
    \begin{equation}\label{FRF eq2}
        \mathrm{d}(y,\{z\mid f(z)\leq0\})\leq\kappa[f(y)]_+\ \ \forall y\in B(x_0,r).
    \end{equation}
    Combining \eqref{FRF eq1} and \eqref{FRF eq2}, we obtain the desired inequality \eqref{A_relation_for_proof}.
\end{proof}
\begin{corollary}[$p$-norm satisfies Assumption~\ref{assumption 0}]\label{p cone to Assumption}
    Let $(x_0,t_0)\in\mathbb{R}^{n_1+n_2}$, $r>0$ and $f:\mathbb{R}^{n_1+n_2}\to\mathbb{R}$ satisfy $f(x_0,t_0)=0$ and $f(x,t)=\omega\|x_B\|_p-t_i$ for some $\omega>0$ and $1<p<\infty$, where $x_B\in\mathbb{R}^{|B|}$ is the subvector of $x\in\mathbb{R}^{n_1}$ indexed by $B$ with $|B|\ge 2$ and $t_i$ denotes the $i$-th coordinate of the vector $t\in\mathbb{R}^{n_2}$. Then there exists an index set $\Lambda$ such that $f$ together with the indexed family of polyhedral sets $(F_\lambda)_{\lambda\in\Lambda}$ satisfies Assumption~\ref{assumption 0} with the given $(x_0,t_0)$ and $r>0$,
    and the associated $g_{\lambda}(\cdot)$ therein can be taken as $\kappa_\lambda(\cdot)^{\min\{\frac{1}{2},\frac{1}{p}\}}$ for some $\kappa_\lambda>0$.
\end{corollary}
\begin{proof}
    Let $K_f:=\{(z,s)\mid f(z,s)\leq0\}$, and let  $\Lambda=K_f^*\backslash\{0\}$ and the indexed family of polyhedral sets $(F_{\hat z})_{\hat z\in\Lambda}=(K_f\cap\{\hat{z}\}^\perp)_{\hat z\in \Lambda}$, each element of which is a proper exposed face of $K_f$.
    We first note that $K_f$ is isomorphic to $\mathcal{K}_p^{|B|+1}\times\mathbb{R}^{n_1+n_2-|B|-1}$ for some $p$-cone $\mathcal{K}_p^{|B|+1}$. 
    Since $|B|\ge 2$, we see that the $p$-cone is strictly convex, which implies that all proper exposed faces of $K_f$ are polyhedral. In view of this, the fact that $\{f\leq0\}$ is strictly feasible, and \cite[Lemma 2.2, Theorem 4.1 and Corollary 4.1]{lindstrom2025optimal},
we can invoke Proposition~\ref{1-FRF to Assumption} to deduce that $f$ and $(F_{\hat z})_{\hat z\in\Lambda}$ satisfy Assumption~\ref{assumption 0} with the given $(x_0,t_0)$ and $r>0$, and the associated $\mathfrak{g}_{\hat z}(\cdot)$ can be taken as $\kappa_{\hat z}(\cdot)^{\min\{\frac{1}{2},\frac{1}{p}\}}$ for some $\kappa_{\hat z}>0$.
\end{proof}
Our next class of functions verifying Assumption~\ref{assumption 0} is the class of polyhedral
functions.
\begin{proposition}[Polyhedral function satisfies Assumption~\ref{assumption 0}]\label{polyhedral function}
    Let $x_0\in\mathbb{R}^n$, $r>0$ and $f:\mathbb{R}^n\to\mathbb{R}$ be a polyhedral function with $f(x_0)=0$. Then there exists an index set $\Lambda$ such that $f$ together with an indexed family of polyhedral sets $(F_\lambda)_{\lambda\in \Lambda}$ satisfies Assumption~\ref{assumption 0} with the given $x_0$ and $r>0$, and for every $\lambda\in\Lambda$ the associated $\mathfrak{g}_{\lambda}(t)$ can be taken as $\kappa_\lambda\cdot t$ for some $\kappa_\lambda>0$.
\end{proposition}
\begin{proof}
    If $\{z\mid f(z)\leq0\}=\{z\mid f(z)=0\}$, then we take $\Lambda:=\{1\}$, $F_1:=\{z\mid f(z)=0\}$. Obviously $F_1$ is polyhedral, and for every convex set $D\subseteq\mathbb{R}^n$, it holds that $D\cap\{z\mid f(z)\leq0\}=D\cap F_1$. Moreover, we have
    \begin{displaymath}
        \mathrm{d}(x,F_1)\overset{\mathrm{(a)}}=\mathrm{d}(x,\{z\mid f(z)\leq0\})\overset{\mathrm{(b)}}\leq\kappa_1[f(x)]_+\quad\forall x\in\mathbb{R}^n,
    \end{displaymath}
    where (a) holds thanks to the fact that $F_1=\{z\mid f(z)\leq0\}$, (b) holds for some constant $\kappa_1>0$ thanks to the fact that $f$ is a polyhedral function and the Hoffman's error bound.
    
    On the other hand, if $\{z\mid f(z)\leq0\}\neq\{z\mid f(z)=0\}$, then we take 
    \[
    \Lambda:=\{H:H\ \text{is a supporting hyperplane of }\{z\mid f(z)\leq0\}\},
    \]
    and for every $H\in\Lambda$ define
    \[
    F_H:=H\cap\{z\mid f(z)\leq0\}.
    \]
    Take a convex set $D$ such that $x_0\in D\cap\{z\mid f(z)\leq0\}$ and $D\cap\{z\mid f(z)\leq0\}=D\cap \{z\mid f(z)=0\}$, which implies that $D\cap\interior\{z\mid f(z)\leq0\}=\emptyset$ (thanks to the supposition $\{z\mid f(z)\leq0\}\neq\{z\mid f(z)=0\}$, the fact that $f^{-1}\{0\}\neq\emptyset$, and \cite[Theorem~7.6]{rockafellar1970convex}). We deduce from this and \cite[Theorem~11.3]{rockafellar1970convex} the existence of a separating hyperplane $H$ that properly separates $D$ from $\{z\mid f(z)\leq0\}$. Then $F_H=H\cap\{z\mid f(z)\leq0\}$ is a proper face of $\{z\mid f(z)\leq0\}$ and we have $D\cap\{z\mid f(z)\leq0\}\subseteq F_H$, which further implies that $D\cap\{z\mid f(z)\leq0\}=D\cap F_H$. In addition, for all $x\in\mathrm{B}(x_0,r)\cap D$, we have
    \begin{align*}
       \mathrm{d}(x,F_H)&=\mathrm{d}(x,H\cap\{z\mid f(z)\leq0\})\overset{\mathrm{(a)}}\leq\kappa_H(\mathrm{d}(x,H)+\mathrm{d}(x,\{z\mid f(z)\leq0\}))\\&\overset{\mathrm{(b)}}\leq2\kappa_H \, \mathrm{d}(x,\{z\mid f(z)\leq0\})\overset{\mathrm{(c)}}\leq 2\kappa_H\kappa_f[f(x)]_+,
    \end{align*}
    where (a) holds for some constant $\kappa_H>0$ thanks to Hoffman's error bound, (b) holds because $\mathrm{d}(x,H)\leq\mathrm{d}(x,\{z\mid f(z)\leq0\})$ (since $x\in D$ and $H$ properly separates $D$ from $\{z\mid f(z)\leq0\}$), (c) holds for some constant $\kappa_f>0$ thanks to the Hoffman's error bound and the polyhedrality of $f$.
\end{proof}

\subsection{Concrete examples that satisfy Assumption~\ref{assumption 1}}\label{sec4.1}

We present two concrete examples of functions $f$ that satisfy Assumption~\ref{assumption 1} with ${\frak g}_F(t) = \Theta(t^\alpha)$ for some $\alpha\in (0,1]$.
This includes the case when
\begin{itemize}
\item $f(x)=h(Ax+b)+\langle c,x\rangle$ for some $h$ that is strongly convex on every compact convex set, nonzero matrix $A$ and vectors $b$ and $c$ of suitable dimensions; and
\item $f$ is a nonconstant convex polynomial. 
\end{itemize}
Our next proposition concerns the first case.

\begin{proposition}[Strongly convex function composed with affine mapping satisfies Assumption~\ref{assumption 1}]\label{strongly convex}
    Let $x_0\in\mathbb{R}^n$, $r>0$ and $f:\mathbb{R}^n\to \mathbb{R}$ be a convex function with $f(x_0)= 0$ such that $f(x)=h(Ax+b)+\langle c,x\rangle$ for some function $h:\mathbb{R}^{\tilde n}\to \mathbb{R}$ that is strongly convex on every compact convex set, $A\in \mathbb{R}^{\tilde n\times n}\backslash\{0\}$, $b\in \mathbb{R}^{\tilde n}$ and $c\in \mathbb{R}^n$. Define $\mathcal{F}:=\{F^y\mid y\in{\rm Range}(A)+b\}$, with 
    \begin{equation}\label{Face_definition}
    F^y:=\{z\mid Az+b-y=0,\langle c,z\rangle+h(y)=0\}\ \ \ \ \forall y\in {\rm Range}(A)+b.
    \end{equation}
    Then $f$ together with $\mathcal{F}$ satisfies Assumption~\ref{assumption 1} with the given $x_0$ and $r > 0$, and the associated $\mathfrak{g}_{F}(\cdot)$ can be taken as $\kappa_{F}(\cdot)^{\frac{1}{2}}$ for some $\kappa_{F} > 0$.
\end{proposition}
\begin{proof}
We need to prove that $f$ and $\mathcal{F}$ together with the given $x_0$ and $r>0$ satisfy (C2), (C3) and (C4) in Assumption~\ref{assumption 1} and show that the associated $\mathfrak{g}_{F}(\cdot)$ in (C4) can be taken as $\kappa_{F}(\cdot)^{\frac{1}{2}}$ for some $\kappa_{F}>0$.

\paragraph{Singularity condition}
Take a nonempty convex set $C\subseteq\{z\mid f(z)=0\}$. We claim that $Ax+b$ is invariant over all $x\in C$. To see this, take any two distinct $x^1$, $x^2\in C$ and suppose that $y^1\neq y^2$, where $y^1:=Ax^1+b$ and $y^2:=Ax^2+b$. Then we have
    \begin{align*}
        f(\lambda x^1&+(1-\lambda)x^2)=h(\lambda y^1+(1-\lambda)y^2)+\langle c,\lambda x^1+(1-\lambda)x^2\rangle\\&<\lambda(h(y^1)+\langle c,x^1\rangle)+(1-\lambda)(h(y^2)+\langle c,x^2\rangle)=0\quad\forall \lambda\in(0,1),
    \end{align*}
where the strict inequality holds thanks to the strict convexity of $h$ and the supposition that $y^1\neq y^2$, and the last equality holds because $x^1$, $x^2\in C\subseteq\{z\mid f(z)=0\}$. This contradicts the fact that $\lambda x^1+(1-\lambda)x^2\in C\subseteq\{z\mid f(z)=0\}$. 

Since $Ax+b$ is invariant over all $x\in C$, we can {\em uniquely} define a vector $\hat{y}:=Ax+b$ by picking any $x\in C$. Since $C\subseteq\{z\mid f(z)=0\}$ implies $\langle c,x\rangle+h(\hat{y})=0$ for every $x\in C$, we conclude that $C\subseteq F^{\hat{y}}$ in view of \eqref{Face_definition}.

\paragraph{Regularity condition}
Take an $F^y\in\mathcal{F}$ and take any $x\in\mathbb{R}^n$ and $x^1,x^2\in F^y$. From the definition of $F^y$ in \eqref{Face_definition}, we have $Ax^1+b=y$, $Ax^2+b=y$, $\langle c,x^1\rangle+h(y)=0$ and $\langle c,x^2\rangle+h(y)=0$. Consequently, we have $Ax^1-Ax^2=0$ and $\langle c,x^1-x^2\rangle=0$ and hence
\begin{align*}
    f(x+x^1-x^2)&=h(Ax+Ax^1-Ax^2+b)+\langle c,x+x^1-x^2\rangle\\&=h(Ax+b)+\langle c,x\rangle=f(x).
\end{align*}

\paragraph{Growth condition}
Take an $F^y\in\mathcal{F}$ such that $x_0\in F^y$. Then using the definition of $F^y$ in \eqref{Face_definition}, we deduce from the Hoffman's error bound that there exists a constant $\kappa_1 > 0$ such that for all $x\in \mathbb{R}^n$,
\begin{align}
\mathrm{d}(x,F^y)&=\mathrm{d}(x,\{z\mid Az+b=y\}\cap\{z\mid \langle c,z\rangle+ h(y)=0\})\notag\\
&\leq\kappa_1(\|Ax+b-y\|+|\langle c,x\rangle+h(y)|).\label{strongly convex 1}
\end{align}
In addition, by the strong convexity of $h$ on the compact convex set $A{\rm B}(x_0,r)+b$ and noting that $y = Ax_0 + b$ because $x_0\in F^y$, there exists a constant $\sigma>0$ such that for all $x\in {\rm B}(x_0,r)$,
\begin{align}
        h(A x + b)&\geq h(y)+\langle v,A x + b-y\rangle+\frac{\sigma}{2}\|A x + b-y\|^2\ \ \ \ \forall v\in \partial h(y).\label{strongly convex 40}
\end{align}

Now, suppose that $x\in {\rm B}(x_0,r)$ and $f(\lambda x+(1-\lambda)\Proj_{F^y}x)>0$ for all $\lambda\in(0,1]$. For the second term in \eqref{strongly convex 1}, we have
\begin{align}\label{strongly convex 2}
|\langle c,x\rangle+h(y)|&\leq|\langle c,x\rangle+h(Ax+b)|+|h(Ax+b)-h(y)|\notag\\
&\leq \langle c,x\rangle+h(Ax+b)+L\|Ax+b-y\|,
\end{align}
where the last inequality holds because $\langle c,x\rangle+h(Ax + b)=f(x)>0$ and we let $L$ be the Lipschitz constant of $h$ on the compact convex set $A\mathrm{B}(x_0,r)+b$; recall that this set contains $y$ because $y = Ax_0 + b$ thanks to $x_0\in F^y$.

We next derive an upper bound for $\|Ax+b-y\|$. To this end, we introduce the auxiliary function $H(s,t):=h(s)+\langle c,t\rangle$.
Notice that the fact $\Proj_{F^y}x\in F^y$ and \eqref{Face_definition} imply
\begin{align}\label{equation123}
A \Proj\nolimits_{F^y}x + b = y \ \ {\rm and}\ \ H(y,\Proj\nolimits_{F^y}x)=\langle c,\Proj\nolimits_{F^y}x\rangle + h(y) = 0.
\end{align}
Moreover, we have from the supposition $f(\lambda x+(1-\lambda)\Proj_{F^y}x)>0$ for every $\lambda\in(0,1]$ and the first relation in \eqref{equation123} that for every $\lambda\in(0,1]$,
\begin{align*}
H(\lambda(A x + b) + (1-\lambda)y,\lambda x + (1-\lambda)\Proj\nolimits_{F^y}x) = f(\lambda x+(1-\lambda)\Proj\nolimits_{F^y}x)>0.
\end{align*}
The above two displays imply that $H'((y,\Proj\nolimits_{F^y}x); (A x + b-y,x-\Proj\nolimits_{F^y}x))\ge 0$.
Since $\partial H(s,t)=\partial h(s) \times \{c\}$, we can now conclude from 
 \cite[Theorem 23.4]{rockafellar1970convex} that there exists $v\in\partial h(y)$ such that
    \begin{equation}\label{strongly convex 3}
        \langle v,A x + b-y\rangle+ \langle c,x-\Proj\nolimits_{F^y}x\rangle=\left\langle\begin{bmatrix} v \\ c\end{bmatrix},\begin{bmatrix} A x + b-y \\ x-\Proj\nolimits_{F^y}x \end{bmatrix}\right\rangle\geq0.
    \end{equation}
Using this together with \eqref{strongly convex 40}, we see further that
    \begin{align}
        h(A x + b)&\geq h(y)+\langle v,A x + b-y\rangle+\frac{\sigma}{2}\|A x + b-y\|^2\notag\\
        &\overset{\mathrm{(a)}}{\geq} h(y)+\langle c,\Proj\nolimits_{F^y}x-x\rangle+\frac{\sigma}{2}\|A x + b-y\|^2\notag\\
        &\overset{\mathrm{(b)}}{=}-\langle c,x\rangle+\frac{\sigma}{2}\|A x + b-y\|^2\label{strongly convex 4},
    \end{align}
where (a) holds due to \eqref{strongly convex 3} and (b) holds because of the second relation in \eqref{equation123}. Combining \eqref{strongly convex 1}, \eqref{strongly convex 2}, \eqref{strongly convex 4}, we see that there exists a constant $\kappa>0$ such that for any $x\in {\rm B}(x_0,r)$ that satisfies $f(\lambda x+(1-\lambda)\Proj_{F^y}x)>0$ for all $\lambda\in(0,1]$, we have
\begin{displaymath}
    \|x-\Proj\nolimits_{F^y}x\|=\mathrm{d}(x,F^y)\leq\kappa(h(Ax+b)+\langle c,x\rangle)^{1/2}=\kappa(f(x))^{1/2}.
\end{displaymath}
Thus, the associated $\mathfrak{g}_{F}(\cdot)$ in Assumption~\ref{assumption 1} can be taken as $\kappa_{F}(\cdot)^{\frac{1}{2}}$ for some $\kappa_{F}>0$. 

\end{proof}

We then consider the case when $f$ is a convex polynomial. We first prove the following technical lemma, which is an extension of Proposition~\ref{Yang poly lemma} to the case where the polynomial may not have an isolated zero. Note that we state the lemma for polynomials defined on an arbitrary finite-dimensional subspace as the lemma will be applied to some affine subsets of $\mathbb{R}^n$ later for establishing the desired error bound.

\begin{lemma}\label{poly lemma}
    Let $\mathbb{V}$ be an $n$-dimensional subspace and $f:=\sum_{i=2}^df^i$ be a nonzero convex polynomial on $\mathbb{V}$, where for each $i$, $f^i$ is an $i$-th order homogeneous polynomial. Then $f(x)\geq0$ for all $x\in\mathbb{V}$, $M:=\{z\in\mathbb{V}\mid f(z)\leq0\}$ is a subspace, and for any $r>0$ there exists $\kappa>0$ such that
    \begin{equation}\label{poly lemma display}
    \mathrm{d}(x,M)\leq\kappa\left(f(x)\right)^{\frac{1}{d}}\quad\forall\|x\|<r.
    \end{equation}
\end{lemma}
\begin{proof} 
Since $f(0)=0$ and $\nabla f(0)=0$, we have $f(x)\geq0$ for all $x\in\mathbb{V}$ by the convexity of $f$. In addition, thanks to \cite[Corollary 1.2.6]{krantz2002primer}, we see that $M = \{z\in \mathbb{V}\mid f(z)\leq0\} =  \{z\in \mathbb{V}\mid f(z)=0\}$ is either a singleton or an affine set with dimension at least one. Since $0\in M$, we conclude that $M$ is a subspace. 

We next turn to proving \eqref{poly lemma display}. We consider two cases.

\noindent \underline{\bf Case (a)}. It holds that $f(x) > 0$ for all $x\in \mathbb{V}\backslash\{0\}$.

In this case, we first assume in addition that $\mathbb{V} = \mathbb{R}^n$ and show that for any $r>0$ there exists $\kappa_1>0$ such that
    \begin{equation}\label{poly lemma eq1}
    \|x\|\leq\kappa_1 f(x)^{\frac{1}{d}}\quad\forall\|x\|<r.
    \end{equation}
To this end, notice that if $r<1$, then \eqref{poly lemma eq1} follows directly from Proposition~\ref{Yang poly lemma}. On the other hand, if $r\geq1$, then we have
\begin{displaymath}
    \|x\|=2r\left\|\frac{x}{2r}\right\|\overset{\mathrm{(a)}}{\leq}2r\kappa_1\left(f\left(\frac{x}{2r}\right)\right)^{\frac{1}{d}}\overset{\mathrm{(b)}}{\leq}2r\kappa_1\left(\frac{f(x)}{2r}\right)^{\frac{1}{d}}=(2r)^{1-\frac{1}{d}}\kappa_1 f(x)^{\frac{1}{d}},
\end{displaymath}
where (a) holds for some constant $\kappa_1 > 0$ according to Proposition~\ref{Yang poly lemma} and (b) follows from the convexity of $f$ and the fact that $f(0)=0$. Thus, \eqref{poly lemma eq1} holds. 

Next, noticing that any $n$-dimensional vector space $\mathbb{V}$ can be expressed as $\mathbb{V} = T\mathbb{R}^n$ for some linear isometry $T$ and that $f\circ T$ is still a convex polynomial and $f^i\circ T$ is an $i$-th order homogeneous polynomial for each $i$, we deduce from \eqref{poly lemma eq1} that \eqref{poly lemma display} holds if we additionally have $f(x) > 0$ whenever $x\neq 0$.

\noindent \underline{\bf Case (b)}. We look at the general case where $f$ may be zero for some $x\neq0$.

We again first assume in addition that $\mathbb{V}=\mathbb{R}^n$.  
Recall that $M = \{z\mid f(z)\leq0\}$ is a subspace. We can thus decompose $\mathbb{R}^n$ as $M\oplus M^\perp$. 

We claim that 
\begin{equation}\label{poly lemma eq2}
    f(x)=f(\Proj\nolimits_{M^\perp}x)\quad\forall x\in\mathbb{R}^n.
\end{equation} 
To see this, we first note that $f(x^1+\lambda(x^2-x^1))=0$ for all $x^1,x^2\in M$ and $\lambda\in\mathbb{R}$ since $x^1+\lambda(x^2-x^1)\in M$. This implies that
    \begin{displaymath}
        f^\infty(x^2-x^1)=\sup_{\lambda>0}\frac{f(x^1+\lambda(x^2-x^1)) - f(x^1)}{\lambda}=0
    \end{displaymath}
    Similarly, by interchanging the roles of $x^1$ and $x^2$, one can show that $f^{\infty}(x^1-x^2)=0$.
    These together with \cite[Theorem~2.5.3]{auslender2003asymptotic} give
    \begin{displaymath}
        f(x+\lambda(x^2-x^1))=f(x)\ \ \ \ \forall\lambda\in\mathbb{R},x\in\mathbb{R}^n.
    \end{displaymath}
    Setting $\lambda=1$, $x^1=\Proj\nolimits_M x$ and $x^2=0$ in the above display, we obtain \eqref{poly lemma eq2}.

   Now, define $g:M^\perp \rightarrow \mathbb{R}$ by $g=f|_{M^{\perp}}$. Then $g(u) > 0$ for all $u\in M^\perp\backslash\{0\}$: indeed, if $g(u) = 0$, then $u\in M^\perp$ and $f(u) = 0$, which implies that $u\in M^\perp\cap M = \{0\}$.   
   Next, notice that for any $x$ with $\|x\|<r$, we have the decomposition $x=\Proj_{M}x+u$ for some $u\in M^\perp$ and it holds that
    \begin{displaymath}
        \|u\|=\|x-\Proj\nolimits_{M}x\|\leq\|x\|<r,
    \end{displaymath}
    where the first inequality holds because $0\in M$. 
    Hence, we can apply the conclusion of {\bf Case (a)} above to $g$ to deduce the existence of a constant $\kappa_1 > 0$ such that for all $\|x\|< r$,
    \[
    \mathrm{d}(x,M)=\|u\|\leq\kappa_1 g(u)^{\frac{1}{d}}=\kappa_1 f(u)^{\frac{1}{d}}=\kappa_1 f(x)^{\frac{1}{d}},
    \]
    where the last equality holds thanks to \eqref{poly lemma eq2} and the fact that $u=\Proj_{M^\perp}x$. We have thus shown \eqref{poly lemma display} for the case when $\mathbb{V} = \mathbb{R}^n$.
    
Finally, to see that \eqref{poly lemma display} still holds if $\mathbb{R}^n$ is replaced by an arbitrary vector space $\mathbb{V}$ of dimension $n$, just note that $\mathbb{V} = T\mathbb{R}^n$ for some linear isometry $T$ and that $f\circ T$ is still a convex polynomial and for each $i$, $f^i\circ T$ is an $i$-th order homogeneous polynomial.
\end{proof}

\begin{proposition}[Convex polynomial satisfies Assumption~\ref{assumption 1}]\label{polynomial error bound}
    Let $x_0\in \mathbb{R}^n$, $r>0$ and $f:\mathbb{R}^n\to\mathbb{R}$ be a nonconstant convex polynomial with degree at most $d$ satisfying $f(x_0)=0$. Then there exists a family of affine sets $\mathcal{F}$ such that $f$ together with $\mathcal{F}$ satisfies Assumption~\ref{assumption 1} with the given $x_0$ and $r>0$, and the associated $\mathfrak{g}_{F}(\cdot)$ can be taken as $\kappa_{F}(\cdot)^{\frac{1}{d}}$ for some $\kappa_{F}>0$.
\end{proposition}
\begin{proof}
Let
    \[
    {\cal F} :=\{F:\; \mbox{$F$ is a maximal affine subset of }\{z\mid f(z) = 0\}\}.
    \]
We will show that $f$ and $\mathcal{F}$ defined above satisfy (C2), (C3) and (C4) in Assumption~\ref{assumption 1} with the given $x_0$ and $r>0$, and argue that the associated $\mathfrak{g}_{F}(\cdot)$ in (C4) can be taken as $\kappa_{F}(\cdot)^{\frac{1}{d}}$ for some $\kappa_F>0$.  
    \paragraph{Singularity condition}
    Take any nonempty convex set $C\subseteq\{z\mid f(z)=0\}$ and consider any $x^1$ and $x^2$ in $C$. Then we have $f(x^1+\lambda(x^2-x^1))=0$ for all $\lambda\in[0,1]$ by the convexity of $C$. Thus, thanks to the property of polynomial (see, e.g., \cite[Corollary 1.2.6]{krantz2002primer}), we have $f(x^1+\lambda(x^2-x^1))=0$ for all $\lambda\in\mathbb{R}$. This shows that the affine hull of $C$ is contained in $\{z\mid f(z) = 0\}$. Consequently, there exists an $F\in {\cal F}$ containing the affine hull of $C$, and hence $C$.
    \paragraph{Regularity condition}
    Take an $F\in\mathcal{F}$, an $x\in \mathbb{R}^n$ and any $x^1$, $x^2\in F$. Since $F$ is affine, we have $x^1+\lambda(x^2-x^1)\in F$ for all $\lambda\in\mathbb{R}$. Consequently, we have $f(x^1+\lambda(x^2-x^1))=0$ for all $\lambda\in\mathbb{R}$, which implies that
    \begin{displaymath}
        f^\infty(x^2-x^1)=\sup_{\lambda>0}\frac{f(x^1+\lambda(x^2-x^1)) - f(x^1)}{\lambda}=0.
    \end{displaymath}
    Similarly, by interchanging the roles of $x^1$ and $x^2$, one can show that $f^{\infty}(x^1-x^2) = 0$.
    These together with \cite[Theorem~2.5.3]{auslender2003asymptotic} give
    \begin{equation}\label{polynomial 1}
        f(x+\lambda(x^2-x^1))=f(x)\ \ \ \ \forall \lambda\in\mathbb{R}.
    \end{equation}
    \paragraph{Growth condition}
    Take any $F\in\mathcal{F}$ such that $x_0\in F$. Since $F$ is affine and $x_0\in F$, we see that $V:= F - x_0$ is a subspace.  
    Define $g:V^\perp\to \mathbb{R}$ by $g(w) = f(x_0 + w)$. Then one can see that $g$ is a convex polynomial and $g(0)=f(x_0)=0$.
    
    Now, let $x\in\mathrm{B}(x_0,r)$ and $f(\lambda x+(1-\lambda)\Proj_{F}{x})>0$ for all $\lambda\in(0,1]$. We derive the desired upper bound for ${\rm d}(x,F)$. 
    
    We first consider the case $d= 1$. In this case, since $\{z\mid f(z)=0\}$ is affine and $F$ is a maximal affine subset of $\{z\mid f(z)=0\}$, we conclude that $F=\{z\mid f(z)=0\}$. Then
    \[
    \mathrm{d}(x,F)=\mathrm{d}(x,\{z\mid f(z)=0\})\leq\kappa |f(x)|=\kappa f(x),
    \]
    for some constant $\kappa>0$ thanks to the Hoffman's error bound (since $f$ is affine), and the last equality holds because $f(x)>0$.
    
    Next, we consider the case that $d\ge 2$. We first define
    \begin{equation}\label{def_u}
       u := x - \Proj\nolimits_{F}x.
    \end{equation}
    Then $u = x-x_0 - \Proj\nolimits_{F-x_0}(x-x_0) \in V^\perp$ and it holds that
    \begin{equation}\label{u_B_r}
    \|u\|=\|x-x_0-\Proj\nolimits_{F-x_0}(x-x_0)\|\leq\|x-x_0\|\leq r,
    \end{equation}
    where the first inequality holds because $0\in F-x_0$. Moreover, for all $\lambda\in(0,1]$, we have
    \[
    0 < f(\lambda x+(1-\lambda)\Proj\nolimits_{F}x)=f(\lambda u+\Proj\nolimits_{F}x)=f(\lambda u+x_0)=g(\lambda u),
    \]
    where the first equality follows from \eqref{def_u} and the second equality follows from (C3) of Assumption~\ref{assumption 1} we established above (see \eqref{polynomial 1}). Consequently, we have $g(\lambda u)>0$ for all $\lambda\in(0,1]$. Then we have
    \begin{displaymath}
        0< g(\lambda u)=g^1(\lambda u)+\sum_{i=2}^d g^i(\lambda u)\leq \lambda g^1(u)+\sum_{i=2}^d\lambda^i|g^i(u)|\ \ \ \forall \lambda\in (0,1];
    \end{displaymath}
    here, $g = \sum^d_{i=0} g^i$ with each $g^i$ being an $i$th-order homogeneous polynomial, and the first equality holds because $g^0(u) = 0$ (which holds because $g(0) = 0$).
    We deduce from the above display that 
    \begin{equation}\label{gu_geq_0}
      g^1(u)\geq0.
    \end{equation}

    Now, applying Lemma~\ref{poly lemma} to the convex polynomial $\sum_{i=2}^d g^i$ with $\mathbb{V}= V^\perp$ and $2r$ in place of $r$ there, and recalling that $u\in V^\perp\cap {\rm B}(0,r)$ (see \eqref{def_u} and \eqref{u_B_r}), we see that there exists a constant $\kappa_1>0$ such that\footnote{Specifically, there exist a constant $\kappa_1 > 0$ such that $\mathrm{d}(w,M)\leq\kappa_1\left(\sum_{i=2}^dg^i(w)\right)^{\frac{1}{d}}$ for all $w\in V^\perp$ with $\|w\| < 2r$, and then we set $w = u$ to obtain the first inequality in \eqref{polynomial 2}.}
    \begin{equation}\label{polynomial 2}
    \|u-\Proj\nolimits_{M}u\|=\mathrm{d}(u,M)\leq\kappa_1\left(\sum_{i=2}^dg^i(u)\right)^{\frac{1}{d}}\leq\kappa_1 g(u)^{\frac{1}{d}}
    =\kappa_1 f(x)^{\frac{1}{d}}.
    \end{equation}
    where $M := \{z\in V^\perp\mid \sum_{i=2}^d g^i(z)\le 0\}$, the second inequality follows from \eqref{gu_geq_0} and the last equality follows from \eqref{polynomial 1}, \eqref{def_u} and the definition of $g$. 
    
    We next claim that $M\cap\{z\in V^\perp\mid g^1(z)=0\} = \{0\}$. It is clear that $0\in M\cap\{z\in V^\perp\mid g^1(z)=0\}$. Suppose to the contrary that there exists $0\neq \hat z\in M\cap\{z\in V^\perp\mid g^1(z)=0\}$. Notice that $M$ is a subspace and $\sum_{i=2}^d g^i$ is always nonnegative according to Lemma~\ref{poly lemma}. Thus, $\hat z\in M$ implies that $\lambda\hat z\in M$ for any $\lambda \in \mathbb{R}$ and hence $\sum_{i=2}^d g^i(\lambda\hat z) = 0$ for all $\lambda\in \mathbb{R}$. Since $g^1(\hat z)=0$ (hence $g^1(\lambda\hat z)=0$) and we always have $g^0(\hat z) = 0$, we conclude that $g(\lambda\hat z) = 0$. Define $\hat F:= F + {\rm span}\{\hat z\}$. Then $\hat F$ is an affine set that strictly contains $F$, because $F = x_0 + V$ and $\hat z\in V^\perp\backslash\{0\}$. Moreover, for any $y\in F$ and $\lambda \in \mathbb{R}$, we have from \eqref{polynomial 1} and the fact $x_0\in F$ that
    \[
    f(y + \lambda \hat z) = f(x_0 + \lambda \hat z) = g(\lambda \hat z) = 0.
    \]
    This shows that $F\subsetneq\hat F \subseteq \{z\mid f(z) = 0\}$, contradicting the maximality of $F$.
    
    Using the fact that $M\cap\{z\in V^\perp\mid g^1(z)=0\} = \{0\}$, we obtain
    \begin{align}
       &\|\Proj\nolimits_{M}u\|=\mathrm{d}(\Proj\nolimits_{M}u, M\cap\{z\in V^\perp\mid g^1(z)=0\})\overset{\rm (a)}\leq\kappa_2 \, |g^1(\Proj\nolimits_{M}u)|\notag  \\
       & \overset{\rm (b)}\leq \kappa_2L\|u-\Proj\nolimits_{M}u\|+\kappa_2 \, |g^1(u)|\overset{\mathrm{(c)}}{=}\kappa_2L\|u-\Proj\nolimits_{M}u\|+\kappa_2 \, g^1(u)\notag\\
       &\overset{\mathrm{(d)}}{\leq} L\kappa_1\kappa_2 f(x)^{\frac{1}{d}}+\kappa_2g(u)=L\kappa_1\kappa_2 f(x)^{\frac{1}{d}}+\kappa_2f(x)\le (L\kappa_1\kappa_2+\kappa_2 \kappa_3) f(x)^{\frac1d}.\label{polynomial 4}
    \end{align}
    where (a) holds for some constant $\kappa_2>0$ thanks to Hoffman's error bound as $M$ (see Lemma~\ref{poly lemma}) and $\{z\in V^\perp\mid g^1(z)=0\}$ are both affine sets, (b) follows upon letting $L$ be the Lipschitz constant of the affine function $g^1$, (c) follows from \eqref{gu_geq_0}, (d) follows from \eqref{polynomial 2} and the fact that $\sum_{i=2}^dg^i(u)\geq0$ (see Lemma~\ref{poly lemma}), the last equality follows from \eqref{polynomial 1}, \eqref{def_u} and the definition of $g$, and the last inequality holds upon defining $\kappa_3:= \sup_{y\in {\rm B}(x_0,r)}|f(y)|^{1-\frac1d}$ and recalling that $x\in {\rm B}(x_0,r)$. Combining \eqref{polynomial 2} and \eqref{polynomial 4}, we obtain that
    \[
    \mathrm{d}(x,F)=
    \|x-\Proj\nolimits_{F}x\|=\|u\|\leq\|u-\Proj\nolimits_{M}u\|+\|\Proj\nolimits_{M}u\|\leq\kappa f(x)^{\frac{1}{d}}
    \]
    holds for some constant $\kappa>0$.
    Hence, the growth condition holds with the associated $\mathfrak{g}_{F}(\cdot)$ taken as $\kappa_{F}(\cdot)^{\frac{1}{d}}$ for some $\kappa_{F}>0$. 
\end{proof}

\subsection{Error bound results}
Based on Theorem~\ref{deduce error bound}, Theorem~\ref{error bound framework} (see also Remark~\ref{uniform_ERB}), Theorem~\ref{error bound framework 2}, Corollary~\ref{p cone to Assumption}, Proposition~\ref{polyhedral function}, Proposition~\ref{strongly convex} and Proposition~\ref{polynomial error bound}, we can readily derive the following result as a corollary.

\begin{theorem}\label{error bound result}
    Consider a CI system $\{f_i\leq0,i\in[m]\}$ with a feasible point $x_0$ and let $r>0$. Suppose that there exists a partition $\hat I_1\cup \hat I_2\cup \hat I_3\cup \hat I_4$ of $[m]$, with some $\hat I_i$ possibly empty, such that:
    \begin{enumerate}[{\rm (i)}]
       \item for each $i\in \hat I_1$, $f_i:\mathbb{R}^n\to \mathbb{R}$ is a polyhedral function;
       \item for each $i\in \hat I_2$, $f_i:\mathbb{R}^n\to \mathbb{R}$ is given by $f_i(x)=\omega_i\|x_{B_i}\|_p-x_{j_i}$ for some $\omega_i>0$ and $1<p<\infty$, where $x_{B_i}\in\mathbb{R}^{|B_i|}$ is the subvector of $x\in\mathbb{R}^{n}$ indexed by some $B_i$ with $|B_i|\ge 2$ and $j_i\notin B_i$;
       \item for each $i\in \hat I_3$, $f_i:\mathbb{R}^n\to \mathbb{R}$ is given by $f_i(x)=h_i(A_ix+b_i)+\langle c_i,x\rangle$ for some function $h_i:\mathbb{R}^{n_i}\to\mathbb{R}$ that is strongly convex on every compact convex set, $A_i\in\mathbb{R}^{n_i\times n}\setminus\{0\}$, $b_i\in\mathbb{R}^{n_i}$ and $c_i\in\mathbb{R}^n$;
       \item for each $i\in \hat I_4$, $f_i:\mathbb{R}^n\to \mathbb{R}$ is a nonconstant convex polynomial with degree at most $d$;
    \end{enumerate}
    Then there exist $\kappa > 0$ and $\alpha>0$ such that for all $x\in B(x_0,r)$, we have
    \begin{displaymath}
            \mathrm{d}(x,S)\leq\kappa\left(\max_{i\in[m]}[f_i(x)]_+\right)^\alpha.
    \end{displaymath}
    Moreover, one can choose, when $\hat I_1 = \emptyset$, that
    \[
    \alpha = \begin{cases}
    \min\{1/2,1/p\}^v & \mbox{ if } \hat I_2\neq\emptyset, \hat I_4 = \emptyset,\\
    \min\{1/2,1/p,1/d\}^v & \mbox{ if } \hat I_2\neq\emptyset, \hat I_4 \neq\emptyset,\\
    1/2^s & \mbox{ if } \hat I_2 = \emptyset, \hat I_3\neq\emptyset, \hat I_4 = \emptyset,\\
    1/d^s & \mbox{ if } \hat I_2 = \emptyset, \hat I_3 = \emptyset, \hat I_4\neq\emptyset, \\
     \min\{1/2,1/d\}^s& \mbox{ if } \hat I_2 = \emptyset, \hat I_3\neq\emptyset, \hat I_4 \neq\emptyset,\\
    \end{cases}
    \]
    where $v\, (\le m)$ is the singularity degree of the system and $s$ is the infimum of the number of positive numbers among $n_{\mathcal{I}},n_{J_2},\dots,n_{I_\ell}$ defined in Definition~\ref{def nI} in all possible decompositions given in Lemma~\ref{relation decom} (which is well-defined when $\hat I_1 = \hat I_2 = \emptyset$), and it holds that $s\le \min\{n,v\}$ when $s$ is well-defined. In addition, when $\hat I_1\neq\emptyset$, one can choose $\alpha$ as above except that each of the $s$ has to be replaced by $v$. 
    \end{theorem}

CI systems with each $f_i$ being a nonconstant convex polynomial on $\mathbb{R}^n$ of degree at most $d$ have been considered in \cite{borwein2014analysis} and a H\"olderian error bound of exponent $\max\left\{\frac{2}{(2d-1)^n+1},\frac{1}{\binom{n-1}{[(n-1)/2]}d^n}\right\}$ was derived. We see from Theorem~\ref{error bound result} that our approach leads to a sharper exponent. Actually, we answer affirmatively the open problem proposed by Borwein, Li and Yao in \cite[Remark~3.5 \& Section 6]{borwein2014analysis}, which asks whether the exponent of the error bound is $\frac{1}{d^n}$. We would also like to point out that in \cite[Theorem 3.1]{wang1994global}, H\"olderian error bounds of exponent $\frac{1}{2^{\hat v}}$ for some $\hat v\leq m$ was established for convex quadratic systems, where the $\hat v$ appears to be independent of the dimension of the problem. Our approach unifies these two seemingly unrelated results.


\smallskip 

The next example shows the tightness of our exponent for CI systems of nonconstant convex polynomials of degree at most $d\ge 2$. Note that a convex polynomial of degree $d\ge 2$ must have an even degree, and hence we only need to consider the case that $d$ is even. The example is taken from \cite[Example 3.1]{borwein2014analysis} and was used to illustrate that the exponent can be related to the maximum degree of the polynomials. 

\begin{example} 
    Let $d\ge 2$ be an even integer and $n\ge 2$. Consider the system $\{f_i\leq0,i\in[n]\}$ where $f_1(x)=x_1^d$, $f_i(x)=x_i^d-x_{i-1}$ for $i=2,\dots,n$, and $x=(x_1,\dots,x_n)$. From the preceding theorem, a (local) H\"{o}lderian error bound holds with an exponent $\frac{1}{d^n}$. Next, we show that this exponent is indeed tight. First, one can see that the solution set is $S=\{0\}$. Take $x(t)=(t^{d^{n-1}},t^{d^{n-2}},\dots,t)$. Then $d(x(t),S)$ converges to $0$ of order $t$ while $f_1(x(t))=t^{d^n}$ and $f_i(x(t))=0$ for each $i\in\{2,\dots,n\}$. Thus, for a (local) H\"{o}lderian error bound with exponent $\alpha$ to be true, $\alpha$ should be at most $\frac{1}{d^n}$. This confirms that the derived exponent here is tight. \footnote{The argument here also implies that the singularity degree for this CI system equals $n$. We note that this fact can be verified directly. For brevity, we omit the details.} 
\end{example}

Our next example concerns systems of nonconstant convex nonnegative polynomials of degrees at most $d$ on $\mathbb{R}^n$ with $d \ge 2$, which was considered in \cite[Theorem 4.3]{li2010asymptotically} and a H\"olderian error bound of exponent $1/((d-1)^n+1)$ was derived. We show that an improved (i.e., larger) exponent can be derived as a direct consequence of Theorem~\ref{error bound result}.
\begin{example}
Consider $\{p_i\leq0,i\in[m]\}$ where each $p_i$ is a nonconstant convex nonnegative polynomial on $\mathbb{R}^n$ with degree at most $d$. The solution set $S=\cap_{i\in[m]}\{z\mid p_i(z)\leq0\}=\cap_{i\in[m]}\{z\mid p_i(z)=0\}$ where the second equality holds because $p_i$ is nonnegative, which implies that $\mathcal{I}=\emptyset$. Moreover, for each $i\in[m]$, we have $p_i(x)=0$ for all $x\in\{z\mid p_i(z)\leq0\}$ since $p_i$ is nonnegative. Thus, a decomposition with $J_1=\emptyset$ and $I_1=[m]$ satisfies the conditions in Lemma~\ref{relation decom}, which implies that the singularity degree $v=1$. Then a H\"olderian error bound of exponent $1/d$ holds in view of Theorem~\ref{error bound result}.
\end{example}

We summarize in Table~\ref{tab:placeholder} the comparison between our results and existing error bound results for systems of nonconstant convex polynomials.

\begin{table}[htbp]
    \centering
    \label{tab:placeholder}
    \begin{tabular}{ccccc}
    \toprule
    &CI system & Existing H\"olderian exponent & Ours\\
    \midrule
    (a)&$f_1\leq0$ & $\frac{1}{(d-1)^n+1}$ & $\frac{1}{d}$ \\ [5 pt]
    (b)&$p_i\leq0,i\in[m]$ & $\frac{1}{(d-1)^n+1}$ & $\frac{1}{d}$ \\ [5 pt]
    (c)&$q_i\leq0,i\in[m]$ & $\frac{1}{2^{\hat v}}$ & $\frac{1}{2^s}$\\ [5 pt]
    (d)&$f_i\leq0, i\in[m]$ & $\max\Big\{\frac{2}{(2d-1)^n+1},\frac{1}{\beta(n-1)d^n}\Big\}$ & $\frac{1}{d^s}$\\
    \bottomrule
    \end{tabular}
    \caption{Error bound results for systems of nonconstant convex polynomials, where $f_i$ is a convex polynomial, $p_i$ is a nonnegative convex polynomial and $q_i$ is a convex quadratic. The existing H\"olderian error bound exponent for setting (a) is from \cite[Theorem 4.2]{li2010asymptotically}, that for setting (b) is from \cite[Theorem 4.3]{li2010asymptotically}, that for setting (c) is from \cite[Theorem 3.1]{wang1994global} and that for setting (d) is from \cite[Theorem 3.3]{borwein2014analysis}. Here, $\beta(t):=\binom{t}{[t/2]}$, and $s$ is as in Theorem~\ref{error bound result} (recall that $s\le \min\{m,n\}$), and $\hat v$ is the degree of singularity defined on \cite[page 7]{wang1994global}.}
\end{table}

\section{Further application via lifting}\label{sec5}

In this section, we introduce a lifting technique and combine it with all the techniques developed so far to obtain error bounds for CI systems involving more structured functions.

We start with the following lemma which studies how the singularity/nonsingularity properties of the inequalities in a system can be transferred to those of the inequalities in a ``lifted" system.
\begin{lemma}[Singular / nonsingular inequalities after lifting]\label{sum rule many}
    Consider a CI system $\{f_I\leq 0\}$ with nonempty solution set, where $I$ is a nonempty finite index set, and for each $i\in I$, the function $f_i=f_{i,1}+\dots+f_{i,m_i}$ for some $m_i\ge 2$ with each $f_{i,j}:\mathbb{R}^n\to\mathbb{R}$ being convex. We consider the following new CI system $\{g_{i,j}\leq0,i\in I,j\in[m_i]\}$, \footnote{Notice that $\{x\mid f_i(x)\leq 0,\ i\in I\} = \Pi(\{(x,t)\mid g_{i,j}(x,t)\leq0,j\in[m_i],i\in I\})$, where $\Pi(x,t) = x$ for any $(x,t)\in \mathbb{R}^n\times \mathbb{R}^{\sum_{i\in I}(m_i-1)}$.} where, for each $i \in I$, $g_{i,j}$, $j=1,\ldots,m_i$, are given by 
    \begin{align*}
    g_{i,j}(x,t)&:=f_{i,j}(x)-t_{i,j}, \ \ \ j=1,\ldots,m_i-1, \mbox{ and }\\
    g_{i,m_i}(x,t)&:=f_{i,m_i}(x)+t_{i,1}+\dots+t_{i,m_i-1}.
    \end{align*}
 Then the following statements hold.
    \begin{enumerate}[{\rm (i)}]
        \item If an index $\hat i$ in $I$ is nonsingular in $\{f_I\leq 0\}$, then each index in $\{(\hat i,j)\mid j\in[m_{\hat i}]\}$ is nonsingular in $\{g_{i,j}\leq0,i\in I,j\in[m_i]\}$.
        \item If $\{f_I\leq 0\}$ is singular, then $\{g_{i,j}\leq0,i\in I,j\in[m_i]\}$ is singular.
        \item For an index set $\tilde{I}\subseteq I$ with $|\tilde{I}|\ge 2$, if for an $\hat{i}\in \tilde{I}$, each index in $\tilde{I}\setminus\{\hat i\}$ is nonsingular in $\{f_{I\setminus\{\hat{i}\}}\leq 0\}$, then for an arbitrary $(\hat{i},\hat{j})\in\{(\hat{i},j)\mid j\in[m_{\hat i}]\}$, each index in $\{(i,j)\mid i\in \tilde{I},j\in[m_i]\}\setminus\{(\hat i,\hat j)\}$ is nonsingular in $\{g_{\{(i,j)\mid i\in I,j\in[m_i]\}\setminus\{(\hat i,\hat j)\}}\leq0\}$.
        \item For an arbitrary $(\hat i,\hat j)\in\{(i,j)\mid i\in I,j\in[m_i]\}$, we have that each index in $\{(\hat i,j)\mid j\in[m_{\hat i}]\setminus\{\hat j\}\}$ is nonsingular in $\{g_{i,j}\leq0,(i,j)\in \{(i,j)\mid i\in I,j\in[m_i]\}\setminus\{(\hat i,\hat j)\}\}$.
    \end{enumerate}
\end{lemma}
\begin{proof}
    Observe that
    \begin{equation}\label{sum rule many eq1}
        (x,t)\in \{(z,s)\mid g_{i,j}(z,s)\leq0,i\in I,j\in[m_i]\}\implies x\in \{z\mid f_I(z)\leq0\}
    \end{equation}
    because 
    \begin{equation}\label{Index_validity}
    \sum_{j\in[m_i]}g_{i,j}(x,t)=f_i(x)\ \ \ \forall i\in I.
    \end{equation}
    We now consider the four items successively below.

    (i): If $\hat i$ is nonsingular in $\{f_I\leq0\}$, then there exists an $\hat x\in\{z\mid f_I(z)\leq0\}$ such that $f_{\hat i}(\hat x)<0$. Choose $\hat t$ such that
    \begin{displaymath}
        g_{i,j}(\hat x,\hat t)=\frac{1}{m_{i}}f_i(\hat x)\quad\forall i\in I,j\in[m_i];
    \end{displaymath}
    such a choice is possible thanks to \eqref{Index_validity} and the definition of $g_{i,j}$.\footnote{Indeed, one can choose $\hat{t}_{i,j} = f_{i,j}(\hat x) - \frac{1}{m_{i}}f_i(\hat x)$ for $j\in [m_i-1]$ so that $g_{i,j}(\hat x,\hat t)=\frac{1}{m_{i}}f_i(\hat x)$ for $j\in [m_i-1]$, and check that this choice yields also $g_{i,m_i}(\hat x,\hat t)=\frac{1}{m_{i}}f_i(\hat x)$.\label{footnote6}}
    Then we have $g_{i,j}(\hat x,\hat t)\leq0$ for each $(i,j)\in\{(i,j)\mid i\in I\setminus\{\hat i\},j\in[m_i]\}$ and $g_{\hat i,j}(\hat x,\hat t)<0$ for each $j\in[m_{\hat i}]$ due to the fact that $f_{\hat i}(\hat x)<0$. This proves item (i). 
    
    (ii): If $\hat i$ is singular in $\{f_I\leq0\}$, then $f_{\hat i}(x)=0$ for all $x\in\{z\mid f_I(z)\leq0\}$. In view of this, \eqref{sum rule many eq1} and \eqref{Index_validity}, we deduce that for each $\hat j\in[m_{\hat i}]$, we have 
    \[
    g_{\hat i,\hat j}(x,t)=0\ \ \ \forall (x,t)\in\{(z,s)\mid g_{i,j}(z,s)\leq0,i\in I,j\in[m_i]\},
    \]
    which implies that $(\hat i,\hat j)$ is singular in $\{g_{i,j}\leq0,i\in I,j\in[m_i]\}$. This proves item (ii).

    (iii): Since each index in $\tilde{I}\setminus\{\hat i\}$ (which is nonempty because $|\tilde{I}|\ge 2$) is nonsingular in $\{f_{I\setminus\{\hat i\}}\leq0\}$, there exists an $\hat x\in \{z\mid f_{I\setminus\{\hat i\}}(z)\leq0\}$ such that $f_i(\hat x)<0$ for all $i\in \tilde{I}\setminus\{\hat i\}$. Assume we remove an inequality $g_{\hat i,\hat j}\leq0$ for the given $\hat i\in I$ and some $\hat j\in[m_{\hat i}]$. We now construct a suitable ``Slater" point based on $\hat x$ to complete the proof.
    
    To this end, we first take $\hat{t}_{i,j}$ with $i\in I\setminus\{\hat i\}$ and $j\in[m_i-1]$ such that
    \begin{equation}\label{hahahaha1}
        g_{i,j}(\hat x,\hat t)=\frac{1}{m_{i}}f_i(\hat x)\quad\forall i\in I\setminus\{\hat i\},j\in[m_i],
    \end{equation}
    which is possible as described in footnote~\ref{footnote6}. For $\hat{t}_{\hat i,j}$ with $j\in [m_{\hat i}-1]$, we choose them according to the value of $\hat j$. Specifically, if $\hat j\in[m_{\hat i}-1]$, we take
    \begin{equation}\label{hahahaha2}
        \hat{t}_{\hat{i},j}=
        \begin{cases}
        f_{\hat{i},j}(\hat{x})+1&\text{if }j\neq \hat j,\\
        -\sum_{i\neq \hat j}f_{\hat i,i}(\hat x)-m_{\hat i}+1&\text{if }j=\hat j,  \\
        \end{cases}
    \end{equation}
    and if $\hat j=m_{\hat i}$, we take
    \begin{equation}\label{hahahaha3}
        \hat{t}_{\hat i,j}=f_{\hat i,j}(\hat x)+1\quad\forall j\in[m_{\hat i}-1]. 
    \end{equation}
    
    From the above choice of $\hat t$, we have $g_{i,j}(\hat x,\hat t)=\frac{1}{m_i}f_i(\hat x)\leq0$ for all $i\in I\setminus\{\hat i\}$ and $j\in[m_i]$, and additionally $g_{i,j}(\hat x,\hat t)=\frac{1}{m_i}f_i(\hat x)<0$ for any $i\in \tilde{I}\setminus\{\hat i\}$ and $j\in[m_i]$. Moreover, if $\hat j\in[m_{\hat i}-1]$, then for each $j\in[m_{\hat i}-1]\setminus\{\hat j\}$, we have
    \begin{equation}\label{hahahaha4}
    g_{\hat i,j}(\hat x,\hat t)=f_{\hat i,j}(\hat x)-\hat{t}_{\hat i,j}=f_{\hat i,j}(\hat x)-(f_{\hat i,j}(\hat x)+1)=-1<0,
    \end{equation}
    and we can also compute that
    \begin{align}\label{hahahaha5}
    g_{\hat i,m_{\hat i}}&(\hat x,\hat t)=f_{\hat i,m_{\hat i}}(\hat x)+\sum_{i\in[m_{\hat i}-1]\setminus\{\hat j\}}\hat{t}_{\hat i,i}+\hat{t}_{\hat i,\hat j}\nonumber\\
    &=f_{\hat i,m_{\hat i}}(\hat x)+\sum_{i\in[m_{\hat i}-1]\setminus\{\hat j\}}f_{\hat i,i}(\hat x)+m_{\hat i}-2-\left(\sum_{i\neq \hat j}f_{\hat i,i}(\hat x)+m_{\hat i}-1\right)=-1<0.
    \end{align}
    Finally, if $\hat j=m_{\hat i}$, then for each $j\in[m_{\hat i}-1]$, we have
    \begin{equation}\label{hahahaha6}
    g_{\hat i,j}(\hat x,\hat t)=f_{\hat i,j}(\hat x)-\hat{t}_{\hat i,j}=f_{\hat i,j}(\hat x)-(f_{\hat i,j}(\hat x)+1)=-1<0.
    \end{equation}
    Thus each index in $\{(i,j)\mid i\in \tilde{I},j\in[m_i]\}\setminus\{(\hat i,\hat j)\}$ is nonsingular in $\{g_{i,j}\leq0,(i,j)\in\{(i,j)\mid i\in I,j\in[m_i]\}\setminus\{(\hat i,\hat j)\}\}$. This proves item (iii). 
    
    (iv): Pick any $\hat x\in\{z\mid f_I(z)\leq0\}$. We will construct a suitable ``Slater" point based on this $\hat x$ to complete the proof. Specifically, we construct $\hat{t}$ as in \eqref{hahahaha1}, \eqref{hahahaha2} and \eqref{hahahaha3}.\footnote{Note that \eqref{hahahaha1} is void when $I$ is a singleton, i.e., $I = \{\hat i\}$; in this case, we simply define $\hat{t}$ according to \eqref{hahahaha2} and \eqref{hahahaha3}.} Then using exactly the same computations in \eqref{hahahaha4}, \eqref{hahahaha5} and \eqref{hahahaha6} show that $(\hat x,\hat t)\in\{(z,s)\mid g_{i,j}(z,s)\leq0,(i,j)\in \{(i,j)\mid i\in I,j\in[m_i]\}\setminus\{(\hat i,\hat j)\}\}$ and $g_{\hat i,j}(\hat x,\hat t)=-1<0$ for each $j\in[m_{\hat i}]\setminus\{\hat j\}$. This proves item (iv).
\end{proof}

\begin{theorem}[Singularity degree after lifting]\label{lift degree}
    Let $\{f_i\leq 0,i\in[m]\}$ be a CI system with a nonempty solution set where each $f_i=f_{i,1}+\dots+f_{i,m_i}$ for some $m_i\ge 2$ with each $f_{i,j}:\mathbb{R}^n\to\mathbb{R}$ being convex. Consider the following new CI system $\{g_{i,j}\leq0,i\in [m],j\in[m_i]\}$, where
    \begin{align*}
    g_{i,j}(x,t)&:=f_{i,j}(x)-t_{i,j}, \ \ \ j=1,\ldots,m_i-1, \mbox{ and }\\
    g_{i,m_i}(x,t)&:=f_{i,m_i}(x)+t_{i,1}+\dots+t_{i,m_i-1}.
    \end{align*}
    If the singularity degree of $\{f_i\leq 0,i\in[m]\}$ is $v$ and the singularity degree of $\{g_{i,j}\leq0,i\in [m],j\in[m_i]\}$ is $\hat v$, then we have $\hat v\leq v$.
\end{theorem}
\begin{proof}
    Let $[m]=\mathcal{I}\cup\left(\bigcup_{l=1}^\ell(J_l\cup I_l)\right)$ with $\ell\geq1$ be a decomposition given in Lemma~\ref{relation decom}. If $\mathcal{I}=[m]$, then we set $\tilde {\cal I} := \{(i,j)\mid i\in [m], j\in [m_i]\}$. Then $\tilde {\cal I}$ is nonsingular in view of Lemma~\ref{sum rule many}(i), which gives $\hat v = 0$ and hence the desired conclusion holds.
    
    Now it remains to consider the case $\mathcal{I}\neq[m]$. We will first construct a decomposition (with mutually disjoint and possibly empty components)
    \begin{equation}\label{g_decomposition}
     \tilde{\cal I}\cup \left(\bigcup_{l=1}^{2\ell}(\tilde J_l\cup \tilde I_l)\right)
    \end{equation}
    of the index set of the CI system $\{g_{i,j}\leq0,i\in [m],j\in[m_i]\}$, with index sets $\tilde {\cal I}$, $\tilde J_l$ and $\tilde I_l$ satisfying items (i), (ii) and (iii) of Lemma~\ref{relation decom} (in place of ${\cal I}$, $J_l$ and $I_l$ therein). 

    To this end, we define
    \begin{equation}\label{tildeIdef}
       \tilde {\cal I} := \{(i,j)\mid i\in {\cal I}, j\in [m_i]\}
    \end{equation}
    and, 
    for each $1\le k\le 2\ell$, define
    \begin{equation}\label{tildeJdef}
    \tilde J_k := \begin{cases}
    \{(i,j)\mid i\in J_{(k+1)/2},j\in[m_i]\}&\text{if } k \text{ is odd},\\ \{(i,j)\mid i\in I_{k/2},j\in[m_i]\}&\text{if }k\text{ is even,}
    \end{cases}\ \ {\rm and}\ \ \tilde I_k = \emptyset.
    \end{equation}

    Then, one can notice from \eqref{tildeIdef} and Lemma~\ref{sum rule many}(i) that item (iii) of Lemma~\ref{relation decom} holds. In addition, for each $1\le k\le 2\ell$, we consider two cases:\vspace{0.2 cm}
    
    \noindent {\bf Case (a)}: If $k$ is odd and $J_{(k+1)/2}\neq \emptyset$, then for any $\hat i\in J_{(k+1)/2}$, we see from Lemma~\ref{relation decom}(ii) that $\{f_{\cup_{l=1}^{(k-1)/2}(J_l\cup I_l)\cup J_{(k+1)/2}^{\hat i}}\leq 0
    \}$ is singular. Then we can invoke Lemma~\ref{sum rule many}(ii) to deduce that
    \begin{equation}\label{lift degree eq1}
        \{g_{i,j}\leq0,i\in\cup_{l=1}^{(k-1)/2}(J_l\cup I_l)\cup J_{(k+1)/2}^{\hat i},j\in[m_i]\}\ \text{is singular.}
    \end{equation}
    Next, since each index in $J_{(k+1)/2}^{\hat i}\setminus\{\hat i\}$ is nonsingular in $\{f_{\cup_{l=1}^{(k-1)/2}(J_l\cup I_l)\cup J_{(k+1)/2}^{\hat i}\setminus\{\hat i\}}\leq 0
    \}$ (due to Lemma~\ref{relation decom}(ii)), using Lemma~\ref{sum rule many}(iii) with $I=\cup_{l=1}^{(k-1)/2}(J_l\cup I_l)\cup J_{(k+1)/2}^{\hat i}$ and $\tilde{I}=J_{(k+1)/2}^{\hat i}$ (which strictly contains $\hat i$), we see that for any $(\hat i,\hat j)$ with $\hat j\in[m_{\hat i}]$,
    \begin{align}
        \text{each index}&\text{ in}\ \{(i,j)\mid i\in J_{(k+1)/2}^{\hat i}, j\in[m_i]\}\setminus\{(\hat i,\hat j)\}\notag\\&\text{ is nonsingular in }\{g_{\{(i,j)\mid i\in\cup_{l=1}^{(k-1)/2}(J_l\cup I_l)\cup J_{(k+1)/2}^{\hat i}, j\in[m_i]\}\setminus\{(\hat i,\hat j)\}}\leq0\}.\label{lift degree eq2}
    \end{align}
    Thus, thanks to \eqref{lift degree eq1} and \eqref{lift degree eq2}, we see that $\tilde J_{k}$ satisfies item (ii) of Lemma~\ref{relation decom} with each $\tilde{J}_k^{(\hat i,\hat j)}:=\{(i,j)\mid i\in J_{(k+1)/2}^{\hat i}, j\in[m_i]\}$.
    
    \noindent {\bf Case (b)} If $k$ is even and $I_{k/2}\neq \emptyset$, then for any $\hat i\in I_{k/2}$, we see from Lemma~\ref{relation decom}(i) that $\{f_{\cup_{l=1}^{k/2-1}(J_l\cup I_l)\cup J_{k/2}\cup\{\hat i\}}\leq 0
    \}$ is singular. Then we can invoke Lemma~\ref{sum rule many}(ii) to deduce that
    \begin{equation}\label{lift degree eq3}
        \{g_{i,j}\leq0,i\in\cup_{l=1}^{k/2-1}(J_l\cup I_l)\cup J_{k/2}\cup\{\hat i\},j\in[m_i]\}\ \text{is singular,}
    \end{equation}
    and invoke Lemma~\ref{sum rule many}(iv) to conclude that for any $(\hat i,\hat j)$ with $\hat j\in[m_{\hat i}]$, 
    \begin{align}
        \text{each }&\text{index in}\ \{(\hat i,j)\mid  j\in[m_{\hat i}]\setminus\{\hat j\}\}\notag\\&\text{ is nonsingular in }\{g_{\{(i,j)\mid i\in \cup_{l=1}^{k/2-1}(J_l\cup I_l)\cup J_{k/2}\cup\{\hat i\}, j\in[m_i]\}\setminus\{(\hat i,\hat j)\}}\leq0\}.\label{lift degree eq4}
    \end{align}
    Hence, due to \eqref{lift degree eq3} and \eqref{lift degree eq4} and recalling that $m_i\ge 2$, we see that $\tilde{J}_k$ satisfies item (ii) of Lemma~\ref{relation decom} with each $\tilde{J}_{k}^{(\hat i,\hat j)}:=\{(\hat i,j)\mid j\in[m_{\hat i}]\}$.
    \vspace{0.2 cm}

    Thus, for the index sets defined in \eqref{tildeIdef} and \eqref{tildeJdef}, we have shown that items (ii) and (iii) of Lemma~\ref{relation decom} hold. Next, item (i) of Lemma~\ref{relation decom} also holds vacuously because $\tilde{I}_k=\emptyset$. Thus, we have obtained a decomposition \eqref{g_decomposition} with its constituent index sets satisfying items (i), (ii) and (iii) of Lemma~\ref{relation decom}.

    Finally, to further fulfill items (iv) and (v) of Lemma~\ref{relation decom}, it suffices to remove redundant empty index sets. Specifically, we proceed by screening $\tilde J_{\hat k}\cup \tilde I_{\hat k}$ from $\hat k=1$ onward: if $\tilde J_{\hat k}\cup \tilde I_{\hat k}=\emptyset$, then we delete $\tilde J_{\hat k}$ and $\tilde I_{\hat k}$ and update
    \[
    k\leftarrow k-1\quad\forall k>\hat k.
    \]
    After this procedure, we obtain $ \{(i,j)\mid i\in[m],j\in[m_i]\}=\overline{\mathcal{I}}\cup\left(\bigcup_{l=1}^{\overline{\ell}}(\overline{J}_l\cup \overline{I}_l)\right)$ for some $\overline{\ell}\geq1$ and we can see that $\bar J_k\cup \bar I_k$ is nonempty for each $k\in[\overline{\ell}]$. One can readily verify that the decompositions $\overline{\mathcal{I}}\cup\left(\bigcup_{l=1}^{\overline{\ell}}(\overline{J}_l\cup \overline{I}_l)\right)$ satisfies all five items of Lemma~\ref{relation decom} and has the same number of nonempty index sets as $\mathcal{I}\cup\left(\bigcup_{l=1}^\ell(J_l\cup I_l)\right)$. This implies that $\hat v\leq v$.
\end{proof}

Leveraging the above lifting technique, we illustrate in the next theorem how the error bound for a CI system involving a more structured function can be deduced.

\begin{theorem}[Error bound via lifting]\label{p norm many}
    Consider the CI system $\{f\leq0\}$, where 
    \begin{displaymath}
    f(x):=h(Ax+b)+q(x)+P(x)+\sum_{i\in[m]}\omega_{i}\|x_{B_i}\|_p;
    \end{displaymath}
    here, $h$ is strongly convex on every compact convex set, $q$ is a nonconstant convex polynomial with degree at most $d$, $P:\mathbb{R}^n\to\mathbb{R}$ is a polyhedral function, $A$ is a nonzero matrix and $b$ is a vector of suitable dimensions, $1<p<\infty$, $\omega_i>0$ and $B_i\subseteq [n]$ 
    for each $i\in [m]$ with each $|B_i|\ge 2$, and the $B_i$, $i\in [m]$, can be overlapping. For each block $B_{i}$, let $x_{B_i}\in\mathbb{R}^{|B_i|}$ be the subvector of $x$ indexed by $B_i$. Let $S:=\{z\mid f(z)\leq0\}\neq \emptyset$ and $x_0\in S$. Then there exist $\kappa>0$ and $r>0$ such that:
    \[
    \mathrm{d}(x,S)\leq\kappa[f(x)]_+^{\min\{\frac{1}{2},\frac{1}{p},\frac{1}{d}\}}\quad\forall x\in\mathrm{B}(x_0,r).
    \]
\end{theorem}
\begin{proof}
    If $\{f\leq0\}$ satisfies the Slater's condition, it admits a Lipschitzian error bound. So we only need to consider the case that $\{f\leq0\}$ is singular. 

    We perform the relaxation in Lemma~\ref{sum rule many} on the system $\{f\leq0\}$, obtaining
    \begin{equation}\label{p norm many relaxation} 
    \{g_{i}\leq0,i\in[m+3]\},
    \end{equation}
    where
    \begin{align*}
        &g_{i}(x,t)=\omega_{i}\|x_{B_{i}}\|_p-t_{i}\quad \forall i\in[m],\\
        &g_{m+1}(x,t)=h(Ax+b)-t_{m+1},\\
        &g_{m+2}(x,t)=q(x)-t_{m+2},\\
        &g_{m+3}(x,t)=P(x)+t_1+\cdots+t_{m+2}.\\
    \end{align*} 
    We denote the solution set of \eqref{p norm many relaxation} by $\hat{S}$ and let $(x_0,t_0)\in\hat{S}$ and $\hat r>0$. Notice from Theorem~\ref{lift degree} that 
    the singularity degree of \eqref{p norm many relaxation} is at most $1$, and the fact that $\{g_{[m+3]}\leq0\}$ is singular (see Lemma~\ref{sum rule many}(ii)) shows that  the singularity degree of \eqref{p norm many relaxation} is at least $1$. Hence, the singularity degree of \eqref{p norm many relaxation} is $1$. 
This together with Theorem~\ref{error bound result} shows that for all $(x,t)\in\mathrm{B}((x_0,t_0),\hat r)$, we have
    \begin{equation}\label{p norm 4}
        \mathrm{d}((x,t),\hat{S})\leq\kappa \left(\max_{i\in[m+3]}[g_{i}(x,t)]_+\right)^{\min\{\frac{1}{2},\frac{1}{p},\frac{1}{d}\}}
    \end{equation}
    for some constant $\kappa>0$.

    Now we have established an error bound of \eqref{p norm many relaxation}. In order to obtain an error bound result of the original problem, we restrict our attention to a special selection of $(x_0,t_0)$, $\hat r$ and $(x,t)\in\mathrm{B}((x_0,t_0),\hat r)$. Specifically, for the given $x_0$ and any given $x\in B(x_0,r)$, let
    \begin{equation}\label{Define_t}
        (t_0)_{i}:=
        \begin{cases}
        \omega_{i}\|(x_0)_{B_{i}}\|_p&\text{if }i\in[m],\\
        h(Ax_0+b)&\text{if }i=m+1,\\
        q(x_0)&\text{if }i=m+2,\\
        \end{cases}\ \ \ {\rm and}\ \ \
        t_{i}:=
        \begin{cases}
        \omega_{i}\|x_{B_{i}}\|_p&\text{if }i\in[m],\\
        h(Ax+b)&\text{if }i=m+1,\\
        q(x)&\text{if }i=m+2.\\
        \end{cases}
    \end{equation}
    Then we have
    \begin{displaymath}
        |t_i-(t_0)_i|\leq L\|x-x_0\|\leq Lr\quad\forall i\in[m+2],
    \end{displaymath}
    where $L$ is a common upper bound for the Lipschitz constants of all the summands in $f$ over $\mathrm{B}(x_0,r)$. Thus, if we choose $\hat r = [1+(m+2)L]r$, then $(x,t)\in\mathrm{B}((x_0,t_0),\hat r)$ for all $x\in\mathrm{B}(x_0,r)$ and the corresponding $t$ chosen as in \eqref{Define_t}. Note that for all $x\in\mathrm{B}(x_0,r)$ and the corresponding $t$ chosen as in \eqref{Define_t}, we have $g_{i}(x,t)=0$ for all $i\in[m+2]$ and $g_{m+3}(x,t)=f(x)$. This together with the fact that ``$(y,s)\in\hat{S}\implies y\in S$" shows that for all $x\in\mathrm{B}(x_0,r)$,
    \begin{displaymath}
        \mathrm{d}(x,S)\leq\mathrm{d}((x,t),\hat{S})\overset{\mathrm{(a)}}{\leq}\kappa \left(\max_{i\in[m+3]}[g_{i}(x,t)]_+\right)^{\min\{\frac{1}{2},\frac{1}{p},\frac{1}{d}\}}\overset{\mathrm{(b)}}{=}\kappa[f(x)]_+^{\min\{\frac{1}{2},\frac{1}{p},\frac{1}{d}\}},
    \end{displaymath}
    where $t$ is chosen as in \eqref{Define_t}, (a) holds thanks to \eqref{p norm 4} and (b) holds because $g_{i}(x,t)=0$ for all $i\in[m+2]$ and $g_{m+3}(x,t)=f(x)$.
\end{proof}
A special case of the problem in Theorem~\ref{p norm many} is the least squares with $\ell_{1,p}$-norm regularization, 
i.e.,
\begin{equation}\label{least squares with p-norm regularization}
    \min_{x\in\mathbb{R}^n}f(x):=\frac{1}{2}\|Ax-b\|^2+\sum_{i\in[m]}\omega_i\|x_{B_i}\|_p.
\end{equation}
When $p\in[1,2]$ or $p=\infty$, it has been shown in \cite[Proposition 6 \& Proposition 9]{zhou2017unified} and \cite[Corollary 1 \& Corollary 2]{zhou2015ell_1} that $f$ in \eqref{least squares with p-norm regularization} is a KL function with exponent $\frac{1}{2}$. For the general case, i.e., $p\in(1,\infty)$, \cite[Theorem~5.1]{lindstrom2025optimal} shows that when $\{{B_1},\dots,{B_m}\}$ forms a partition of $[n]$, $f$ satisfies the KL property with exponent $1-\min\{1/2,1/p\}^d$ at an optimal solution $x_0$ to \eqref{least squares with p-norm regularization}, where $d\geq1$ is the PPS distance of the system in \cite[Eq.~(5.5)~\&~(5.6)]{lindstrom2025optimal}. So a natural question is whether the KL exponent \(1-\min\{1/2,1/p\}\), corresponding to \(d=1\), can be obtained without imposing any additional regularity conditions. 
Theorem~\ref{p norm many} together with \cite[Theorem~5]{bolte2017error} gives an affirmative answer. 


Next, we use an example from \cite[Eq.~(20)]{zhou2015ell_1} to show 
the tightness of our H\"olderian error bound exponent for \eqref{least squares with p-norm regularization} when $p\in (2,\infty)$. 
Interestingly, this example was used in \cite{zhou2015ell_1} for illustrating the failure of a different error bound condition when $p\in (2,\infty)$. 
\begin{example}
    Consider a function $f:\mathbb{R}^2 \to \mathbb{R}$ defined as
    \[
    f(x):=\frac{1}{2}\|Ax-b\|^2+\|x\|_p - \frac32,
    \]
where $A=\begin{bmatrix}
1&0
\end{bmatrix}$, $b=2$ and $p\in(2,\infty)$. From Theorem~\ref{p norm many}, the error bound holds with exponent $1/p$. We now argue the tightness of this exponent. 

To this end, notice that the set of minimizers of $f$ is $S=\{(1,0)\}$, and $\inf f = 0$. We now choose $\{x^k\}$ such that $x^k = (1,\delta_k^{1/p})$,
where $\{\delta_k\}\subset(0,1)$ with $\delta_k \to 0$. Since $\delta_k\to0$, we see that $\mathrm{d}(x^k,S)\to 0$ and a direct computation shows that 
\[
\mathrm{d}(x^k,S)=\Theta(\delta_k^{\frac{1}{p}})\ \ \ {\rm and}\ \ \
f(x^k)= \frac12 + (1+\delta_k)^{1/p} - \frac32 = \frac{1}{p}\delta_k+o(\delta_k).
\]
This establishes the tightness of the exponent $1/p$.
\end{example}


\appendix\section{Proof of Lemma~\ref{relation decom}}\label{AppendixA}

\begin{proof}
    We take $\mathcal{I}$ to be the index set of all nonsingular inequalities of the CI system $\{f_i\leq0,i\in[m]\}$. If $\mathcal{I}=[m]$, let $J_1=I_1=\emptyset$ and the conclusion holds with $\ell = 1$. Now it remains to consider the case $\mathcal{I}\neq[m]$. We will successively construct $J_1,I_1,\dots,J_\ell,I_\ell$ for some $\ell \ge 1$.
    \paragraph{Construct \texorpdfstring{$J_1$ and $I_1$}{J1 and I1}:} 
    \subparagraph{case (a)} 
    There exists a nonempty index set $\tilde{J}_1\subseteq [m]\setminus \mathcal{I}$ such that $\{f_i\leq0,i\in \tilde{J}_1\}$ satisfies item (ii) with $\tilde{J}_1$ in place of $J_1$ and each $J_1^j$. Then we let $J_1=\tilde{J}_1$, $J_1^j\equiv \tilde{J}_1$, and $I_1=\emptyset$.
    \subparagraph{case (b)}
    There is no nonempty index set $\tilde{J}_1\subseteq [m]\setminus \mathcal{I}$ such that $\{f_i\leq0,i\in \tilde{J}_1\}$ satisfies item (ii) with $J_1 = \tilde J_1$ and $J_1^j=\tilde{J}_1$ for each $j$.
    Then we let $J_1=\emptyset$ and construct $I_1$ as follows. First we define $\widehat J_1:=[m]\setminus \mathcal{I}$. Then $\{f_i\leq0,i\in \widehat J_1\}$ is singular due to \cite[Lemma 2.1]{wang1994global}.\footnote{Although \cite{wang1994global} studies error bounds for convex quadratic systems, one can see from the proof that \cite[Lemma 2.1]{wang1994global} is applicable to general convex inequality systems.}
    If $|\widehat J_1|=1$, we can take $J_1=\emptyset$ and $I_1=\widehat J_1$. One can check that these $J_1$ and $I_1$ satisfy item (i) and, vacuously, item (ii) since $J_1=\emptyset$; moreover, item (iv) also holds.
    
    If $|\widehat J_1|\geq2$, since $\{f_i\leq0,i\in \widehat J_1\}$ is singular, $\{f_i\leq0,i\in \widehat J_1\}$ must not satisfy that for each $j\in \widehat J_1$, each index in $\widehat J_1\setminus\{j\}$ is nonsingular in $\{f_i\leq0,i\in \widehat J_1\setminus\{j\}\}$, otherwise we will be back to case $(a)$. Then there exists a $j_1\in \widehat J_1$ such that at least one inequality in $\{f_i\leq0,i\in \widehat J_1\setminus\{j_1\}\}$ is singular, which guarantees that the following update keeps $|\widehat J_1|\geq1$: we update $\widehat J_1$ by first removing $j_1$ from $\widehat J_1$ and then removing other inequalities in $\widehat J_1\setminus\{j_1\}$ that are nonsingular in the system
    $
    \{f_i\leq0,i\in \widehat J_1\setminus\{j_1\}\}$,
    that is, we update $\widehat J_1$ by
    \[
    \widehat J_1\leftarrow\{j\in \widehat J_1\setminus\{j_1\}\mid f_j\leq0\text{ is singular in }\{f_i\leq0,i\in \widehat J_1\setminus\{j_1\}\}\}.
    \]
    
    The cardinality of the new $\widehat J_1$ has been reduced and $\{f_i\leq0,i\in \widehat J_1\}$ is singular by \cite[Lemma 2.1]{wang1994global}. For the new $\widehat J_1$, we consider two cases:
    \begin{itemize}
    \item if $|\widehat J_1|=1$, then we take $I_1=\widehat J_1$ and $J_1=\emptyset$;
    \item if $|\widehat J_1|\geq2$, then $\{f_i\leq0,i\in \widehat J_1\}$ does not satisfy that for each $j\in \widehat J_1$, each index in $\widehat J_1\setminus\{j\}$ is nonsingular in $\{f_i\leq0,i\in \widehat J_1\setminus\{j\}\}$, otherwise we will be back to case $(a)$. Thus, for the new $\widehat J_1$ there exists a $\widehat j_1\in \widehat  J_1$ such that at least one inequality in $\{f_i\leq0,i\in \widehat J_1\setminus\{\widehat j_1\}\}$ is singular and we can continue the procedure above until $|\widehat J_1|=1$. We then let $J_1=\emptyset$ and $I_1=\widehat J_1$.
    \end{itemize} 
    One can check that in both cases the $J_1$ and $I_1$ satisfy item (i) and, vacuously, item (ii) since $J_1=\emptyset$; moreover, item (iv) also holds. 
    So we have constructed $J_1$ and $I_1$ with the desired properties. 
    
    If $[m] = {\cal I}\cup (J_1\cup I_1)$, we set $\ell = 1$ and the proof is complete. Otherwise, we proceed to further construct $J_k$ and $I_k$ for $k\ge 2$.
    
    \paragraph{Construct \texorpdfstring{$J_k$ and $I_k$ for $k\geq2$}{Jk and Ik for k>=2}:}
        Assume that we have constructed $J_1,\cdots J_{k-1},I_{k-1}$ for some $k\geq2$ and $[m]\neq\mathcal{I}\cup\left(\bigcup_{l=1}^{k-1}(J_l\cup I_l)\right)$. We now construct $J_k$ and $I_k$. 
    \subparagraph{case (a)}
    There exists a nonempty index set $\tilde{J}_k\subseteq [m]\setminus \left(\mathcal{I}\cup\left(\cup_{l=1}^{k-1}(J_l\cup I_l)\right)\right)$ such that $\{f_{i}\leq0,i\in\cup_{l=1}^{k-1}(J_l\cup I_l)\cup \tilde{J}_k\}$ satisfies item (ii) with $\tilde{J}_k$ in place of $J_k$ and each $J_k^j$. Then we let $J_k=\tilde{J}_k$, $J_k^j\equiv \tilde{J}_k$ and let $I_k\subseteq [m]\setminus \left(\mathcal{I}\cup\left(\cup_{l=1}^{k-1}(J_l\cup I_l)\right)\cup J_k\right)$ be an index set satisfying item (i). Note that $I_k$ can be set to be empty in particular so that item (i) holds vacuously.
    \subparagraph{case (b)}
    There is no nonempty index set $\tilde{J}_k\subseteq [m]\setminus \left(\mathcal{I}\cup\left(\cup_{l=1}^{k-1}(J_l\cup I_l)\right)\right)$ such that $\{f_{i}\leq0,i\in\cup_{l=1}^{k-1}(J_l\cup I_l)\cup \tilde{J}_k\}$ satisfies item (ii) with $J^k = \tilde{J}_k$ and $J_k^j=\tilde{J}_k$ for each $j\in \tilde{J}_k$. Then we let $J_k=\emptyset$ and construct $I_k$ as follows. First, we define $\widehat J_k:=[m]\setminus\left(\mathcal{I}\cup\left(\cup_{l=1}^{k-1}(J_l\cup I_l)\right)\right)$. Since $\cup_{l=1}^{k-1}(J_l\cup I_l)\cup \widehat J_k=[m]\setminus\mathcal{I}$, we see that $\{f_{i}\leq0,i\in\cup_{l=1}^{k-1}(J_l\cup I_l)\cup \widehat J_k\}$ is singular by using \cite[Lemma 2.1]{wang1994global} on $\{f_i\leq0,i\in[m]\}$. If $|\widehat J_k|=1$, we can take $J_k=\emptyset$ and $I_k=\widehat J_k$. One can check that these $J_k$ and $I_k$ satisfy item (i) and, vacuously, item (ii) because $J_k=\emptyset$. Moreover, item (v) also holds.
    
    If $|\widehat J_k|\geq2$, since $\{f_i\leq0,i\in \cup_{l=1}^{k-1}(J_l\cup I_l)\cup \widehat J_k\}$ is singular, $\{f_i\leq0,i\in\cup_{l=1}^{k-1}(J_l\cup I_l)\cup \widehat J_k\}$ must not satisfy that for each $j\in \widehat J_k$, each index in $\widehat J_k\setminus\{j\}$ is nonsingular in $\{f_i\leq0,i\in\cup_{l=1}^{k-1}(J_l\cup I_l)\cup \widehat J_k\setminus\{j\}\}$, otherwise we will be back to case $(a)$. Then there exists a $j_k\in \widehat J_k$ such that
    \begin{equation}\label{relation decom 1}
    \begin{aligned}
        \text{at least one}&\text{ index in }\widehat J_k\setminus\{j_k\}\\&\text{ is singular in }\{f_i\leq0,i\in \cup_{l=1}^{k-1}(J_l\cup I_l)\cup \widehat J_k\setminus\{j_k\}\}.
    \end{aligned}
    \end{equation}
    In view of the fact that $\{f_i\leq0,i\in \cup_{l=1}^{k-1}(J_l\cup I_l)\}$ is singular (see Remark~\ref{relation decom remark}), we deduce that $\cup_{l=1}^{k-1}(J_l\cup I_l)$ is singular in $\{f_i\leq0,i\in \cup_{l=1}^{k-1}(J_l\cup I_l)\cup \widehat J_k\setminus\{j_k\}\}$, which implies that
    \begin{equation}\label{relation decom 2}
    \begin{aligned}
    \cup_{l=1}^{k-1}(J_l&\cup I_l)\subseteq\\&\{j\in[m]\mid j\text{ is singular in }\{f_i\leq0,i\in \cup_{l=1}^{k-1}(J_l\cup I_l)\cup \widehat J_k\setminus\{j_k\}\}\}.
    \end{aligned}
    \end{equation}
    We set
    \begin{align*}
    J_{\mathrm{tmp}}:=&\{j\in \cup_{l=1}^{k-1}(J_l\cup I_l)\cup \widehat J_k\setminus\{j_k\}\mid\\ &\ \ j\text{ is singular in }\{f_i\leq0, i\in \cup_{l=1}^{k-1}(J_l\cup I_l)\cup \widehat J_k\setminus\{j_k\}\}\}.
    \end{align*}
    Then we see from \cite[Lemma 2.1]{wang1994global} that $\{f_i\leq0,i\in J_{\mathrm{tmp}}\}$ is singular. From \eqref{relation decom 1} and \eqref{relation decom 2}, we have $\cup_{l=1}^{k-1}(J_l\cup I_l)\subsetneq J_{\mathrm{tmp}}$ and $\emptyset \neq J_{\mathrm{tmp}}\setminus\left(\cup_{l=1}^{k-1}(J_l\cup I_l)\right)\subseteq \widehat J_k\setminus\{j_k\}$. We update $\widehat J_k$ by
    \[
    \widehat J_k\leftarrow J_{\mathrm{tmp}}\setminus\left(\cup_{l=1}^{k-1}(J_l\cup I_l)\right).
    \]
    
    The cardinality of the new $\widehat J_k$ has been reduced and $\{f_i\leq0,i\in \cup_{l=1}^{k-1}(J_l\cup I_l)\cup \widehat J_k\}$ is singular. For the new $\widehat J_k$, we consider two cases:
    \begin{itemize}
        \item if $|\widehat J_k|=1$, then we take $J_k=\emptyset$ and $I_k=\widehat J_k$;
        \item if $|\widehat J_k|\geq2$, then $\{f_i\leq0,i\in\cup_{l=1}^{k-1}(J_l\cup I_l)\cup \widehat J_k\}$ does not satisfy that for each $j\in \widehat J_k$, each index in $\widehat J_k\setminus\{j\}$ is nonsingular in $\{f_i\leq0,i\in\cup_{l=1}^{k-1}(J_l\cup I_l)\cup \widehat J_k\setminus\{j\}\}$, otherwise we will be back to case $(a)$. Thus, for the new $\widehat J_k$ there exists a $\widehat j_k\in \widehat J_k$ such that at least one index in $\widehat J_k\setminus\{\widehat j_k\}$ is singular in $\{f_i\leq0,i\in \cup_{l=1}^{k-1}(J_l\cup I_l)\cup \widehat J_k\setminus\{\widehat j_k\}\}$, and we can continue the procedure above until $|\widehat J_k|=1$. Then we let $J_k=\emptyset$ and $I_k=\widehat J_k$.
    \end{itemize}
    One can check both cases $I_k$ satisfies item (i) and, vacuously, item (ii) because $J_k=\emptyset$. Moreover, item (v) also holds.

    \vspace{0.15 cm}

    Finally, in view of item (v) and the fact that there are only finitely many inequalities in the CI system, there must exist some $\bar k\ge 2$ such that  $[m]=\mathcal{I}\cup(\bigcup_{l=1}^{\bar k-1}(J_l\cup I_l))$. Setting $\ell := \bar k - 1$ completes the proof.
\end{proof}

\bibliography{sn-bibliography}

\end{document}